\documentclass[11pt,letterpaper,reqno]{amsart}
\usepackage[T1]{fontenc}
\usepackage{lmodern,amssymb,graphicx,booktabs}
\usepackage[textwidth=438pt,textheight=632pt,centering]{geometry}
\usepackage[expansion=false]{microtype}
\usepackage[hidelinks,bookmarksnumbered]{hyperref}
\hypersetup{pdfauthor={Prakash Pant},pdftitle={Subcritical Hopf bifurcation in the Lorenz equations}}
\numberwithin{equation}{section}
\newcommand{\Liop}{\mathcal L}
\newcommand{\pt}{\partial_t}
\newcommand{\rr}{\bar r}

\title[Hopf bifurcation in the Lorenz equations]{Subcritical Hopf bifurcation in the Lorenz equations\\ by perturbation analysis}
\author[P. Pant]{Prakash Pant}
\dedicatory{Dedicated to Professor Jianke Yang,\\
who taught me Advanced Differential Equations (MATH 5230)\\
at the University of Vermont in the fall of 2026.}
\begin{document}
\begin{abstract}
We use perturbation analysis to derive the normal form of the
subcritical Hopf bifurcation in the Lorenz equations. We first take
$b=1$ and $\sigma=3$ and show that the fixed point
$(2\sqrt5,2\sqrt5,20)$ undergoes a subcritical Hopf bifurcation at
$r=21$. We then carry out the same analysis for general $b$ and
$\sigma$ and show that whenever $b>0$ and $\sigma>b+1$, the
coefficient of the cubic term in the radial amplitude equation in normal form is positive.
Using the leading and second order solutions, we obtain an analytical
approximation of the unstable limit cycle. We compare this prediction
with the numerically computed limit cycle for $b=1$, $\sigma=3$ and
also for the Lorenz parameters $b=8/3$, $\sigma=10$.
\end{abstract}
\maketitle
\setcounter{tocdepth}{1}
\tableofcontents

\newpage
\section{Introduction}
Consider the following Lorenz equations \cite{lorenz},
\begin{equation}\label{lorenz}
 \frac{dx}{dt}=\sigma(y-x),\qquad
 \frac{dy}{dt}=x(r-z)-y,\qquad
 \frac{dz}{dt}=xy-bz,
\end{equation}
where $\sigma,r,b$ are physical parameters. The initial goal of this
project is to show, using perturbation analysis, that for $b=1$ and
$\sigma=3$, the fixed point $C_1=(\sqrt{r-1},\sqrt{r-1},r-1)$
undergoes a subcritical Hopf bifurcation at $r=21$.

\subsection{Nontrivial fixed points}
In the standard Lorenz system, for $r>1$, we have the following
nontrivial symmetric fixed points,
\begin{align*}
 C_1&=(\sqrt{b(r-1)},\sqrt{b(r-1)},r-1),\\
 C_2&=(-\sqrt{b(r-1)},-\sqrt{b(r-1)},r-1).
\end{align*}
Let us check for $C_1$. Substituting in \eqref{lorenz} gives
\begin{align*}
 \frac{dx}{dt}&=\sigma(\sqrt{b(r-1)}-\sqrt{b(r-1)})=0,\\
 \frac{dy}{dt}&=\sqrt{b(r-1)}(r-(r-1))-\sqrt{b(r-1)}=0,\\
 \frac{dz}{dt}&=b(r-1)-b(r-1)=0.
\end{align*}
Now, replacing $x$ by $-x$ and $y$ by $-y$ changes the signs of the
first two right hand sides and leaves the third one unchanged. Thus,
$C_2$ is also a fixed point of the Lorenz system.

\subsection{Hopf bifurcation of the fixed point \texorpdfstring{$C_1$}{C1}}
First, let us compute the Jacobian of the system,
\[
 J=\begin{bmatrix}
 -\sigma&\sigma&0\\ r-z&-1&-x\\ y&x&-b
 \end{bmatrix}.
\]
The characteristic equation is
\[
 -(\sigma+\lambda)\big((1+\lambda)(b+\lambda)+x^2\big)
       +\sigma\big((r-z)(b+\lambda)-xy\big)=0 .
\]
At $C_1$, and similarly at $C_2$, this gives
\begin{align*}
 &-(\sigma+\lambda)\big((b+\lambda)(1+\lambda)+b(r-1)\big)
       +\sigma\big((b+\lambda)-b(r-1)\big)=0,\\
 &(\sigma+\lambda)\big(\lambda^2+(b+1)\lambda+br\big)
       -\sigma(\lambda-br+2b)=0 .
\end{align*}
Thus the required characteristic equation is
\begin{equation}\label{char}
 \lambda^3+(1+b+\sigma)\lambda^2+b(r+\sigma)\lambda
                 +2\sigma b(r-1)=0 .
\end{equation}
For Hopf bifurcation we want $\lambda=\pm i\omega$. Substituting
$\lambda=i\omega$ in \eqref{char} and equating the real and imaginary
parts, we get
\[
 2\sigma b(r-1)=\omega^2(1+b+\sigma),\qquad
 \omega b(r+\sigma)=\omega^3.
\]
Since we want $\omega\ne0$,
\begin{equation}\label{omega}
 \omega^2=b(r+\sigma)=\frac{2\sigma b(r-1)}{1+b+\sigma}.
\end{equation}
Consequently,
\begin{align*}
 (r+\sigma)(1+b+\sigma)&=2\sigma(r-1),\\
 r(\sigma-b-1)&=\sigma(3+b+\sigma).
\end{align*}
We require $\sigma>b+1$ so that $r$ is positive. It also automatically
guarantees $r>1$ as required for the nontrivial fixed point to exist.
Thus, for $b>0$ and $\sigma>b+1$ we obtain
\begin{equation}\label{hopf}
 r_H=\frac{\sigma(3+b+\sigma)}{\sigma-b-1}.
\end{equation}

\subsection{Crossing condition for \texorpdfstring{$b=1$ and $\sigma=3$}{b=1 and sigma=3}}
For $b=1$ and $\sigma=3$ we have
\[
 r_H=\frac{3(3+1+3)}{3-1-1}=21,\qquad
 \omega^2=1(21+3)=24,\qquad \omega=2\sqrt6 .
\]
The characteristic equation \eqref{char} becomes
\[
 \lambda^3+5\lambda^2+\lambda(r+3)+6(r-1)=0 .
\]
We treat $\lambda$ as a function of $r$ and differentiate with respect
to $r$ to obtain
\[
 (3\lambda^2+10\lambda+r+3)\frac{d\lambda}{dr}=-\lambda-6.
\]
Now, at $r=21$, $\lambda=i\omega$. Hence,
\begin{align*}
 \left.\frac{d\lambda}{dr}\right|_{r=21}
 &=-\frac{6+i\omega}{3(i\omega)^2+10i\omega+24}
 =\frac{6+i\omega}{48-10i\omega}\\
 &=\frac{(6+i\omega)(48+10i\omega)}{48^2+10^2\omega^2}
 =\frac{48+i108\omega}{4704}.
\end{align*}
Taking the real part gives
\[
 \left.\frac{d}{dr}\operatorname{Re}(\lambda)\right|_{r=21}
 =\frac{48}{4704}=\frac1{98}>0.
\]
This tells us that the conjugate pair of eigenvalues will cross the
imaginary axis toward the right as $r$ increases.
If this derivative were zero, we would not have been able to guarantee
the crossing needed for Hopf bifurcation.

\newpage

\section{Perturbation analysis for \texorpdfstring{$b=1$ and $\sigma=3$}{b=1 and sigma=3}}
Our task is to show that the system
\[
 \frac{dx}{dt}=3(y-x),\qquad \frac{dy}{dt}=x(r-z)-y,\qquad
 \frac{dz}{dt}=xy-z
\]
undergoes subcritical Hopf bifurcation at $r=21$,
$(x^*,y^*,z^*)=(2\sqrt5,2\sqrt5,20)$. Introduce
\[
 \mu=r-21,\quad \tilde x=x-2\sqrt5,\quad
 \tilde y=y-2\sqrt5,\quad \tilde z=z-20.
\]
Then,
\begin{align*}
 \frac{d\tilde x}{dt}&=3(\tilde y-\tilde x),\\
 \frac{d\tilde y}{dt}
 &=(\tilde x+2\sqrt5)(\mu-\tilde z+1)-(\tilde y+2\sqrt5)\\
 &=\tilde x-\tilde y+2\sqrt5\mu-2\sqrt5\tilde z
                  +\mu\tilde x-\tilde x\tilde z,\\
 \frac{d\tilde z}{dt}
 &=(\tilde x+2\sqrt5)(\tilde y+2\sqrt5)-(\tilde z+20)\\
 &=\tilde x\tilde y+2\sqrt5(\tilde x+\tilde y)-\tilde z .
\end{align*}
Now, we consider the perturbation expansion
\begin{equation}\label{expand}
\begin{aligned}
 \tilde x&=\sqrt\mu\,x_0(t,T)+\mu x_1(t,T)+\mu^{3/2}x_2(t,T)+\cdots,\\
 \tilde y&=\sqrt\mu\,y_0(t,T)+\mu y_1(t,T)+\mu^{3/2}y_2(t,T)+\cdots,\\
 \tilde z&=\sqrt\mu\,z_0(t,T)+\mu z_1(t,T)+\mu^{3/2}z_2(t,T)+\cdots,
\end{aligned}
\qquad T=\mu t .
\end{equation}
Thus,
\[
 \frac d{dt}=\frac\partial{\partial t}+\mu\frac\partial{\partial T}.
\]
Substituting \eqref{expand} in the equations for $\tilde x,\tilde y,\tilde z$
and collecting terms of the same order, we get
\begin{align}
 O(\mu^{1/2})\quad&
 \begin{cases}
 x_{0t}-3(y_0-x_0)=0,\\
 y_{0t}-x_0+y_0+2\sqrt5z_0=0,\\
 z_{0t}-2\sqrt5(x_0+y_0)+z_0=0,
 \end{cases}\label{s0}\\[4pt]
 O(\mu)\quad&
 \begin{cases}
 x_{1t}-3(y_1-x_1)=0,\\
 y_{1t}-x_1+y_1+2\sqrt5z_1=2\sqrt5-x_0z_0,\\
 z_{1t}-2\sqrt5(x_1+y_1)+z_1=x_0y_0,
 \end{cases}\label{s1}\\[4pt]
 O(\mu^{3/2})\quad&
 \begin{cases}
 x_{2t}-3(y_2-x_2)=-x_{0T},\\
 y_{2t}-x_2+y_2+2\sqrt5z_2=-y_{0T}+x_0-x_0z_1-x_1z_0,\\
 z_{2t}-2\sqrt5(x_2+y_2)+z_2=-z_{0T}+x_0y_1+x_1y_0 .
 \end{cases}\label{s2}
\end{align}
Here the subscripts $t$ and $T$ denote partial derivatives.

\subsection{Terms of order \texorpdfstring{$\mu^{1/2}$}{one half}}
We start by substituting $y_0$ in terms of $x_0$ from the first
equation of \eqref{s0} in the second to obtain $z_0$ in terms of $x_0$.
Then we plug these expressions for $y_0$ and $z_0$ in the third equation.
We have
\[
 y_0=x_0+\frac13 x_{0t},\qquad
 \frac13 x_{0tt}+\frac43 x_{0t}=-2\sqrt5 z_0 .
\]
Thus, $z_0=-(x_{0tt}+4x_{0t})/(6\sqrt5)$ and
\[
 -\frac{x_{0ttt}+4x_{0tt}}{6\sqrt5}
 -2\sqrt5\left(2x_0+\frac13x_{0t}\right)
 -\frac{x_{0tt}+4x_{0t}}{6\sqrt5}=0 .
\]
Hence,
\[
 x_{0ttt}+5x_{0tt}+24x_{0t}+120x_0=0.
\]
The characteristic equation is
\[
 \lambda^3+5\lambda^2+24\lambda+120
 =(\lambda+5)(\lambda^2+24)=0.
\]
This gives $\lambda=-5,\ \pm i2\sqrt6$. Thus,
\begin{align*}
 x_0&=A(T)\cos(2\sqrt6\,t)+B(T)\sin(2\sqrt6\,t)+C(T)e^{-5t}\\
    &=R(T)\cos(\omega t+\phi(T))+C(T)e^{-5t}.
\end{align*}
We can ignore $Ce^{-5t}$ since a resonant term coming from this
decaying solution will not contribute to secularity. Thus, with
$R=R(T)$, $\theta=\omega t+\phi(T)$ and $\omega=2\sqrt6$, we get
\begin{equation}\label{first}
\begin{aligned}
 x_0&=R\cos\theta,\\
 y_0&=R\left(\cos\theta-\frac{\omega}{3}\sin\theta\right),\\
 z_0&=R\left(\frac4{\sqrt5}\cos\theta+
                     \frac{2\omega}{3\sqrt5}\sin\theta\right).
\end{aligned}
\end{equation}

\subsection{Terms of order \texorpdfstring{$\mu$}{one}}
We again repeat the same procedure. From \eqref{s1},
\begin{align*}
 y_1&=x_1+\tfrac13 x_{1t},\\
 2\sqrt5 z_1&=-\tfrac13x_{1tt}-\tfrac43x_{1t}+2\sqrt5-x_0z_0,\\
 z_1&=-\frac1{6\sqrt5}(x_{1tt}+4x_{1t})+1-\frac{x_0z_0}{2\sqrt5}.
\end{align*}
Substituting $y_1$ and $z_1$ in the third equation of \eqref{s1},
we obtain
\begin{align*}
 x_{1ttt}+5x_{1tt}+24x_{1t}+120x_1
 &=6\sqrt5(1-x_0y_0)-3\left(x_0z_0+\pt(x_0z_0)\right).
\end{align*}
Now, using \eqref{first}, the right hand side becomes
\begin{align*}
 &6\sqrt5+\frac{R^2}{\sqrt5}
      (-42\cos^2\theta+32\omega\sin\theta\cos\theta-48\cos2\theta)\\
 &\quad=6\sqrt5+\frac{R^2}{\sqrt5}
      (-21-69\cos2\theta+16\omega\sin2\theta).
\end{align*}
We already know the oscillatory homogeneous solution from the previous
order. Thus, we want to avoid sine and cosine terms of angular frequency
$\omega$ in the right hand side to avoid secularity. But the only terms
we have here are either constant terms or sine and cosine terms of
angular frequency $2\omega$. Thus, there is no resonance at this order.

We seek a particular solution of the form
\[
 x_1=P_0(T)+P(T)\cos2\theta+Q(T)\sin2\theta .
\]
Comparing the coefficients of $1$, $\sin2\theta$ and $\cos2\theta$,
respectively, we get
\begin{align*}
 120P_0&=6\sqrt5-\frac{21R^2}{\sqrt5},\\
 144\omega P-360Q&=\frac{16\omega R^2}{\sqrt5},\\
 -360P-144\omega Q&=-\frac{69R^2}{\sqrt5}.
\end{align*}
Solving for $P$ and $Q$ gives
\[
 \begin{bmatrix}P\\Q\end{bmatrix}
 =\frac1{121}\begin{bmatrix}2\omega&5\\-5&2\omega\end{bmatrix}
 \begin{bmatrix}2\omega R^2/(9\sqrt5)\\23R^2/(24\sqrt5)\end{bmatrix}.
\]
The oscillatory homogeneous solution terms simply adjust $R$ and
$\phi$, so we can absorb them into these quantities. Thus it suffices
to have $x_1$ as a particular solution. Using the formulas for $y_1$
and $z_1$ above and collecting the solutions, we obtain
\begin{equation}\label{second}
\begin{aligned}
 x_1&=\frac1{4\sqrt5}+R^2\left(-\frac{7\sqrt5}{200}
   +\frac{371\sqrt5}{14520}\cos2\theta+\frac{29\sqrt{30}}{10890}\sin2\theta\right),\\
 y_1&=\frac1{4\sqrt5}+R^2\left(-\frac{7\sqrt5}{200}
   +\frac{2041\sqrt5}{43560}\cos2\theta-\frac{19\sqrt{30}}{605}\sin2\theta\right),\\
 z_1&=1+R^2\left(-\frac15+\frac{181}{1089}\cos2\theta
                  +\frac{16\sqrt6}{363}\sin2\theta\right).
\end{aligned}
\end{equation}

\subsection{Terms of order \texorpdfstring{$\mu^{3/2}$}{three halves}}
Again, we eliminate $y_2$ and $z_2$ from the third equation of
\eqref{s2}. From the first two equations,
\begin{align*}
 y_2&=x_2+\tfrac13x_{2t}+\tfrac13 x_{0T},\\
 z_2&=-\frac1{2\sqrt5}(y_{2t}-x_2+y_2)
        +\frac1{2\sqrt5}(-y_{0T}+x_0-x_0z_1-x_1z_0)\\
    &=-\frac1{6\sqrt5}(x_{2tt}+4x_{2t})\\
    &\quad+\frac1{2\sqrt5}\left(-\tfrac13x_{0tT}
    -\tfrac13x_{0T}-y_{0T}+x_0-x_0z_1-x_1z_0\right).
\end{align*}
We substitute these in $z_{2t}-2\sqrt5(x_2+y_2)+z_2=-z_{0T}+x_0y_1+x_1y_0$.
Using $y_0=x_0+x_{0t}/3$, $z_0=-(x_{0tt}+4x_{0t})/(6\sqrt5)$
and $x_{0tt}=-24x_0$, we get
\begin{equation}\label{specialthird}
\begin{split}
 x_{2ttt}+5x_{2tt}+24x_{2t}+120x_2
 ={}&48x_{0T}-10x_{0tT}+3x_{0t}+3x_0\\
 &-3\pt(x_0z_1+x_1z_0)-3(x_0z_1+x_1z_0)\\
 &-6\sqrt5(x_0y_1+x_1y_0).
\end{split}
\end{equation}
For the first four terms on the right hand side of \eqref{specialthird},
we have, with primes denoting derivatives with respect to $T$,
\begin{align*}
 &48x_{0T}-10x_{0tT}+3x_{0t}+3x_0\\
 &\quad=\sin\theta(-48R\phi'+10R'\omega-3R\omega)
       +\cos\theta(48R'+10R\omega\phi'+3R).
\end{align*}
Substituting \eqref{first} and \eqref{second} in the remaining terms
and combining everything, the right hand side is
\begin{align*}
 &\cos\theta\left(10R\omega\phi'+48R'-6R+\tfrac{24}{5}R^3\right)
 +\sin\theta\left(-48R\phi'+10R'\omega+\omega R-\tfrac{13}{10}\omega R^3\right)\\
 &\quad-\tfrac{14782}{1815}R^3\cos\theta\cos2\theta
       +\tfrac{6881}{3630}\omega R^3\cos\theta\sin2\theta\\
 &\quad+\tfrac{97}{110}\omega R^3\sin\theta\cos2\theta
       +\tfrac{772}{165}R^3\sin\theta\sin2\theta .
\end{align*}
Now, we use the product-to-sum formulas
\begin{equation}\label{trig}
\begin{aligned}
 \cos\theta\cos2\theta&=\tfrac12(\cos3\theta+\cos\theta),&
 \cos\theta\sin2\theta&=\tfrac12(\sin3\theta+\sin\theta),\\
 \sin\theta\cos2\theta&=\tfrac12(\sin3\theta-\sin\theta),&
 \sin\theta\sin2\theta&=\tfrac12(\cos\theta-\cos3\theta).
\end{aligned}
\end{equation}
Using these, we have
\begin{align*}
 &\cos\theta\left(10R\omega\phi'+48R'-6R+\tfrac{5567}{1815}R^3\right)\\
 &\quad+\sin\theta\left(-48R\phi'+10R'\omega+\omega R-\tfrac{2879}{3630}\omega R^3\right)\\
 &\quad-\tfrac{3879}{605}R^3\cos3\theta+\tfrac{5041}{3630}\omega R^3\sin3\theta.
\end{align*}
For suppression of resonance we set the coefficients of $\cos\theta$
and $\sin\theta$ equal to zero. Then
\[
 \begin{bmatrix}10R\omega&48\\-48R&10\omega\end{bmatrix}
 \begin{bmatrix}\phi'\\R'\end{bmatrix}
 =\begin{bmatrix}6R-\frac{5567}{1815}R^3\\
 -\omega R+\frac{2879}{3630}\omega R^3\end{bmatrix}.
\]
Solving for $\phi'$ and $R'$,
\begin{align*}
 \begin{bmatrix}\phi'\\R'\end{bmatrix}
 &=\frac1{4704R}
 \begin{bmatrix}10\omega&-48\\48R&10R\omega\end{bmatrix}
 \begin{bmatrix}6R-\frac{5567}{1815}R^3\\
 -\omega R+\frac{2879}{3630}\omega R^3\end{bmatrix}\\
 &=\frac1{4704R}\begin{bmatrix}
 108\omega R-\frac{124766}{1815}\omega R^3\\
 48R^2+\frac{26088}{605}R^4
 \end{bmatrix}.
\end{align*}
Thus,
\[
 \phi'=\frac9{392}\omega-\frac{62383}{4268880}\omega R^2,\qquad
 R'=\frac1{98}R+\frac{1087}{118580}R^3.
\]

\subsection{Normal form}
Now we get back to the scale of the original variables,
\[
 \rr=\sqrt\mu\,R,\qquad T=\mu t,\qquad \theta=\omega t+\phi(T).
\]
We have
\begin{align*}
 \frac{\partial}{\partial T}\left(\frac{\rr}{\sqrt\mu}\right)
 &=\frac1{98}\frac{\rr}{\sqrt\mu}
    +\frac{1087}{118580}\left(\frac{\rr}{\sqrt\mu}\right)^3,\\
 \frac{\partial\phi}{\partial t}
 &=\frac9{392}\omega\mu-\frac{62383}{4268880}\omega\rr^2 .
\end{align*}
Since $d\theta/dt=\omega+d\phi/dt$, we get
\begin{equation}\label{normal3}
 \boxed{\begin{aligned}
 \frac{d\rr}{dt}&=\frac{\mu}{98}\rr+\frac{1087}{118580}\rr^3,\\
 \frac{d\theta}{dt}&=\omega\left(1+\frac9{392}\mu\right)
                   -\frac{62383}{4268880}\omega\rr^2,
 \end{aligned}}\qquad \mu=r-21 .
\end{equation}
Here, since $1087/118580>0$, the Hopf bifurcation of the fixed point
$(2\sqrt5,2\sqrt5,20)$ at $b=1$, $\sigma=3$, $r=21$ is subcritical.

We plot the bifurcation diagram of $\mu$ versus $\rr$ by setting
\[
 \frac{d\rr}{dt}=\frac{\mu\rr}{98}+\frac{1087}{118580}\rr^3=0.
\]
\begin{figure}[!ht]
\centering\includegraphics[width=.81\linewidth]{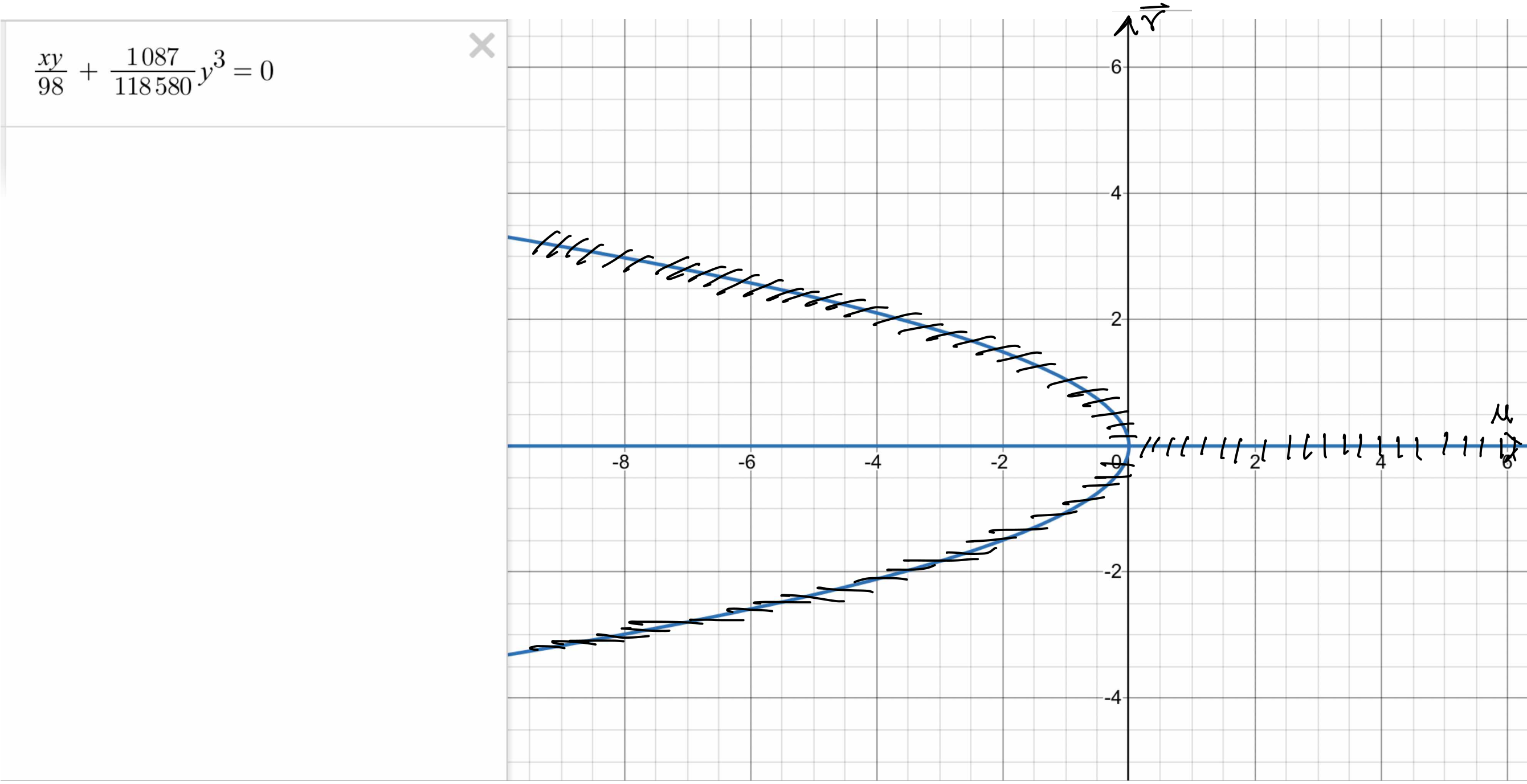}
\caption{Bifurcation diagram of $\mu$ versus $\rr$ for $b=1$, $\sigma=3$.}\label{diagram}
\end{figure}
Since the bifurcation is subcritical Hopf (or subcritical pitchfork in
the $\rr$ variable), we know how to shade the diagram. We could also
use the sign of $\partial f/\partial\rr$.

From Figure~\ref{diagram}, we see that for $\mu<0$ ($r<21$), we have
$\rr=0$ as a stable fixed point attracting nearby points, surrounded
by an unstable limit cycle of radius
\[
 \rr=\sqrt{\frac{-\mu}{98}\frac{118580}{1087}}
     =\frac{11}{1087}\sqrt{-10870\mu}.
\]
Points outside this limit cycle on some two-dimensional manifold will
be repelled whereas points inside will spiral into $\rr=0$, i.e., the
fixed point $(\sqrt{r-1},\sqrt{r-1},r-1)$. For $\mu>0$ ($r>21$),
$\rr=0$ is unstable. Almost any nearby point will spiral outward, the
exceptions being the fixed point and its one-dimensional stable manifold.

\newpage
\clearpage

\section{Numerical verification for \texorpdfstring{$b=1$ and $\sigma=3$}{b=1 and sigma=3}}
\subsection{Analytical prediction of the unstable limit cycle}
For a chosen $r_0<21$, take
\[
 \mu_0=r_0-21<0,\qquad \rr_0=\frac{11}{1087}\sqrt{-10870\mu_0}.
\]
For $|\mu_0|\ll1$, we get a close approximation to the unstable limit
cycle using the leading and second order solutions from the perturbation
analysis above. We had
\[
 \mu=r-21,\quad\tilde x=x-2\sqrt5,\quad\tilde y=y-2\sqrt5,\quad
 \tilde z=z-20,
\]
\begin{align*}
 \tilde x&=\sqrt\mu\,x_0(t,T)+\mu x_1(t,T)+\mu^{3/2}x_2(t,T)+\cdots,\\
 \tilde y&=\sqrt\mu\,y_0(t,T)+\mu y_1(t,T)+\mu^{3/2}y_2(t,T)+\cdots,\\
 \tilde z&=\sqrt\mu\,z_0(t,T)+\mu z_1(t,T)+\mu^{3/2}z_2(t,T)+\cdots,
 \qquad T=\mu t .
\end{align*}
Substituting \eqref{first} and \eqref{second} in
\eqref{expand}, we obtain
\begin{equation}\label{orbit3}
\begin{aligned}
 x={}&2\sqrt5+\rr_0\cos\theta+\frac{\mu_0}{4\sqrt5}\\
 &+\rr_0^2\left(-\frac{7\sqrt5}{200}+\frac{371\sqrt5}{14520}\cos2\theta
       +\frac{29\sqrt{30}}{10890}\sin2\theta\right)+O(|\mu_0|^{3/2}),\\[3pt]
 y={}&2\sqrt5+\rr_0\left(\cos\theta-\frac{\omega}{3}\sin\theta\right)
      +\frac{\mu_0}{4\sqrt5}\\
 &+\rr_0^2\left(-\frac{7\sqrt5}{200}+\frac{2041\sqrt5}{43560}\cos2\theta
       -\frac{19\sqrt{30}}{605}\sin2\theta\right)+O(|\mu_0|^{3/2}),\\[3pt]
 z={}&20+\rr_0\left(\frac4{\sqrt5}\cos\theta+
          \frac{2\omega}{3\sqrt5}\sin\theta\right)+\mu_0\\
 &+\rr_0^2\left(-\frac15+\frac{181}{1089}\cos2\theta
               +\frac{16\sqrt6}{363}\sin2\theta\right)+O(|\mu_0|^{3/2}).
\end{aligned}
\end{equation}

After plotting this approximation of the unstable limit cycle, we can
test that the points inside the limit cycle on some two-dimensional
manifold spiral into the fixed point $(\sqrt{r-1},\sqrt{r-1},r-1)$
whereas the points outside the limit cycle spiral out.

\subsection{Qualitative test}
At $r=20.95$, the fixed point is
$(\sqrt{19.95},\sqrt{19.95},19.95)\approx(4.4666,4.4666,19.95)$.
We take the initial condition $(4.47,4.47,20)$ and see how it evolves.
According to our prediction it should spiral into the fixed point.

At $r=21.05$, the fixed point is
$(\sqrt{20.05},\sqrt{20.05},20.05)\approx(4.4777,4.4777,20.05)$.
We again take the same initial condition. This time we expect it to
spiral away.
\clearpage
\begin{figure}[!ht]
\centering\includegraphics[width=.488\linewidth]{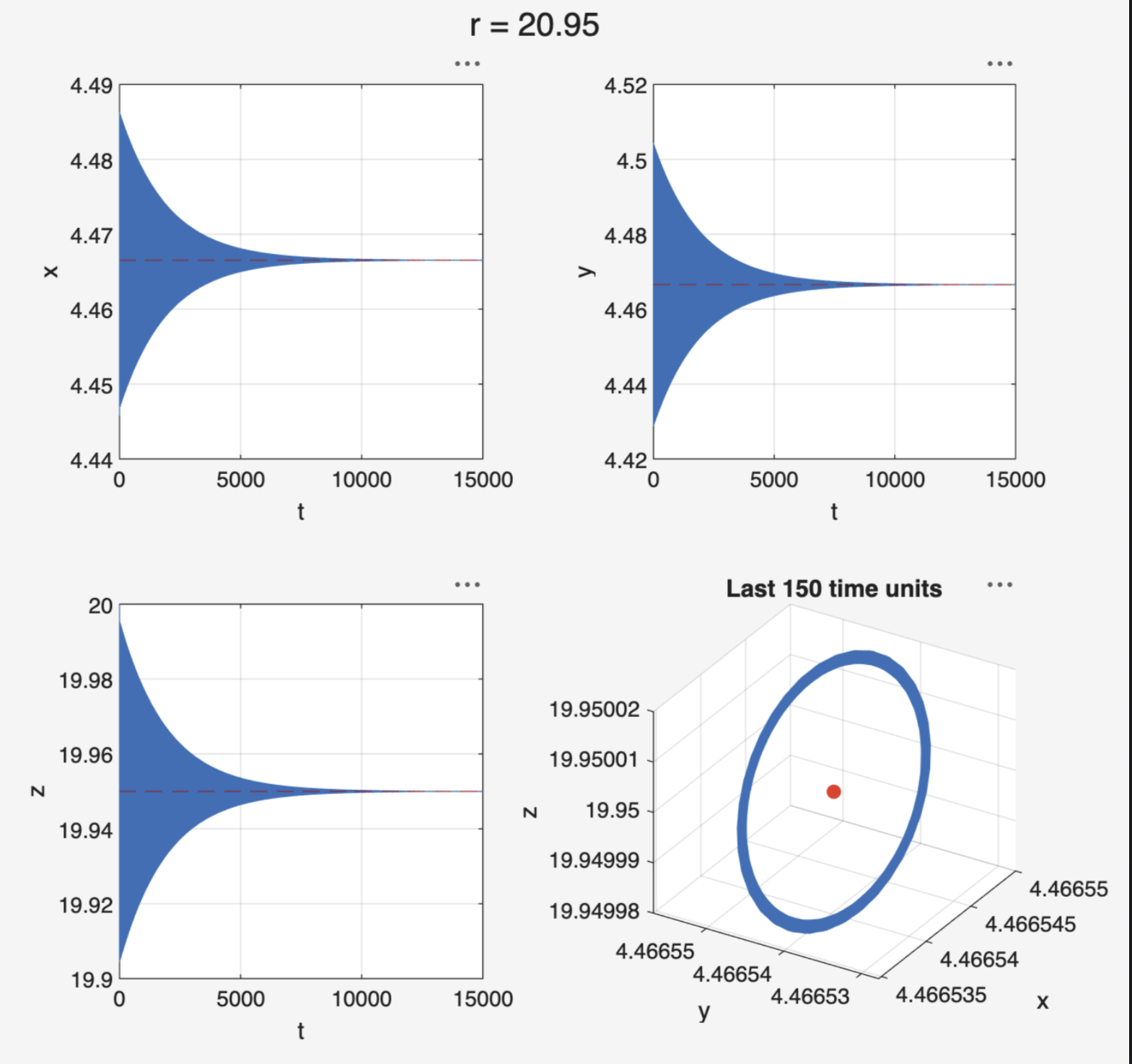}\hfill\includegraphics[width=.488\linewidth]{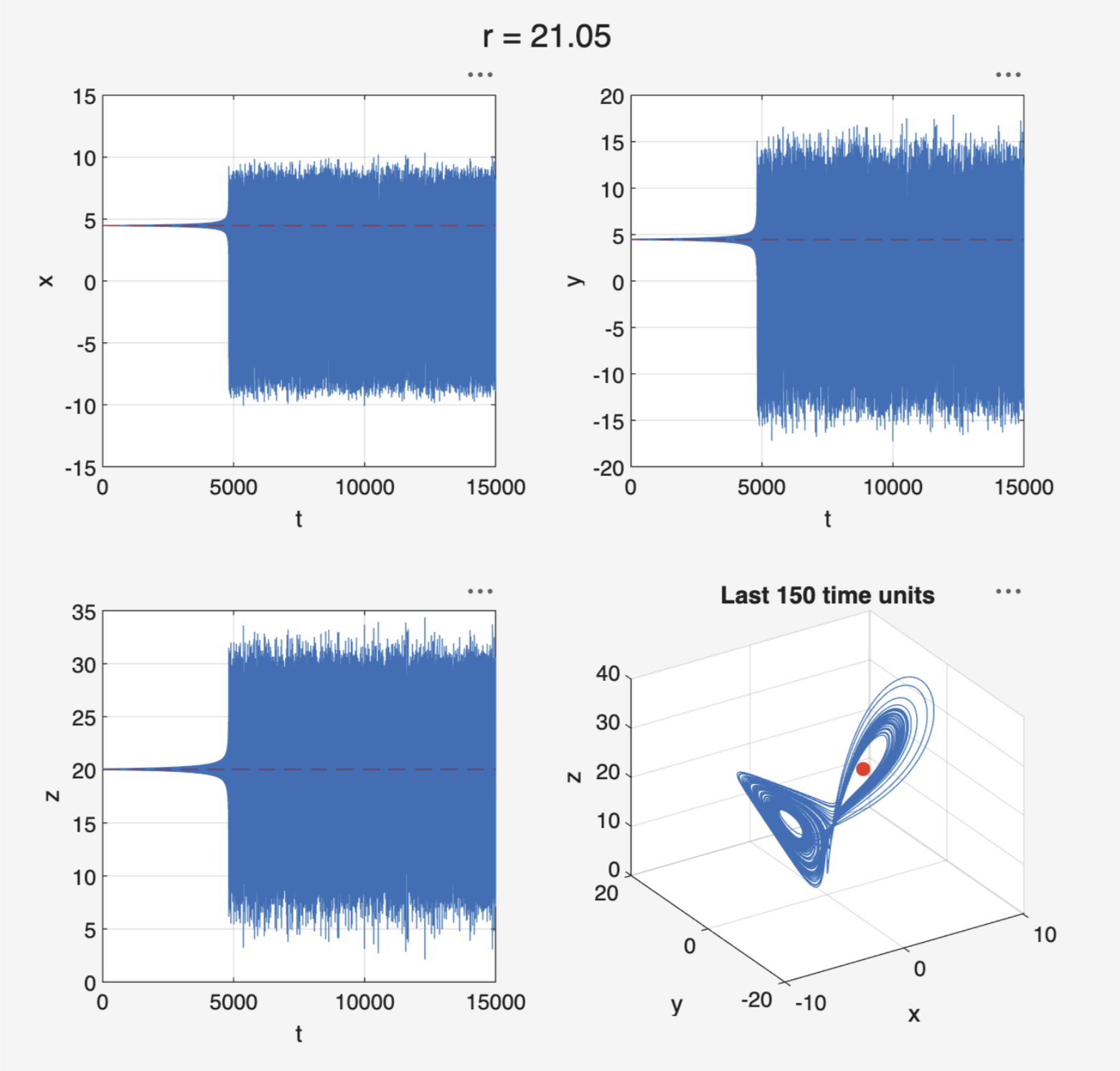}
\caption{Time evolution at $r=20.95$ (left) and $r=21.05$ (right).
The red dotted lines indicate the expected equilibrium
$(\sqrt{r-1},\sqrt{r-1},r-1)$.}\label{p3time}
\end{figure}

In the first case, from the first three subplots of
Figure~\ref{p3time}, it is pretty clear that we are converging to
equilibrium. The fourth subplot also shows spiraling into the red dot.

However, in the second case, the initial point is just oscillating
around the equilibrium with increasing amplitude, getting repelled
further and further from equilibrium each time. Suddenly it gets into
the strange attractor and gets trapped in the attractor. This is
a three-dimensional phenomenon, not allowed in two dimensions by the
Poincar\'e--Bendixson theorem for continuous systems.

\subsection{Quantitative test}
Since this is a subcritical Hopf bifurcation, the limit cycles are
unstable. To numerically determine the unstable limit cycle, we need
a more specialized numerical method than time evolution of an initial
condition.

We use the Newton--conjugate gradient (Newton--CG) method of
Yang \cite{yang}. Professor Yang provided the MATLAB code for
computing an unstable limit cycle in the Lorenz equations with $\sigma=10$, $b=8/3$ and $r=24$.
This limit cycle is located below the subcritical Hopf bifurcation
point $r_H\approx24.74$. The code plots the limit cycle, solution
error versus number of CG iterations, and solution error versus time.

The only changes I made in his code for computing the numerical
limit cycle were changing the parameters to $\sigma=3$, $b=1$ and
$r=20.95$. The code automatically adjusts $(x_c,y_c,z_c)$ and the
initial periodic curve based on $(x_c,y_c,z_c)$.

\clearpage
Next, for the analytical prediction, we take
\[
 \mu_0=20.95-21,\qquad
 \rr_0=\sqrt{\frac{-118580\mu_0}{98\times1087}},\qquad
 \omega=2\sqrt6 .
\]
We also implement \eqref{orbit3} in his code and compare the numerical
and analytical predictions of the unstable limit cycle.
\begin{figure}[!ht]
\centering
\includegraphics[width=.89\linewidth]{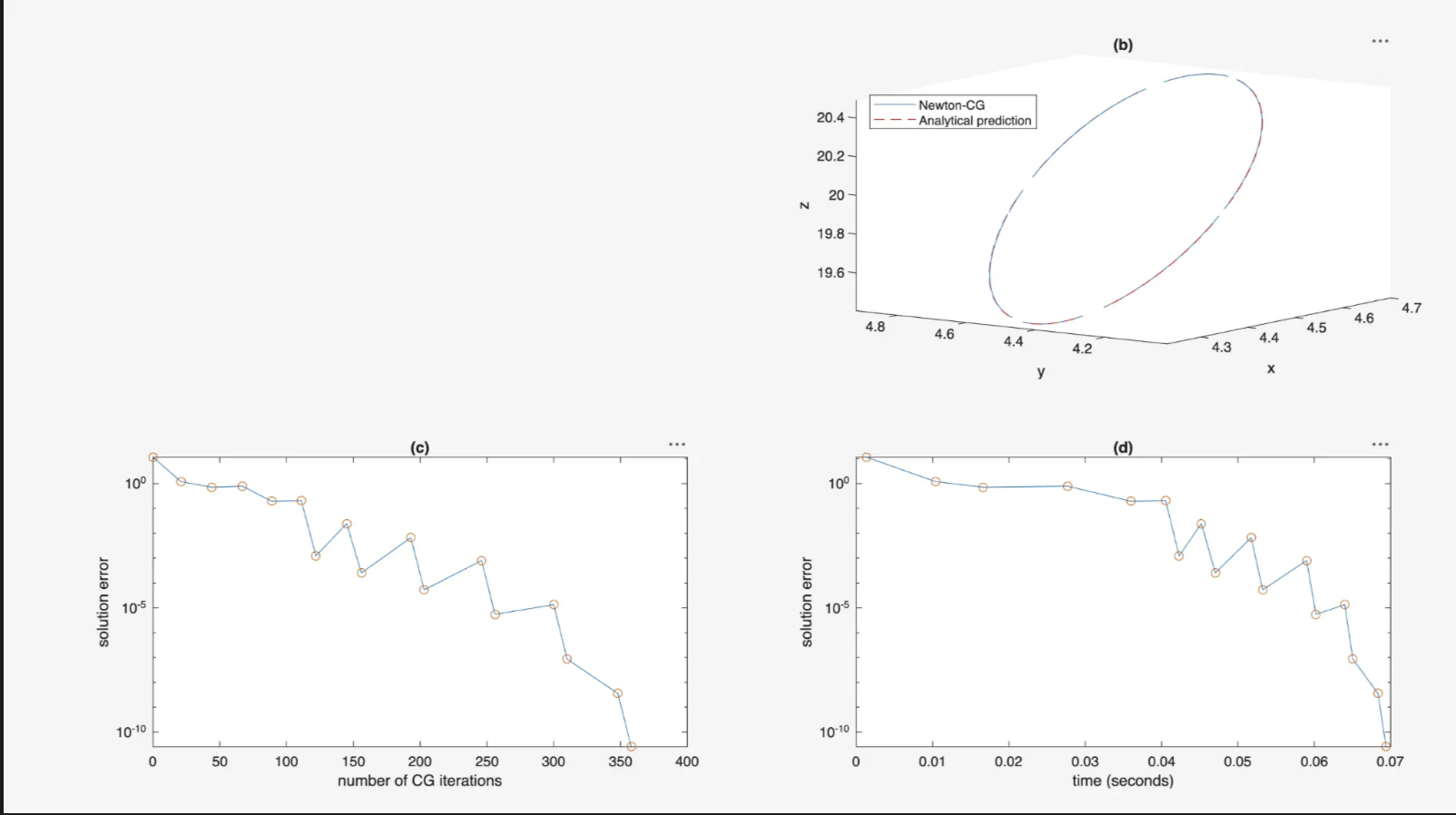}\par\medskip
\includegraphics[width=.488\linewidth]{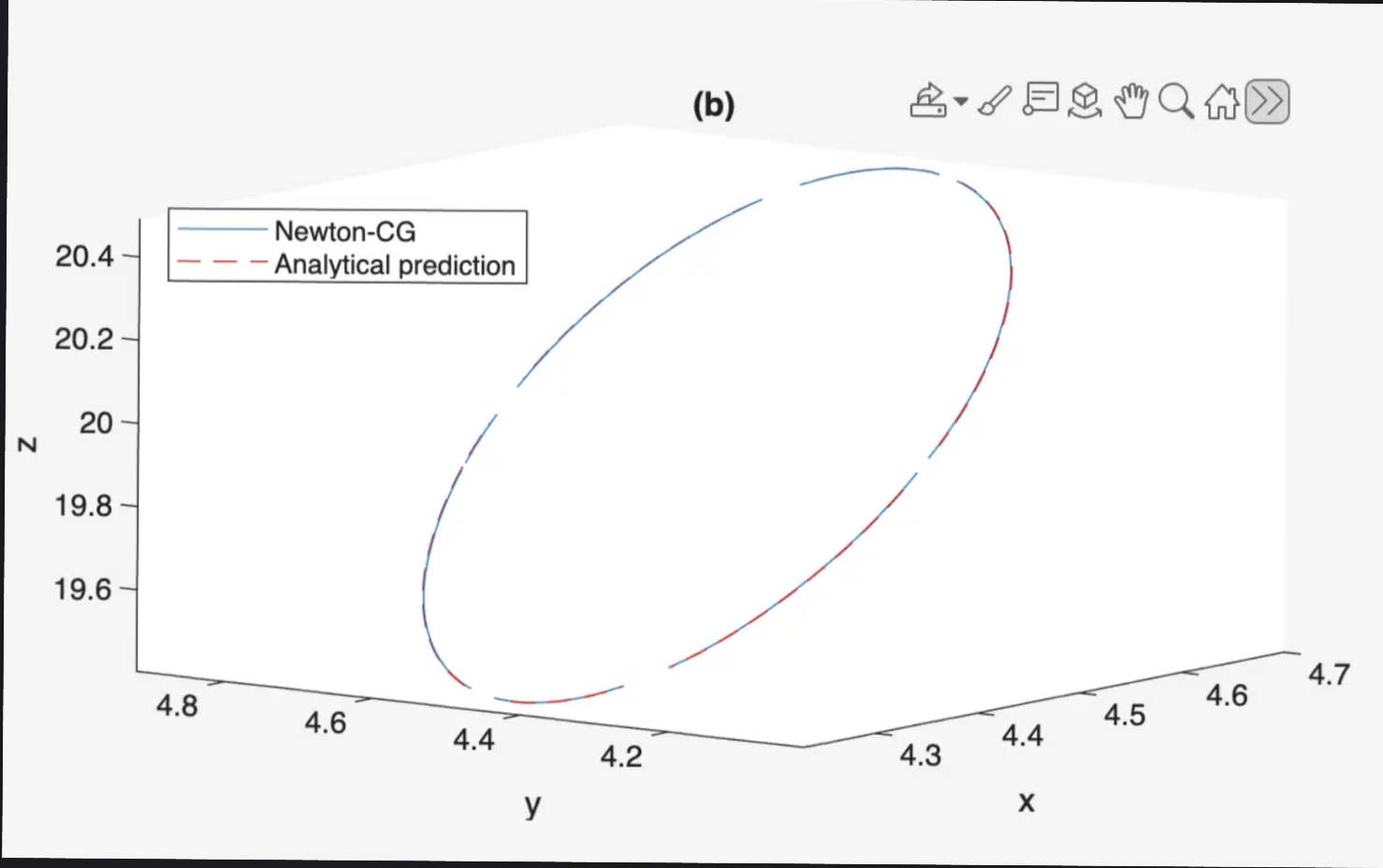}\hfill\includegraphics[width=.488\linewidth]{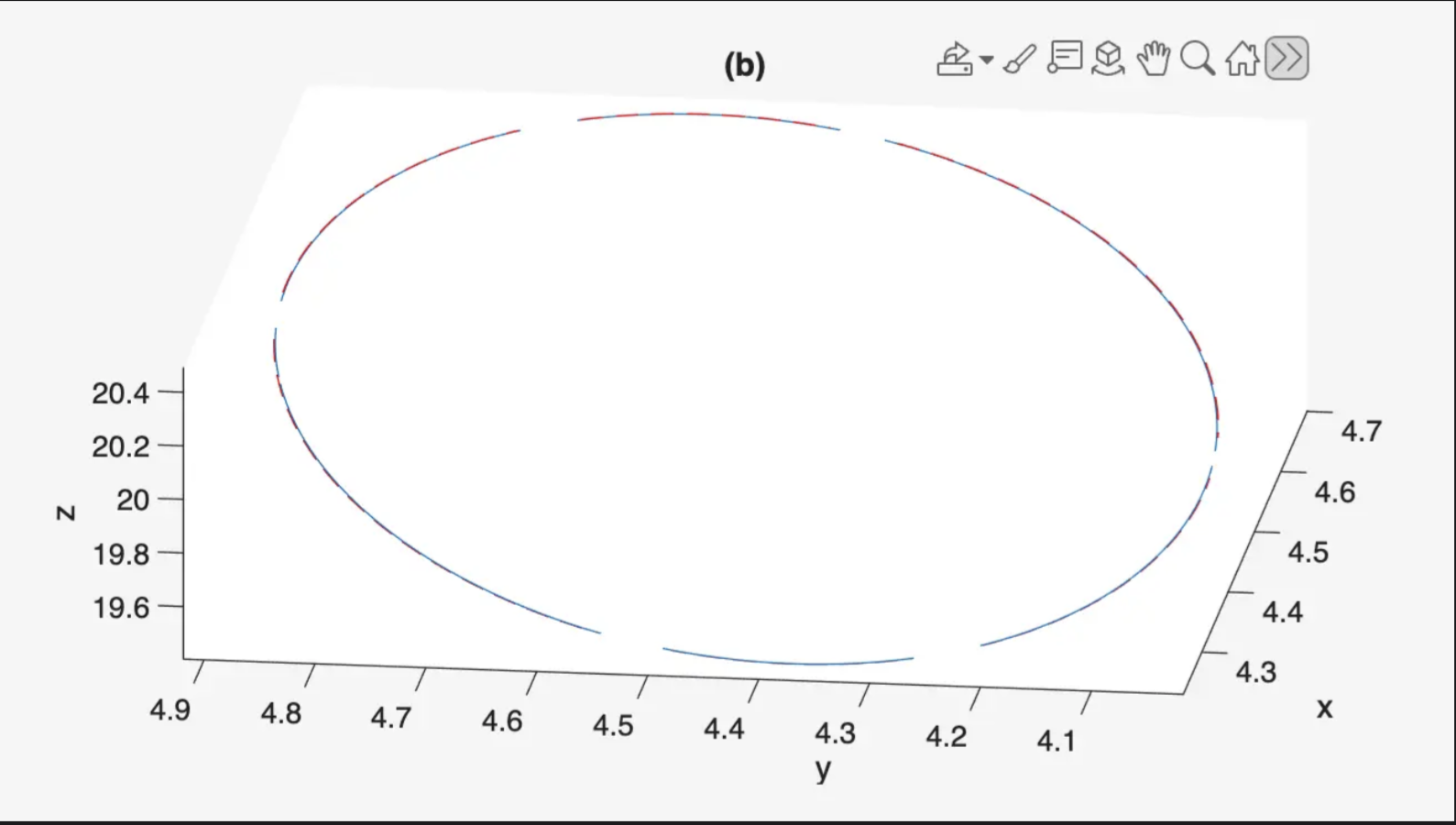}
\caption{Numerical and analytical predictions of the unstable limit
cycle for $b=1$, $\sigma=3$ and $r=20.95$. The last two plots show
the limit cycle from two different views.}\label{p3orbit}
\end{figure}
These results quantitatively verify the normal form for subcritical
Hopf bifurcation that we obtained in \eqref{normal3}.
\clearpage

\newpage

\section{Perturbation analysis for general parameters}\label{general}
Now, taking $b>0$ and $\sigma>b+1$, we proceed in a very similar
manner to show that the Hopf bifurcation at
\[
 r_H=\frac{\sigma(3+b+\sigma)}{\sigma-b-1},\qquad
 (x^*,y^*,z^*)=(\sqrt{b(r_H-1)},\sqrt{b(r_H-1)},r_H-1)
\]
is subcritical. We name $a=\sqrt{b(r_H-1)}$ and introduce
\[
 \mu=r-r_H,\qquad \tilde x=x-a,\quad \tilde y=y-a,\quad
 \tilde z=z-(r_H-1).
\]
Since $a^2+b=br_H$, we get
\begin{align*}
 \frac{d\tilde x}{dt}&=\sigma(\tilde y-\tilde x),\\
 \frac{d\tilde y}{dt}&=(\tilde x+a)(\mu-\tilde z+1)-(\tilde y+a)\\
 &=\tilde x-\tilde y+a\mu-a\tilde z+\mu\tilde x-\tilde x\tilde z,\\
 \frac{d\tilde z}{dt}&=(\tilde x+a)(\tilde y+a)-b(\tilde z+r_H-1)\\
 &=\tilde x\tilde y+a(\tilde x+\tilde y)-b\tilde z .
\end{align*}
Now, we use the same perturbation expansion \eqref{expand} with
$T=\mu t$. Collecting terms of the same order gives
\begin{align}
 O(\mu^{1/2})\quad&
 \begin{cases}
 x_{0t}-\sigma(y_0-x_0)=0,\\
 y_{0t}-x_0+y_0+az_0=0,\\
 z_{0t}-a(x_0+y_0)+bz_0=0,
 \end{cases}\label{g0}\\[4pt]
 O(\mu)\quad&
 \begin{cases}
 x_{1t}-\sigma(y_1-x_1)=0,\\
 y_{1t}-x_1+y_1+az_1=a-x_0z_0,\\
 z_{1t}-a(x_1+y_1)+bz_1=x_0y_0,
 \end{cases}\label{g1}\\[4pt]
 O(\mu^{3/2})\quad&
 \begin{cases}
 x_{2t}-\sigma(y_2-x_2)=-x_{0T},\\
 y_{2t}-x_2+y_2+az_2=-y_{0T}+x_0-x_0z_1-x_1z_0,\\
 z_{2t}-a(x_2+y_2)+bz_2=-z_{0T}+x_0y_1+x_1y_0 .
 \end{cases}\label{g2}
\end{align}

\subsection{Terms of order \texorpdfstring{$\mu^{1/2}$}{one half}}
From the first two equations of \eqref{g0},
\begin{equation}\label{y0z0}
 y_0=x_0+\frac1\sigma x_{0t},\qquad
 z_0=-\frac1{\sigma a}\big(x_{0tt}+(\sigma+1)x_{0t}\big).
\end{equation}
Substituting these in the third equation gives
\begin{align*}
 &-\frac1{\sigma a}(x_{0ttt}+(\sigma+1)x_{0tt})
 -a\left(2x_0+\frac{x_{0t}}{\sigma}\right)
 -\frac b{\sigma a}(x_{0tt}+(\sigma+1)x_{0t})=0 .
\end{align*}
This simplifies to
\[
 x_{0ttt}+(\sigma+b+1)x_{0tt}+[b(\sigma+1)+a^2]x_{0t}
                 +2a^2\sigma x_0=0.
\]
It is not at all a coincidence that the characteristic equation
\[
 \lambda^3+(\sigma+b+1)\lambda^2+
              (b(\sigma+1)+a^2)\lambda+2a^2\sigma=0
\]
matches \eqref{char} at $r=r_H$, knowing that $a=\sqrt{b(r_H-1)}$.
Thus, we already know two of the eigenvalues, $\lambda=\pm i\omega$.
Using $r_H-1=a^2/b$ in \eqref{omega} gives
\begin{equation}\label{generalomega}
 \omega^2=b(r_H+\sigma)=b(\sigma+1)+a^2
        =\frac{2\sigma a^2}{\sigma+b+1}.
\end{equation}
If we also define $H=\sigma+b+1$, then $2a^2\sigma=H\omega^2$.
This gives us quite a nice structure,
\[
 \lambda^3+H\lambda^2+\omega^2\lambda+H\omega^2
       =(\lambda+H)(\lambda^2+\omega^2)=0.
\]
Thus,
\[
 x_0=A(T)\cos(\omega t)+B(T)\sin(\omega t)+C(T)e^{-Ht}
     =R(T)\cos(\omega t+\phi(T))+C(T)e^{-Ht}.
\]
Note that $H>0$. Hence $e^{-Ht}$ is a decaying solution and, as we
did earlier, we ignore $Ce^{-Ht}$. With $R=R(T)$ and
$\theta=\omega t+\phi(T)$ we get
\begin{equation}\label{gfirst}
\begin{aligned}
 x_0&=R\cos\theta,\\
 y_0&=R\left(\cos\theta-\frac{\omega}{\sigma}\sin\theta\right),\\
 z_0&=\frac R{\sigma a}\left(\omega^2\cos\theta+
                     (\sigma+1)\omega\sin\theta\right).
\end{aligned}
\end{equation}

\subsection{Terms of order \texorpdfstring{$\mu$}{one}}
From \eqref{g1} we have
\begin{equation}\label{y1z1}
 y_1=x_1+\frac1{\sigma}x_{1t},\qquad
 z_1=-\frac1{a\sigma}\left(x_{1tt}+(\sigma+1)x_{1t}\right)
             +1-\frac{x_0z_0}a.
\end{equation}
Substituting $y_1$ and $z_1$ in the third equation of \eqref{g1} gives
\begin{align*}
 &x_{1ttt}+(b+\sigma+1)x_{1tt}+(b(\sigma+1)+a^2)x_{1t}+2a^2\sigma x_1\\
 &\qquad=a\sigma b-a\sigma x_0y_0-\sigma(bx_0z_0+\pt(x_0z_0)).
\end{align*}
At this point, let us define the following operator as it is going
to appear again,
\[
 \Liop=\frac{\partial^3}{\partial t^3}
       +H\frac{\partial^2}{\partial t^2}
       +\omega^2\frac{\partial}{\partial t}+H\omega^2 .
\]
Then,
\[
 \Liop x_1=a\sigma b-a\sigma x_0y_0-\sigma bx_0z_0-\sigma\pt(x_0z_0).
\]
Unlike how we did it for $b=1$, $\sigma=3$, here we first express
the entire right hand side in terms of $x_0$ and then only substitute
$x_0=R\cos\theta$. From \eqref{y0z0},
\begin{align*}
 \Liop x_1={}&a\sigma b-a\sigma x_0\left(x_0+\frac1\sigma x_{0t}\right)
  +\frac{bx_0}{a}\big(x_{0tt}+(\sigma+1)x_{0t}\big)\\
 &+\frac1a\pt\left[x_0\big(x_{0tt}+(\sigma+1)x_{0t}\big)\right].
\end{align*}
Using $x_{0tt}=-\omega^2 x_0$ gives
\begin{align*}
 \Liop x_1={}&a\sigma b-\frac{a^2\sigma+\omega^2(\sigma+b+1)}{a}x_0^2\\
 &+\frac{-a^2+b(\sigma+1)-2\omega^2}{a}x_0x_{0t}
     +\frac{\sigma+1}{a}(x_{0t})^2 .
\end{align*}
Now, using both relations for $\omega^2$ in \eqref{generalomega},
\begin{align}
 \Liop x_1
 &=a\sigma b-3\sigma ax_0^2+
         \left(-\frac{\omega^2}a-2a\right)x_0x_{0t}
         +\frac{\sigma+1}{a}(x_{0t})^2\notag\\
 &=a\sigma b+\frac1a\big[x_{0t}x_{0tt}
       +(\sigma+1)(x_{0t})^2\big]-2ax_0x_{0t}-3\sigma ax_0^2.
       \label{lx1}
\end{align}
Substituting $x_0=R\cos\theta$ and using the double angle formulas,
we obtain
\begin{align*}
 \Liop x_1={}&a\sigma b-3\sigma a R^2\frac{1+\cos2\theta}2
 +\left(\frac{\omega^2}a+2a\right)\omega R^2\frac{\sin2\theta}2\\
 &+\frac{(\sigma+1)\omega^2}{a}R^2\frac{1-\cos2\theta}2\\
 ={}&a\sigma b+R^2(F_0+F_c\cos2\theta+F_s\sin2\theta),
\end{align*}
where
\[
 F_0=\frac{(\sigma+1)\omega^2-3\sigma a^2}{2a},\quad
 F_c=-\frac{(\sigma+1)\omega^2+3\sigma a^2}{2a},\quad
 F_s=\frac{\omega(\omega^2+2a^2)}{2a}.
\]
Again, there is no resonance at this order. We seek a particular
solution of the form
\begin{equation}\label{x1}
 x_1=A_0+R^2(c+p\cos2\theta+q\sin2\theta).
\end{equation}
Plugging this ansatz in $\Liop x_1$ gives
\begin{align*}
 \Liop x_1={}&A_0H\omega^2+R^2\big[cH\omega^2+
       (-3H\omega^2p-6\omega^3q)\cos2\theta\\
 &\hspace{116pt}+(6\omega^3p-3H\omega^2q)\sin2\theta\big].
\end{align*}
Thus $A_0H\omega^2=\sigma ba$, $cH\omega^2=F_0$ and
\[
 \begin{bmatrix}-3H\omega^2&-6\omega^3\\6\omega^3&-3H\omega^2\end{bmatrix}
 \begin{bmatrix}p\\q\end{bmatrix}=\begin{bmatrix}F_c\\F_s\end{bmatrix}.
\]
Inverting this matrix gives
\begin{equation}\label{pq}
 p=\frac{-HF_c+2\omega F_s}{3\omega^2(H^2+4\omega^2)},\qquad
 q=\frac{-2\omega F_c-HF_s}{3\omega^2(H^2+4\omega^2)} .
\end{equation}
The expressions for $p$ and $q$ look quite complicated, but we can
simplify those for $A_0$ and $c$,
\begin{align*}
 A_0&=\frac{\sigma ba}{H\omega^2}=\frac{\sigma ba}{2a^2\sigma}
 =\frac b{2a},\\
 c&=\frac{F_0}{H\omega^2}
 =\frac{(\sigma+1)\omega^2-3\sigma a^2}{2aH\omega^2}
 =\frac{2(\sigma+1)-3H}{4aH}=-\frac{\sigma+3b+1}{4aH}.
\end{align*}
Just a note here that every expression till now checks out with the
specific case of $b=1$, $\sigma=3$. We have computed $x_1$, but we
will not compute $y_1$ and $z_1$ yet since we can use \eqref{y1z1}
to express them in terms of $x_1$.

\subsection{Terms of order \texorpdfstring{$\mu^{3/2}$}{three halves}}
Again, we eliminate $y_2,z_2$ from the third equation of \eqref{g2}.
From the first two equations,
\begin{align*}
 y_2&=x_2+\frac1\sigma x_{2t}+\frac1\sigma x_{0T},\\
 z_2&=-\frac1a(y_{2t}-x_2+y_2)+\frac1a(-y_{0T}+x_0-x_0z_1-x_1z_0)\\
 &=-\frac1{a\sigma}\big(x_{2tt}+(\sigma+1)x_{2t}\big)\\
 &\quad+\frac1a\left(-\frac1\sigma x_{0tT}-\frac1\sigma x_{0T}
              -y_{0T}+x_0-x_0z_1-x_1z_0\right).
\end{align*}
Substituting these in $z_{2t}-a(x_2+y_2)+bz_2=-z_{0T}+x_0y_1+x_1y_0$,
we get
\begin{align*}
 \Liop x_2={}&-x_{0ttT}-(b+1)x_{0tT}-\sigma y_{0tT}+\sigma x_{0t}
              -(a^2+b)x_{0T}\\
 &+b\sigma x_0-b\sigma y_{0T}+a\sigma z_{0T}
    -\sigma\pt(x_0z_1+x_1z_0)\\
 &-b\sigma(x_0z_1+x_1z_0)-a\sigma(x_0y_1+x_1y_0).
\end{align*}
We will make a few simplifications before we actually plug in values.
Using \eqref{y0z0} and \eqref{y1z1}, we have
\begin{align*}
 -\sigma y_{0tT}&=-\sigma x_{0tT}+\omega^2x_{0T},\\
 -b\sigma y_{0T}&=-b\sigma x_{0T}-bx_{0tT},\\
 a\sigma z_{0T}&=\omega^2 x_{0T}-(\sigma+1)x_{0tT},\\
 -a\sigma(x_0y_1+x_1y_0)&=-2a\sigma x_0x_1-a(x_0x_{1t}+x_1x_{0t}).
\end{align*}
Also,
\begin{align*}
 x_0z_1+x_1z_0
 ={}&-\frac{x_0}{a\sigma}(x_{1tt}+(\sigma+1)x_{1t})
          +x_0-\frac{x_0^2z_0}a\\
 &-\frac{x_1}{a\sigma}(x_{0tt}+(\sigma+1)x_{0t}).
\end{align*}
Substituting for $z_0$, differentiating with respect to $t$ and
using $x_{0tt}=-\omega^2x_0$, $H\omega^2=2\sigma a^2$ and
$b(\sigma+1)=\omega^2-a^2$, we obtain
\begin{align*}
 \Liop x_2={}&2\omega^2x_{0T}-2Hx_{0tT}-4a\sigma x_0x_1
             -2a(x_0x_{1t}+x_1x_{0t})\\
 &+\frac{x_0}a(Hx_{1tt}+x_{1ttt})
    +\frac1a\big[2(\sigma+1)x_{0t}x_{1t}+x_{0t}x_{1tt}\big]\\
 &+2\sigma x_0^3+\left(1+\frac{2\omega^2}{a^2}\right)x_0^2x_{0t}
    -\frac{2(\sigma+1)}{a^2}x_0(x_{0t})^2 .
\end{align*}
The reason for keeping $x_{1ttt}+Hx_{1tt}$ together is that we can
now use \eqref{lx1} to write
\begin{align*}
 x_{1ttt}+Hx_{1tt}
 &=-\omega^2x_{1t}-H\omega^2x_1+a\sigma b
 -\frac{\omega^2}a x_0x_{0t}+\frac{\sigma+1}a(x_{0t})^2\\
 &\quad-2ax_0x_{0t}-3\sigma ax_0^2 .
\end{align*}
Thus,
\begin{equation}\label{lx2}
\begin{split}
 \Liop x_2={}&2\omega^2x_{0T}-2Hx_{0tT}-6a\sigma x_0x_1+\sigma bx_0\\
 &-2a(x_0x_{1t}+x_1x_{0t})\\
 &+\frac1a\big[-\omega^2x_0x_{1t}
                 +2(\sigma+1)x_{0t}x_{1t}+x_{0t}x_{1tt}\big]\\
 &-\sigma x_0^3+\left(\frac{\omega^2}{a^2}-1\right)x_0^2x_{0t}
    -\frac{\sigma+1}{a^2}x_0(x_{0t})^2 .
\end{split}
\end{equation}
This form finally looks simple enough for us to proceed ahead.
Substitute $x_0=R\cos\theta$ and $x_1=A_0+R^2(c+p\cos2\theta+q\sin2\theta)$
in \eqref{lx2}. We use \eqref{trig} together with
\begin{align*}
 \cos^3\theta&=\frac{\cos3\theta+3\cos\theta}{4},\\
 \sin\theta\cos^2\theta&=\sin\theta-\sin^3\theta
            =\frac{\sin\theta+\sin3\theta}{4},\\
 \cos\theta\sin^2\theta&=\cos\theta-\cos^3\theta
            =\frac{\cos\theta-\cos3\theta}{4}.
\end{align*}
Using these formulas, we obtain
\begin{align*}
 \Liop x_2={}&\cos\theta\left(2\omega^2 R'+2HR\omega\phi'
                          +\sigma bR-6a\sigma A_0 R+ER^3\right)\\
 &+\sin\theta\left(-2\omega^2R\phi'+2H\omega R'
                          +2aA_0R\omega+DR^3\right)\\
 &+\text{third-harmonic terms},
\end{align*}
where
\begin{equation}\label{ed}
\begin{aligned}
 E={}&-6a\sigma c+p\left(-3a\sigma+\frac{2\omega^2(\sigma+1)}a\right)
       +q\left(-a\omega+\frac{\omega^3}a\right)
       -\frac34\sigma-\frac{(\sigma+1)\omega^2}{4a^2},\\
 D={}&2a\omega c+p\left(a\omega-\frac{\omega^3}a\right)
       +q\left(-3a\sigma+\frac{2\omega^2(\sigma+1)}a\right)
       +\frac{\omega}4-\frac{\omega^3}{4a^2}.
\end{aligned}
\end{equation}
Now, using $A_0=b/(2a)$ and setting the coefficients of $\cos\theta$
and $\sin\theta$ equal to zero for suppression of resonance, we get
\begin{align*}
 2\omega^2R'+2HR\omega\phi'&=2\sigma bR-ER^3,\\
 2H\omega R'-2\omega^2R\phi'&=-b\omega R-DR^3.
\end{align*}
In matrix form,
\[
 \begin{bmatrix}2\omega^2&2HR\omega\\2H\omega&-2\omega^2R\end{bmatrix}
 \begin{bmatrix}R'\\\phi'\end{bmatrix}
 =\begin{bmatrix}2\sigma b\\-b\omega\end{bmatrix}R
  +\begin{bmatrix}-E\\-D\end{bmatrix}R^3.
\]
Thus,
\begin{align*}
 \begin{bmatrix}R'\\ \phi'\end{bmatrix}
 &=\frac1{-4\omega^2R(\omega^2+H^2)}
 \begin{bmatrix}-2\omega^2R&-2HR\omega\\-2H\omega&2\omega^2\end{bmatrix}
 \left(\begin{bmatrix}2\sigma b\\-b\omega\end{bmatrix}R
       +\begin{bmatrix}-E\\-D\end{bmatrix}R^3\right).
\end{align*}
We obtain
\begin{equation}\label{slow}
 R'=\alpha R+\beta R^3,\qquad \phi'=\eta+\psi R^2,
\end{equation}
where
\begin{equation}\label{coeff}
\begin{aligned}
 \alpha&=\frac{2\sigma b-bH}{2(\omega^2+H^2)}
          =\frac{b(\sigma-b-1)}{2(\omega^2+H^2)}>0,\\
 \beta&=-\frac{\omega E+HD}{2\omega(\omega^2+H^2)},\\
 \eta&=\frac{b(2\sigma H+\omega^2)}{2\omega(\omega^2+H^2)},\qquad
 \psi=\frac{-HE+\omega D}{2\omega(\omega^2+H^2)} .
\end{aligned}
\end{equation}

\newpage

\section{The sign of the cubic coefficient and the normal form}
Before proceeding ahead, we would also like to determine the sign
of $\beta$, as will be needed later. From \eqref{generalomega} and
\eqref{hopf},
\[
 \omega^2=b(r_H+\sigma)
 =b\left(\frac{\sigma(3+b+\sigma)}{\sigma-b-1}+\sigma\right)
 =\frac{2b\sigma(\sigma+1)}{\sigma-b-1}.
\]
From \eqref{coeff} we have
\[
 \beta=-\frac1{2(H^2+\omega^2)}\left(E+\frac H\omega D\right).
\]
Using \eqref{ed} and collecting terms, we get
\begin{equation}\label{grouped}
\begin{split}
 \beta=-\frac1{2(H^2+\omega^2)}\bigg[&
 2ac(H-3\sigma)
 +\left\{H-3\sigma+\frac{\omega^2}{a^2}(2\sigma+2-H)\right\}ap\\
 &+\left\{-\omega^2-3H\sigma+\frac{\omega^4}{a^2}
            +\frac{2\omega^2}{a^2}H(\sigma+1)\right\}\frac{aq}{\omega}\\
 &+\frac{H-3\sigma}{4}-\frac{\omega^2}{a^2}\frac{H+\sigma+1}{4}\bigg].
\end{split}
\end{equation}
We are trying to eliminate $a$, since it depends on other more basic
variables, so that we have fewer variables involved. We can use
$H\omega^2=2\sigma a^2$ to get
\[
 \frac{\omega^2}{a^2}=\frac{2\sigma}{H},\qquad
 ac=-\frac{\sigma+3b+1}{4H}=-\frac{3H-2\sigma-2}{4H}.
\]
Next, from \eqref{pq},
\begin{align*}
 ap&=\frac{H[(\sigma+1)\omega^2+3\sigma a^2]+2\omega^2(\omega^2+2a^2)}
                {6\omega^2(H^2+4\omega^2)}\\
   &=\frac{2\sigma H(\sigma+1)+H(3\sigma H+4\omega^2)+4\sigma\omega^2}
                {12\sigma(H^2+4\omega^2)}\\
   &=\frac{\sigma H(2\sigma+2+3H)+4\omega^2(H+\sigma)}
                {12\sigma(H^2+4\omega^2)}.
\end{align*}
Lastly,
\begin{align*}
 q&=\frac{\omega^3(2\sigma+2-H)+a^2\omega(6\sigma-2H)}
             {6a\omega^2(H^2+4\omega^2)}\\
  &=\frac{2\sigma\omega(2\sigma+2-H)+H\omega(6\sigma-2H)}
             {12a\sigma(H^2+4\omega^2)},\\
 \frac{aq}{\omega}&=\frac{2\sigma(\sigma+1)+H(2\sigma-H)}
                   {6\sigma(H^2+4\omega^2)}.
\end{align*}

Using these in \eqref{grouped} gives
\begin{align*}
 \beta=-\frac1{2(H^2+\omega^2)}\bigg[&
 \frac{(3H-2\sigma-2)(3\sigma-H)}{2H}\\
 &+\left\{H-3\sigma+\frac{2\sigma}H(2\sigma+2-H)\right\}
       \frac{\sigma H(2\sigma+2+3H)+4\omega^2(H+\sigma)}
            {12\sigma(H^2+4\omega^2)}\\
 &+\left\{-\omega^2-3H\sigma+\frac{2\sigma\omega^2}H+4\sigma(\sigma+1)\right\}
       \frac{2\sigma(\sigma+1)+H(2\sigma-H)}
            {6\sigma(H^2+4\omega^2)}\\
 &+\frac{H-3\sigma}4-\frac{2\sigma}H\frac{H+\sigma+1}4\bigg].
\end{align*}
Expanding and taking the common denominator, we get
\begin{align*}
 \beta={}&\frac{-1}{24\sigma H(H^2+\omega^2)(H^2+4\omega^2)}
 \Big[3\sigma(H^2+4\omega^2)
      \big(-5H^2+(17\sigma+4)H-14\sigma(\sigma+1)\big)\\
 &\quad+H\big\{\sigma(-6H^2+9H^3)+\sigma^2(-33H^2+6H+24)
                        +\sigma^3(6H+48)+24\sigma^4\\
 &\hspace{52pt}+6\omega^2H^2+\omega^2\sigma(-24H+12)
       +24\omega^2\sigma^2/H+24\omega^2\sigma^3/H\big\}\Big].
\end{align*}
Let us collect the terms with and without $\omega^2$ in the numerator.

\subsection{Terms without \texorpdfstring{$\omega^2$}{omega squared}}
We have
\begin{align*}
 &3\sigma H^2(-5H^2+17\sigma H+4H-14\sigma^2-14\sigma)
                   +\sigma H^3(-6+9H)\\
 &\quad+\sigma^2 H(-33H^2+6H+24)+\sigma^3 H(6H+48)+24\sigma^4H\\
 &=-6\sigma H^4+6\sigma(3\sigma+1)H^3-36\sigma^2(\sigma+1)H^2
           +24\sigma^2(\sigma+1)^2H\\
 &=-6\sigma H\big[H^3-(3\sigma+1)H^2+6\sigma(\sigma+1)H
                    -4\sigma(\sigma+1)^2\big]\\
 &=-6\sigma H\big[H(H^2-2\sigma H+4\sigma(\sigma+1))\\
 &\hspace{80pt}-(\sigma+1)(H^2-2\sigma H+4\sigma(\sigma+1))\big]\\
 &=-6\sigma H(H^2-2\sigma H+4\sigma(\sigma+1))(H-(\sigma+1)).
\end{align*}
This factorization was suggested by AI (ChatGPT). But since $H=\sigma+b+1$,
the last expression is
\[
 -6\sigma bH\big(H^2-2\sigma H+4\sigma(\sigma+1)\big).
\]

\subsection{Terms with \texorpdfstring{$\omega^2$}{omega squared}}
The coefficient of $\omega^2$ is
\begin{align*}
 &12\sigma(-5H^2+17\sigma H+4H-14\sigma^2-14\sigma)
   +6H^3+\sigma H(-24H+12)+24\sigma^2+24\sigma^3\\
 &=6H^3-84\sigma H^2+H(204\sigma^2+60\sigma)-144\sigma^3-144\sigma^2\\
 &=6\big[H^3-14\sigma H^2+(34\sigma+10)\sigma H-24\sigma^2(\sigma+1)\big].
\end{align*}
Thus,
\[
 \beta=\frac{\begin{gathered}
 \sigma bH(H^2-2\sigma H+4\sigma(\sigma+1))\\
 +\omega^2(-H^3+14\sigma H^2-(34\sigma+10)\sigma H+24\sigma^2(\sigma+1))
 \end{gathered}}{4\sigma H(H^2+\omega^2)(H^2+4\omega^2)}.
\]

\subsection{Using the conditions on \texorpdfstring{$b$ and $\sigma$}{the parameters}}
Recall the conditions we set initially for Hopf bifurcation,
$b>0$ and $\sigma>b+1$. To be able to use the second condition,
we define $d=\sigma-b-1>0$. Using $\omega^2=2b\sigma(\sigma+1)/d$
we obtain
\begin{equation}\label{betag}
 \beta=b\left[\frac{\begin{gathered}
 dH(H^2-2\sigma H+4\sigma(\sigma+1))\\
 +2(\sigma+1)(-H^3+14\sigma H^2-(34\sigma+10)\sigma H+24\sigma^2(\sigma+1))
 \end{gathered}}{4dH(H^2+\omega^2)(H^2+4\omega^2)}\right].
\end{equation}
Here, $\sigma$ and $H$ have to be greater than $1$, but $d$ and $b$
only have to be greater than $0$ and can go as low as they want.
Thus, to make it easier to determine the sign of $\beta$, we would
prefer to write everything in terms of $d$ and $b$. We use
\[
 \sigma=d+b+1,\qquad H=\sigma+b+1=d+2b+2.
\]
Also, $4dH(H^2+\omega^2)(H^2+4\omega^2)>0$. Thus, we only need
to look at the numerator. Substituting for $\sigma$ and $H$ and
doing the algebra using Wolfram Alpha, we get
\begin{align*}
 &dH(H^2-2\sigma H+4\sigma(\sigma+1))\\
 &\quad=3d^4+d^3(12b+16)+d^2(16b^2+44b+28)
                 +d(8b^3+32b^2+40b+16)
\end{align*}
and
\begin{align*}
 &2(\sigma+1)(-H^3+14\sigma H^2-(34\sigma+10)\sigma H+24\sigma^2(\sigma+1))\\
 &\quad=6d^4+d^3(6b+40)+d^2(4b^2+72b+96)
              +d(12b^3+84b^2+168b+96)\\
 &\qquad+8b^4+48b^3+104b^2+96b+32 .
\end{align*}
Thus,
\begin{equation}\label{positive}
 \beta=b\left[\frac{\begin{gathered}
 9d^4+d^3(18b+56)+d^2(20b^2+116b+124)\\
 +d(20b^3+116b^2+208b+112)+8b^4+48b^3+104b^2+96b+32
 \end{gathered}}{4dH(H^2+\omega^2)(H^2+4\omega^2)}\right].
\end{equation}
Now, here every term is positive for $b>0$, $d>0$.
Hence, whenever $b>0$ and $\sigma>b+1$, we have $\beta>0$.

\subsection{Normal form for general parameters}
We return to \eqref{slow} and get back to the scale of the original
variables, $\rr=\sqrt\mu\,R$, $T=\mu t$, $\theta=\omega t+\phi(T)$.
We have
\[
 \frac{\partial}{\partial T}\left(\frac{\rr}{\sqrt\mu}\right)
   =\alpha\left(\frac{\rr}{\sqrt\mu}\right)
    +\beta\left(\frac{\rr}{\sqrt\mu}\right)^3,\qquad
 \frac{\partial\phi}{\partial T}=\eta+\psi\frac{\rr^2}{\mu}.
\]
Thus,
\begin{equation}\label{normal}
 \boxed{\begin{aligned}
 \frac{d\rr}{dt}&=\mu\alpha\rr+\beta\rr^3,\\
 \frac{d\theta}{dt}&=(\omega+\mu\eta)+\psi\rr^2,
 \end{aligned}}\qquad
 \mu=r-r_H,\qquad r_H=\frac{\sigma(3+b+\sigma)}{\sigma-b-1}.
\end{equation}
Since $\beta>0$, the Hopf bifurcation of the fixed point
$(\sqrt{b(r_H-1)},\sqrt{b(r_H-1)},r_H-1)$ is subcritical.

The fixed points of the amplitude equation are obtained by solving
$f(\rr)=\mu\alpha\rr+\beta\rr^3=0$. To determine their stability we use
\[
 \frac{df}{d\rr}=\mu\alpha+3\beta\rr^2.
\]
At $\rr=0$ we have $f'(0)=\mu\alpha$, which is negative for $\mu<0$
and positive for $\mu>0$ since $\alpha>0$. For $\mu<0$ we also have
\[
 \rr^*=\sqrt{\frac{-\mu\alpha}{\beta}},\qquad
 f'(\rr^*)=\mu\alpha+3\beta\left(\frac{-\mu\alpha}{\beta}\right)
          =-2\mu\alpha>0 .
\]
Thus, for $r<r_H$ we have a stable fixed point surrounded by an
unstable limit cycle of leading order amplitude $\rr^*$. For $r>r_H$
we have an unstable fixed point.

Let us use this general case to check the special case of $\sigma=3$,
$b=1$, $r_H=21$. Then $H=5$, $d=1$, $\omega^2=24$. Using
\eqref{coeff} and \eqref{betag}, we get
\[
 \alpha=\frac{1(3-1-1)}{2(24+25)}=\frac1{98},\qquad
 \beta=\frac{1087}{118580}.
\]
Hence,
\[
 \frac{d\rr}{dt}=\frac{\mu}{98}\rr+\frac{1087}{118580}\rr^3,
\]
which is exactly what we obtained earlier in \eqref{normal3}.

\newpage

\section{Verification for the Lorenz parameters}
Now, let us verify our general result for the Lorenz parameters. We take
\[
 \sigma=10,\qquad b=\frac83,\qquad
 r_H=\frac{10(10+\frac83+3)}{10-\frac83-1}
     =\frac{470}{19}\approx24.74 .
\]
At the Hopf bifurcation, the fixed point is
\[
 C_1=\left(\sqrt{\frac{3608}{57}},\sqrt{\frac{3608}{57}},\frac{451}{19}\right).
\]
In this case,
\[
 H=\sigma+b+1=\frac{41}3,\quad d=\sigma-b-1=\frac{19}3,\quad
 \omega^2=\frac{2b\sigma(\sigma+1)}{\sigma-b-1}=\frac{1760}{19}.
\]
Substituting in \eqref{coeff} and \eqref{betag}, we obtain
\[
 \alpha=\frac{\frac83(10-\frac83-1)}
 {2(\frac{1760}{19}+\frac{1681}9)}=\frac{1444}{47779},
 \qquad \beta=\frac{721\,885\,962}{186\,684\,927\,761}.
\]
Thus, for the Lorenz parameters,
\begin{equation}
 \frac{d\rr}{dt}=\frac{1444}{47779}\mu\rr+
       \frac{721\,885\,962}{186\,684\,927\,761}\rr^3.
\end{equation}
We have already proved using the general form that the bifurcation is
subcritical and we can see here as well that $\beta>0$. The leading
order amplitude of the unstable limit cycle is
\[
 \rr^*=\sqrt{\frac{-\mu\alpha}{\beta}}
       =\sqrt{-\mu\times\frac{148\,475\,842}{18\,996\,999}}.
\]

\subsection{Approximation of the unstable limit cycle}
For sufficiently small $\mu>0$, say $r=24.75$, a point near the
fixed point will spiral out. An exception is the one-dimensional
stable manifold which we saw as the exponentially decaying solution
during perturbation analysis.

For sufficiently small $\mu<0$, we first try to plot the unstable
limit cycle. Say we choose $r_0=24.735<470/19$. Take
\[
 \mu_0=r_0-\frac{470}{19}<0,\qquad
 \rr_0=\sqrt{-\mu_0\times\frac{148\,475\,842}{18\,996\,999}} .
\]
As $|\mu_0|\ll1$, we get a very close approximation to the unstable
limit cycle using the leading and second order solutions. We already
have $x_0,y_0,z_0$ from \eqref{gfirst} and
\[
 x_1=A_0+R^2(c+p\cos2\theta+q\sin2\theta).
\]
Here, as obtained earlier,
\begin{align*}
 A_0&=\frac{b}{2a},\qquad c=-\frac{\sigma+3b+1}{4aH},\qquad a=\sqrt{b(r_H-1)},\\
 p&=\frac{-HF_c+2\omega F_s}{3\omega^2(H^2+4\omega^2)},\qquad
 q=\frac{-2\omega F_c-HF_s}{3\omega^2(H^2+4\omega^2)},\\
 F_c&=-\frac{(\sigma+1)\omega^2+3\sigma a^2}{2a},\qquad
 F_s=\frac{\omega(\omega^2+2a^2)}{2a}.
\end{align*}
From \eqref{y1z1}, we have
\[
 y_1=x_1+\frac1\sigma\frac{\partial x_1}{\partial t},\qquad
 z_1=-\frac1{a\sigma}\left(\frac{\partial^2 x_1}{\partial t^2}
       +(\sigma+1)\frac{\partial x_1}{\partial t}\right)
       +1-\frac{x_0z_0}a .
\]
Thus,
\begin{align*}
 y_1={}&A_0+R^2(c+p\cos2\theta+q\sin2\theta)\\
       &+\frac{2\omega R^2}{\sigma}(-p\sin2\theta+q\cos2\theta)\\
     ={}&A_0+R^2\left[c+\left(p+\frac{2\omega q}\sigma\right)\cos2\theta
                    +\left(q-\frac{2\omega p}\sigma\right)\sin2\theta\right].
\end{align*}
Similarly,
\begin{align*}
 z_1={}&-\frac{R^2}{a\sigma}\big[-4\omega^2(p\cos2\theta+q\sin2\theta)
      +2\omega(\sigma+1)(-p\sin2\theta+q\cos2\theta)\big]\\
      &+1-\frac{R^2}{\sigma a^2}
      \left(\omega^2\cos^2\theta+(\sigma+1)\omega\sin\theta\cos\theta\right)\\
 ={}&1-\frac{R^2\omega^2}{2\sigma a^2}
  +R^2\left(\frac{4\omega^2p}{a\sigma}-\frac{2(\sigma+1)\omega q}{a\sigma}
            -\frac{\omega^2}{2\sigma a^2}\right)\cos2\theta\\
 &+R^2\left(\frac{4\omega^2q}{a\sigma}+\frac{2(\sigma+1)\omega p}{a\sigma}
            -\frac{(\sigma+1)\omega}{2\sigma a^2}\right)\sin2\theta .
\end{align*}
Finally, using $\rr_0$ in the leading and second order solutions gives
\begin{equation}\label{orbit4}
\begin{aligned}
 x={}&\sqrt{b(r_H-1)}+\rr_0\cos\theta+\mu_0A_0\\
 &+\rr_0^2(c+p\cos2\theta+q\sin2\theta)+O(|\mu_0|^{3/2}),\\
 y={}&\sqrt{b(r_H-1)}+\rr_0\left(\cos\theta-\frac{\omega}\sigma\sin\theta\right) + \mu_0A_0 \\
 &+\rr_0^2\left[c+\left(p+\frac{2\omega q}\sigma\right)\cos2\theta
             +\left(q-\frac{2\omega p}\sigma\right)\sin2\theta\right]+O(|\mu_0|^{3/2}),\\
 z={}&(r_H-1)+\frac{\rr_0}{\sigma a}
        (\omega^2\cos\theta+(\sigma+1)\omega\sin\theta)
        +\left(\mu_0-\frac{\rr_0^2\omega^2}{2\sigma a^2}\right)\\
 &+\rr_0^2\left(\frac{4\omega^2p}{a\sigma}-\frac{2(\sigma+1)\omega q}{a\sigma}
            -\frac{\omega^2}{2\sigma a^2}\right)\cos2\theta\\
 &+\rr_0^2\left(\frac{4\omega^2q}{a\sigma}+\frac{2(\sigma+1)\omega p}{a\sigma}
            -\frac{(\sigma+1)\omega}{2\sigma a^2}\right)\sin2\theta+O(|\mu_0|^{3/2}).
\end{aligned}
\end{equation}
After plotting this approximation, we can test that points inside the
limit cycle on the same two-dimensional manifold spiral into the fixed
point whereas points outside the limit cycle on the same manifold spiral out.

\subsection{Qualitative test}
Take $\sigma=10$, $b=8/3$. We know that the fixed point is
$(\sqrt{b(r-1)},\sqrt{b(r-1)},r-1)$ and the subcritical Hopf
bifurcation is expected to happen at $r_H=470/19\approx24.74$.

At $r=24.735$, the fixed point is approximately
$(7.9557,7.9557,23.735)$. Thus, take the initial condition
$(7.96,7.96,23.7)$ and see how it evolves. According to our
prediction, we expect it to spiral into the fixed point.

At $r=24.75$, the fixed point is approximately $(7.958,7.958,23.75)$.
Again take the initial condition $(7.96,7.96,23.7)$. This time we
expect it to spiral away.
\clearpage
\begin{figure}[!ht]
\centering
\includegraphics[width=.84\linewidth]{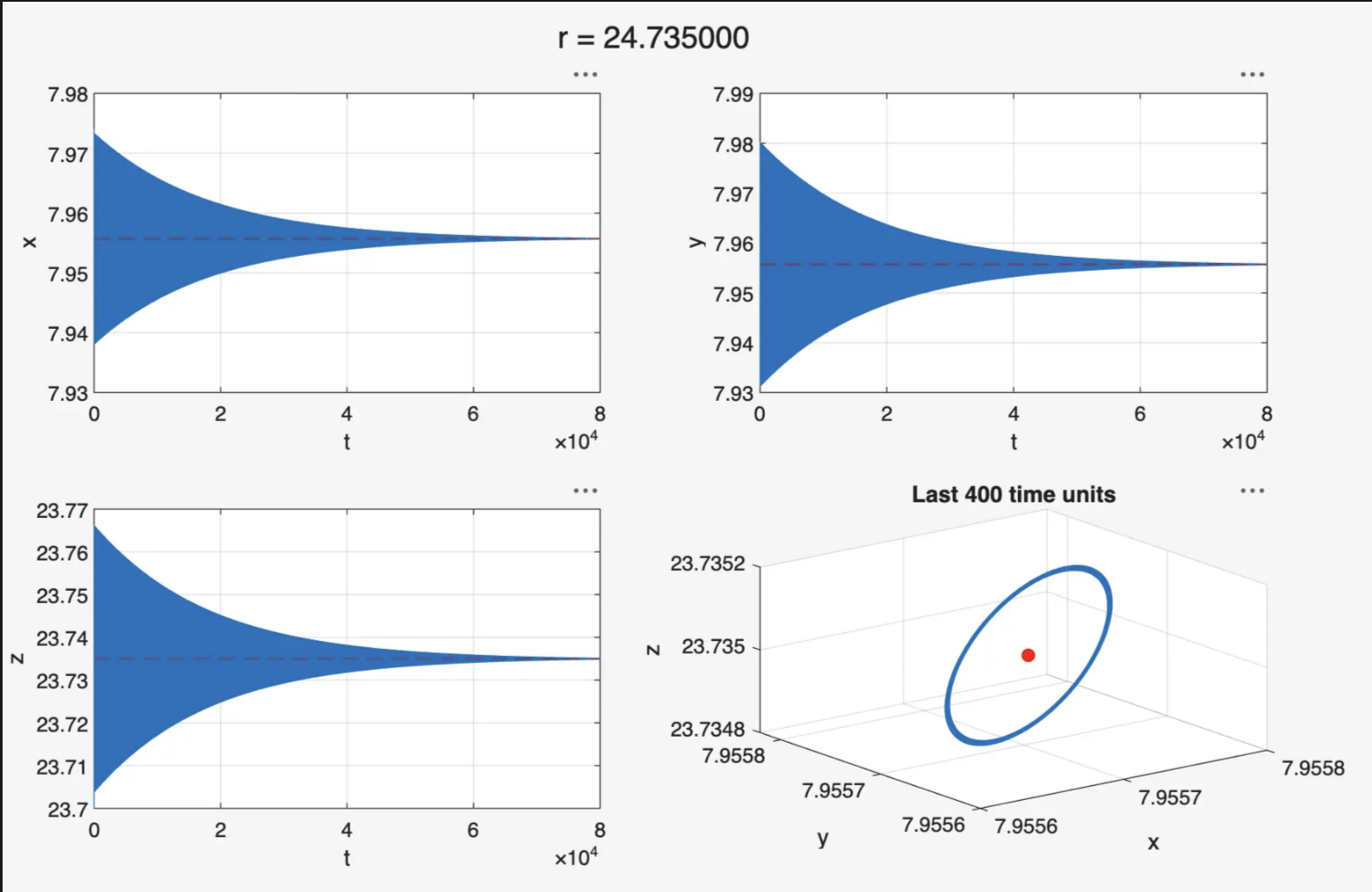}\par\smallskip
\includegraphics[width=.84\linewidth]{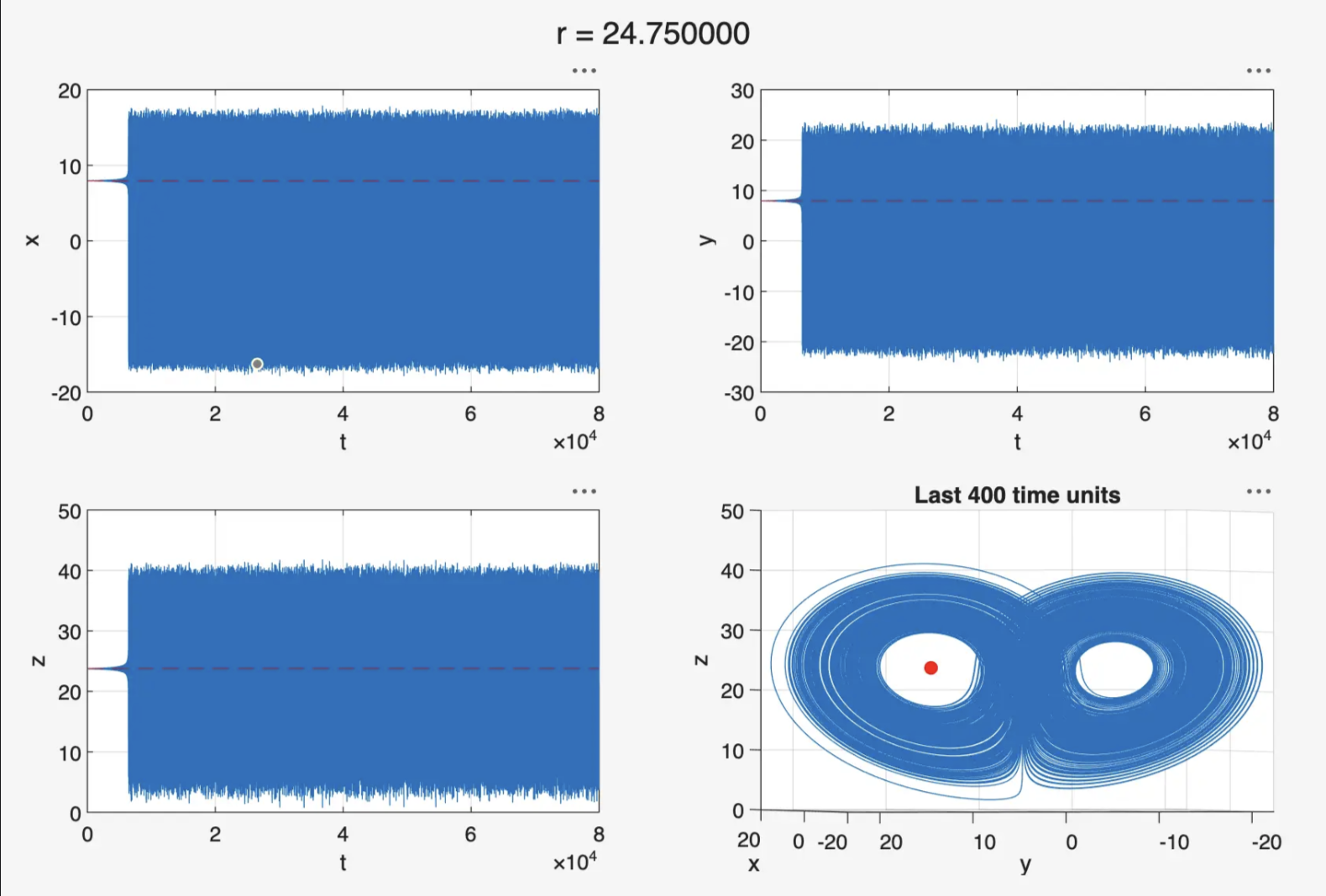}
\caption{Time evolution at $r=24.735$ (above) and $r=24.75$ (below).
The red dot and the dotted lines indicate the expected equilibrium.}\label{p4time}
\end{figure}

In the first case, from the first three subplots of Figure~\ref{p4time},
it is pretty clear we are converging to equilibrium. The fourth
subplot also shows spiraling into the red dot. However, in the second
case the trajectory of initial point oscillates around the equilibrium with
increasing amplitude, getting repelled further and further each time.
Suddenly, the trajectory gets into the strange attractor and gets trapped in the attractor.

\clearpage
\subsection{Quantitative test}
Since the limit cycles are unstable, we again use Professor Yang's
code to numerically determine the limit cycle. As in the case
$b=1$, $\sigma=3$, the only changes we make in his code for computing
the numerical limit cycle are to change the parameters. Next, we
plot the analytical prediction of the unstable limit cycle obtained
above and compare the two.
\begin{figure}[!ht]
\centering
\includegraphics[width=.88\linewidth]{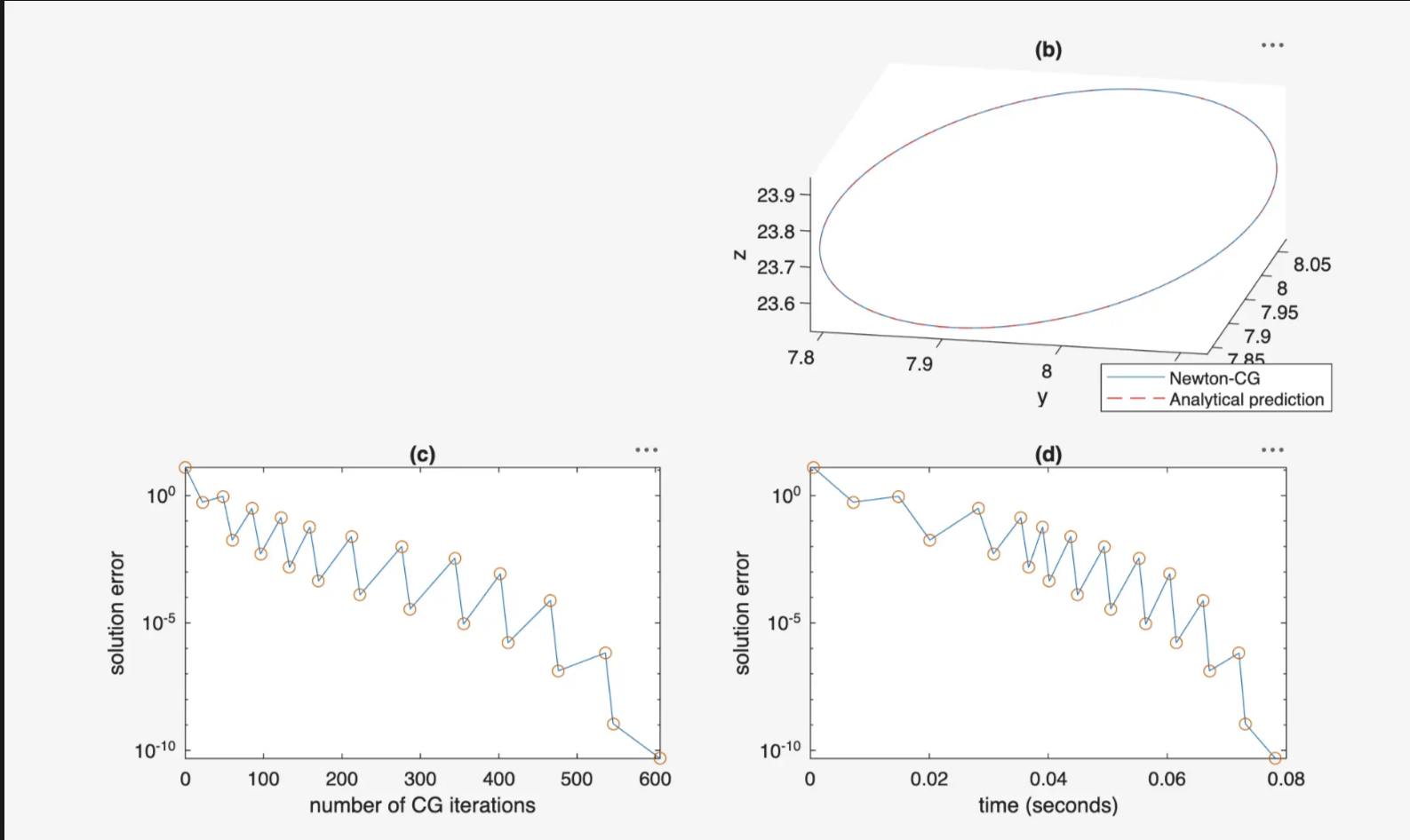}\par\medskip
\includegraphics[width=.82\linewidth]{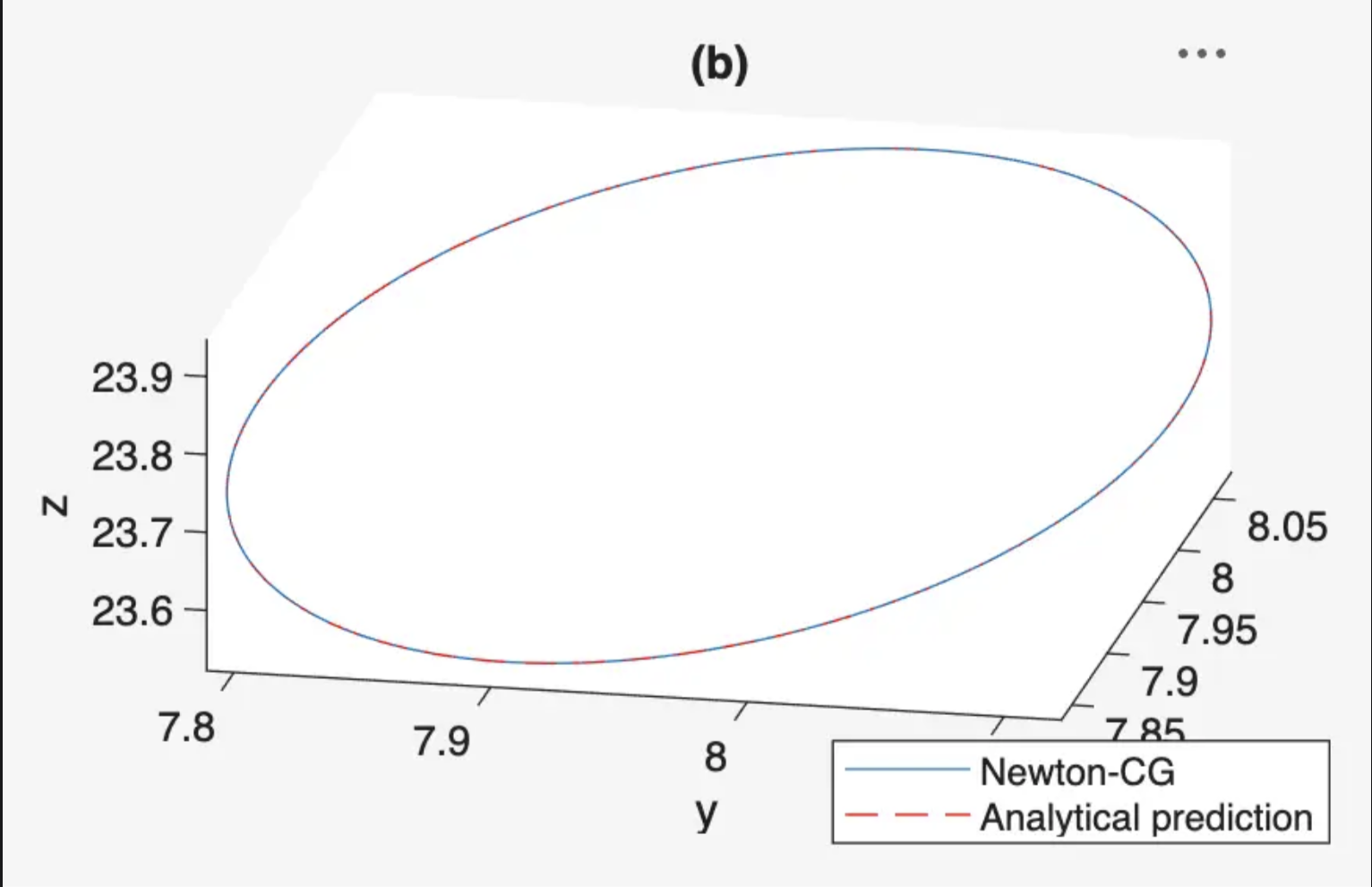}
\caption{Numerical and analytical predictions of the unstable limit
cycle for $\sigma=10$, $b=8/3$ and $r=24.735$.}\label{p4orbit}
\end{figure}

The two predictions agree very closely for the Lorenz parameters as well.
\clearpage

\newpage

\section{Some more examples}
For $b>0$ and $\sigma>b+1$, we have obtained the normal form
\[
 \frac{d\rr}{dt}=\mu\alpha\rr+\beta\rr^3,\qquad
 \frac{d\theta}{dt}=(\omega+\mu\eta)+\psi\rr^2 ,
\]
where
\[
 \alpha=\frac{b(\sigma-b-1)}{2(\omega^2+H^2)}>0,\qquad
 \beta=-\frac{\omega E+HD}{2\omega(\omega^2+H^2)}>0.
\]
For a chosen $r=r_0$, take
\[
 \mu_0=r_0-r_H,\qquad \rr_0=\sqrt{\frac{-\mu_0\alpha}{\beta}},
 \qquad a=\sqrt{b(r_H-1)}.
\]
The analytical approximation of the unstable limit cycle is
\begin{equation}\label{orbit5}
\begin{aligned}
 x={}&a+\rr_0\cos\theta+\mu_0A_0\\
 &+\rr_0^2(c+p\cos2\theta+q\sin2\theta)+O(|\mu_0|^{3/2}),\\
 y={}&a+\rr_0\left(\cos\theta-\frac{\omega}\sigma\sin\theta\right)+\mu_0A_0\\
 &+\rr_0^2\left[c+\left(p+\frac{2\omega q}\sigma\right)\cos2\theta
             +\left(q-\frac{2\omega p}\sigma\right)\sin2\theta\right]+O(|\mu_0|^{3/2}),\\
 z={}&(r_H-1)+\frac{\rr_0}{\sigma a}
        (\omega^2\cos\theta+(\sigma+1)\omega\sin\theta)
        +\left(\mu_0-\frac{\rr_0^2\omega^2}{2\sigma a^2}\right)\\
 &+\rr_0^2\left(\frac{4\omega^2p}{a\sigma}-\frac{2(\sigma+1)\omega q}{a\sigma}
            -\frac{\omega^2}{2\sigma a^2}\right)\cos2\theta\\
 &+\rr_0^2\left(\frac{4\omega^2q}{a\sigma}+\frac{2(\sigma+1)\omega p}{a\sigma}
            -\frac{(\sigma+1)\omega}{2\sigma a^2}\right)\sin2\theta+O(|\mu_0|^{3/2}).
\end{aligned}
\end{equation}

\subsection{The golden ratio and \texorpdfstring{$e$}{e}}
Take
\[
 b=\phi=\frac{1+\sqrt5}{2}\approx1.6180\ldots,\qquad
 \sigma=e\approx2.71828\ldots .
\]
We can see that $b>0$ and $\sigma>b+1$. Thus, the condition for
subcritical Hopf bifurcation of the fixed point $C_1$ is satisfied.

\subsubsection*{Qualitative test}
Take $\varepsilon$ and $\delta$ as small numbers. Take the initial
condition as
\begin{equation}\label{init5}
 \left(\sqrt{b(r_H-1)}+\varepsilon,\sqrt{b(r_H-1)}-\varepsilon,r_H-1\right).
\end{equation}
Take (i) $r=r_H-\delta$ and (ii) $r=r_H+\delta$ and make the
corresponding two plots by numerically evolving the initial condition
through the Lorenz equations. Here $\varepsilon=0.01$ and $\delta=0.1$.
\clearpage
\begin{figure}[!ht]
\centering
\includegraphics[width=.70\linewidth]{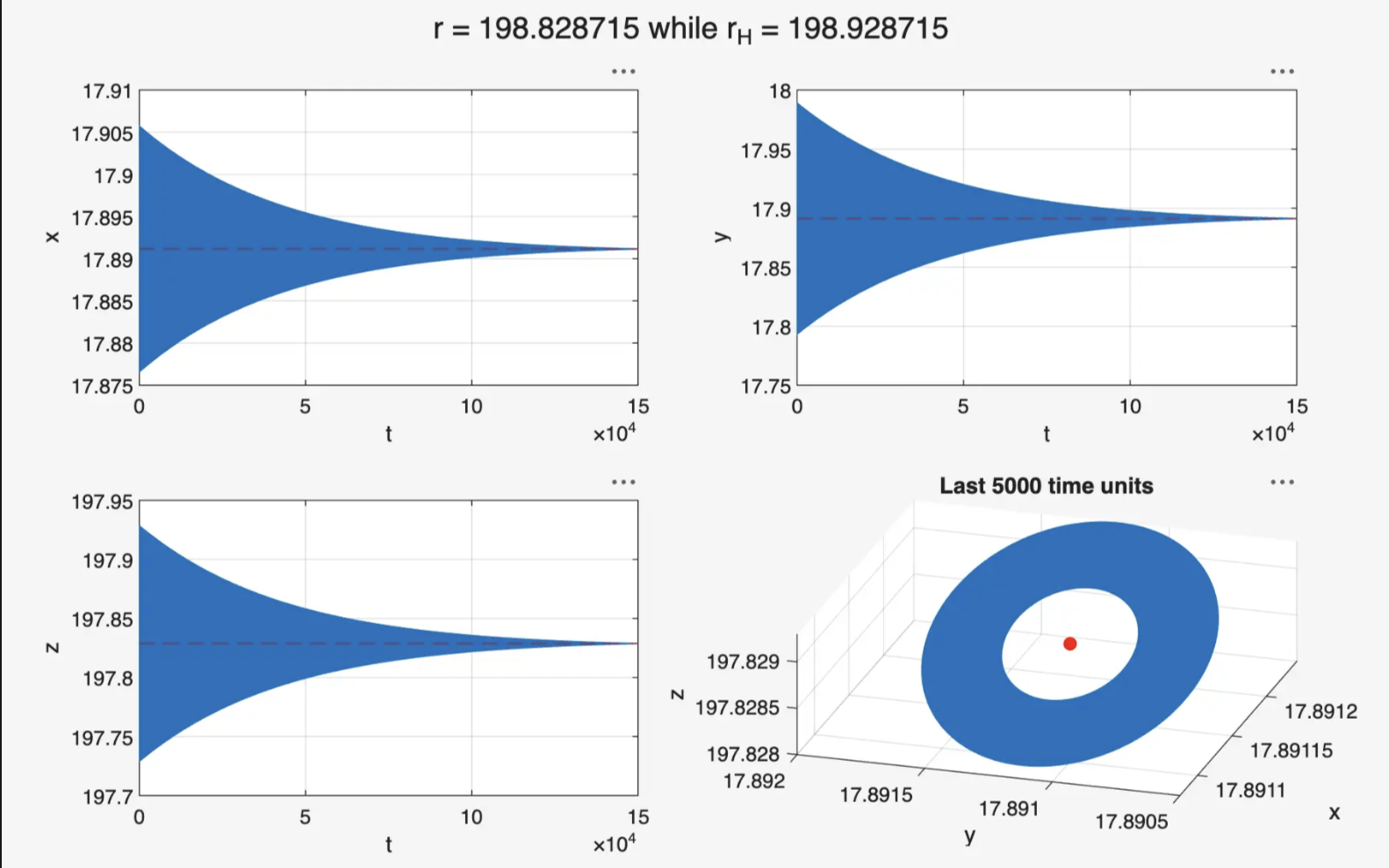}\par\smallskip
\includegraphics[width=.70\linewidth]{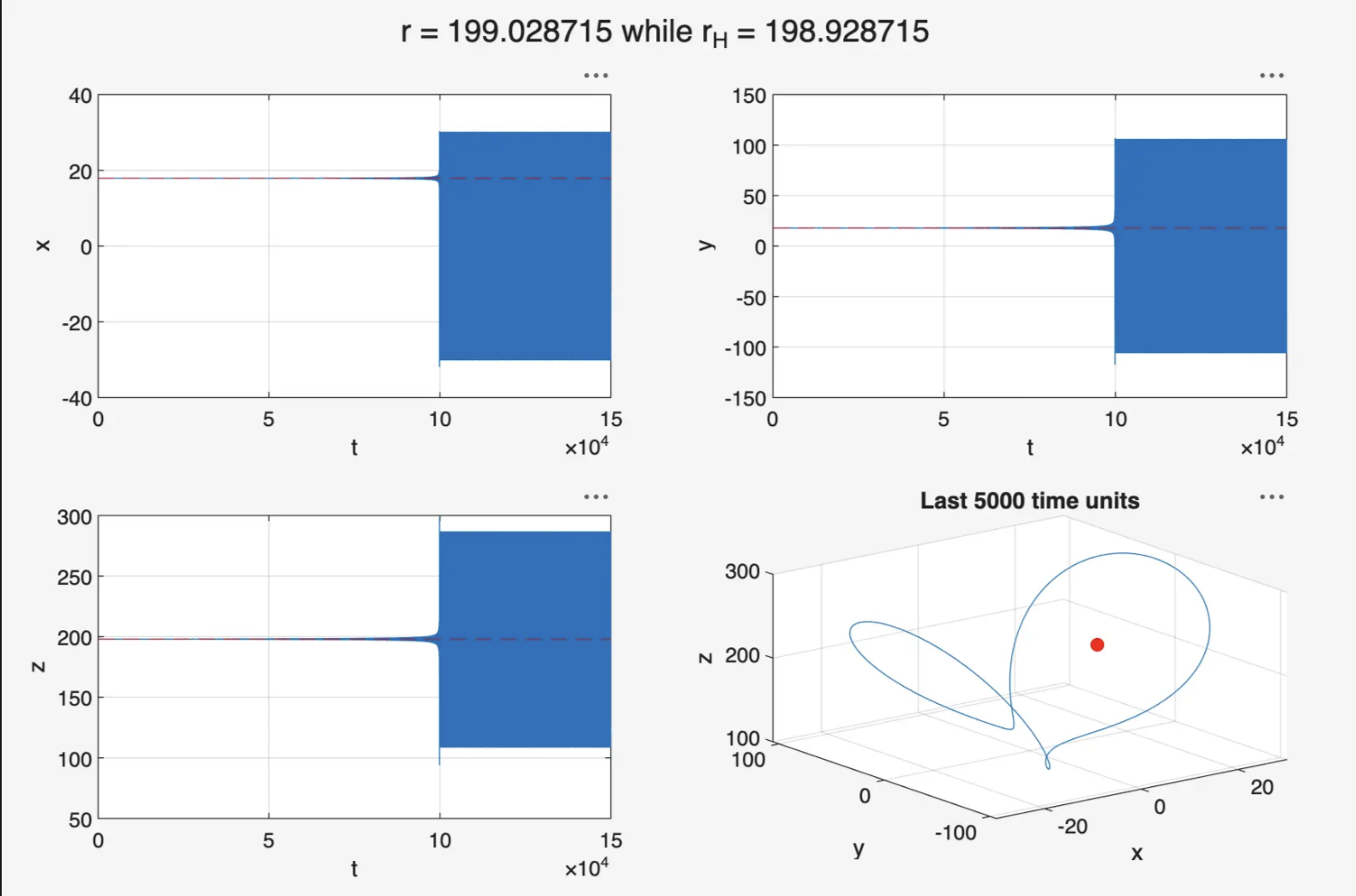}
\caption{Time evolution for $b=\phi$, $\sigma=e$ below Hopf
($r=198.828715$) and above Hopf ($r=199.028715$).}\label{gold}
\end{figure}

The figures are consistent with a subcritical Hopf bifurcation of
$C_1$ at $r=r_H$. The interesting part is that, unlike the classical
Lorenz parameters or the parameters $b=1$, $\sigma=3$, for $r>r_H$
our trajectory approaches a very large (order of $10^2$) stable
periodic orbit instead of a chaotic attractor.

For $r<r_H$, the trajectory is spiraling into the stable fixed point.
For $r>r_H$, the fixed point becomes unstable and the trajectory slowly
spirals outward, eventually escaping the neighborhood of the fixed
point. In the second plot of Figure~\ref{gold}, the fourth subplot
only shows the limit set. From the first three subplots we can see
that the trajectory slowly escapes the neighborhood of the fixed point,
eventually getting attracted to the stable periodic orbit.

Since all of our predictions are only in the neighborhood of the fixed
point, we cannot tell from our analysis what happens to the trajectory
after escaping that neighborhood.

\clearpage
\subsubsection*{Quantitative test}
Next, we test the analytical prediction of the unstable limit cycle
for $r<r_H$. In addition to getting $\rr_0=\sqrt{-\mu_0\alpha/\beta}$
by setting $d\rr/dt=0$, we also get one more information, the period
of the limit cycle. We have
\[
 \text{omega(\( \Omega\))}=\frac{d\theta}{dt}=(\omega+\mu_0\eta)+\psi\rr_0^2,\qquad
 \text{period }(T)=\frac{2\pi}{\text{omega(\( \Omega \))}}
       =\frac{2\pi}{(\omega+\mu_0\eta)+\psi\rr_0^2}.
\]
We can also compare this analytical prediction of the period with the
numerically computed period in Professor Yang's code.
\begin{figure}[!ht]
\centering
\includegraphics[width=.78\linewidth]{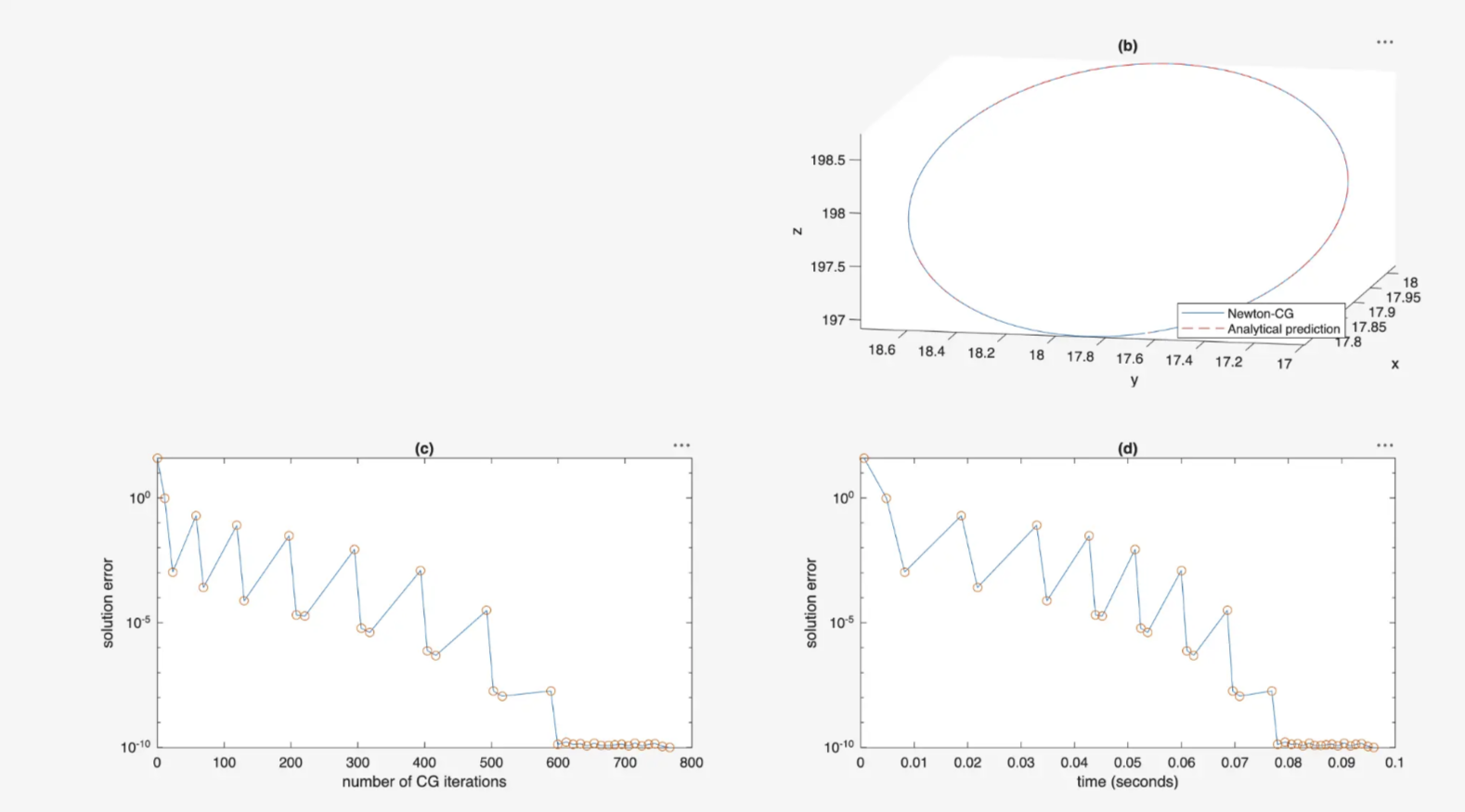}\par\smallskip
\includegraphics[width=.42\linewidth]{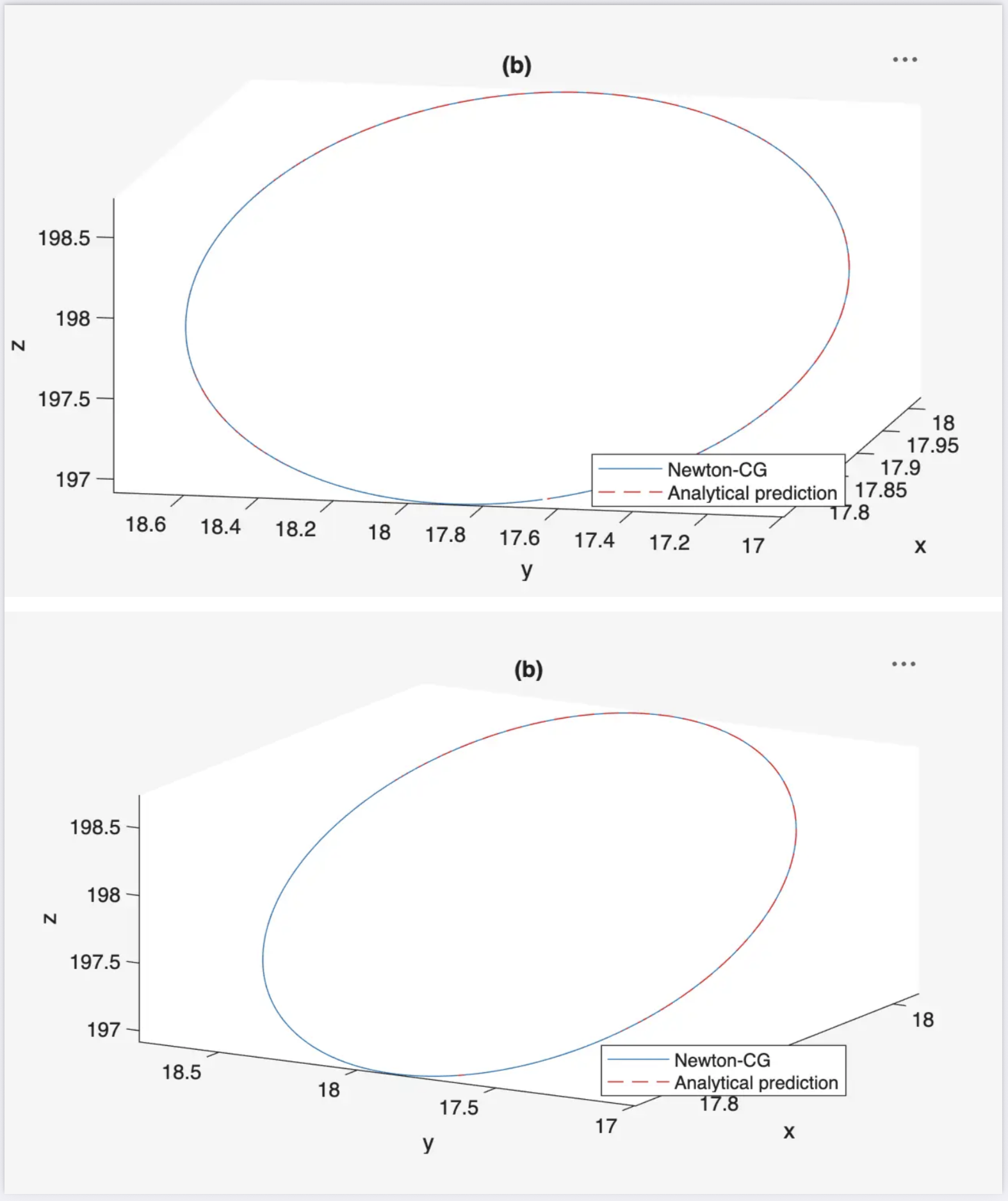}\par\smallskip
\includegraphics[width=.70\linewidth]{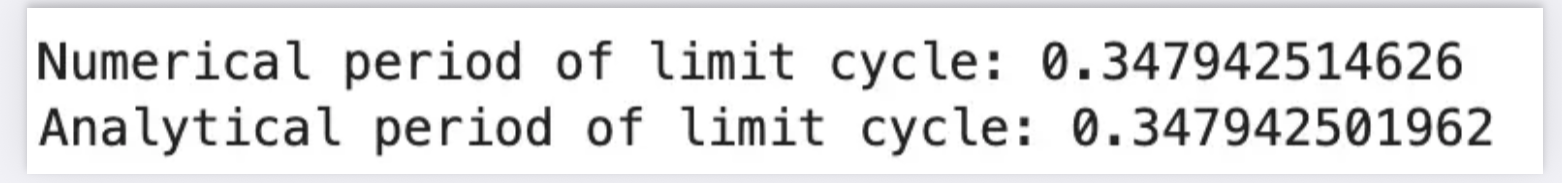}
\caption{The unstable limit cycle and its period for $b=\phi$ and $\sigma=e$.}
\end{figure}

The analytical and numerical predictions of the unstable limit cycle
and its period compare very well.

\clearpage
\subsubsection*{Comment}
My guess is that this large stable limit cycle exists for large values
of $r$. If so, it would still exist for $r$ just below $r_H$, but our
trajectory went to the fixed point in its immediate neighborhood.
If so, we have both an unstable limit cycle and a stable limit cycle
for $r<r_H$.

Here is a quick test of the conjecture that $b=\phi$ and $\sigma=e$
are not special for giving a large stable limit cycle. We should get
it whenever $r_H$ is large enough. Take
\begin{align*}
 b=1,\quad \sigma=2.05,\qquad r_H&=\frac{2.05(3+1+2.05)}{2.05-1-1}=248.05,\\
 b=1,\quad \sigma=2.02,\qquad r_H&=\frac{2.02(3+1+2.02)}{2.02-1-1}=608.02.
\end{align*}
\begin{figure}[!ht]
\centering\includegraphics[width=.488\linewidth]{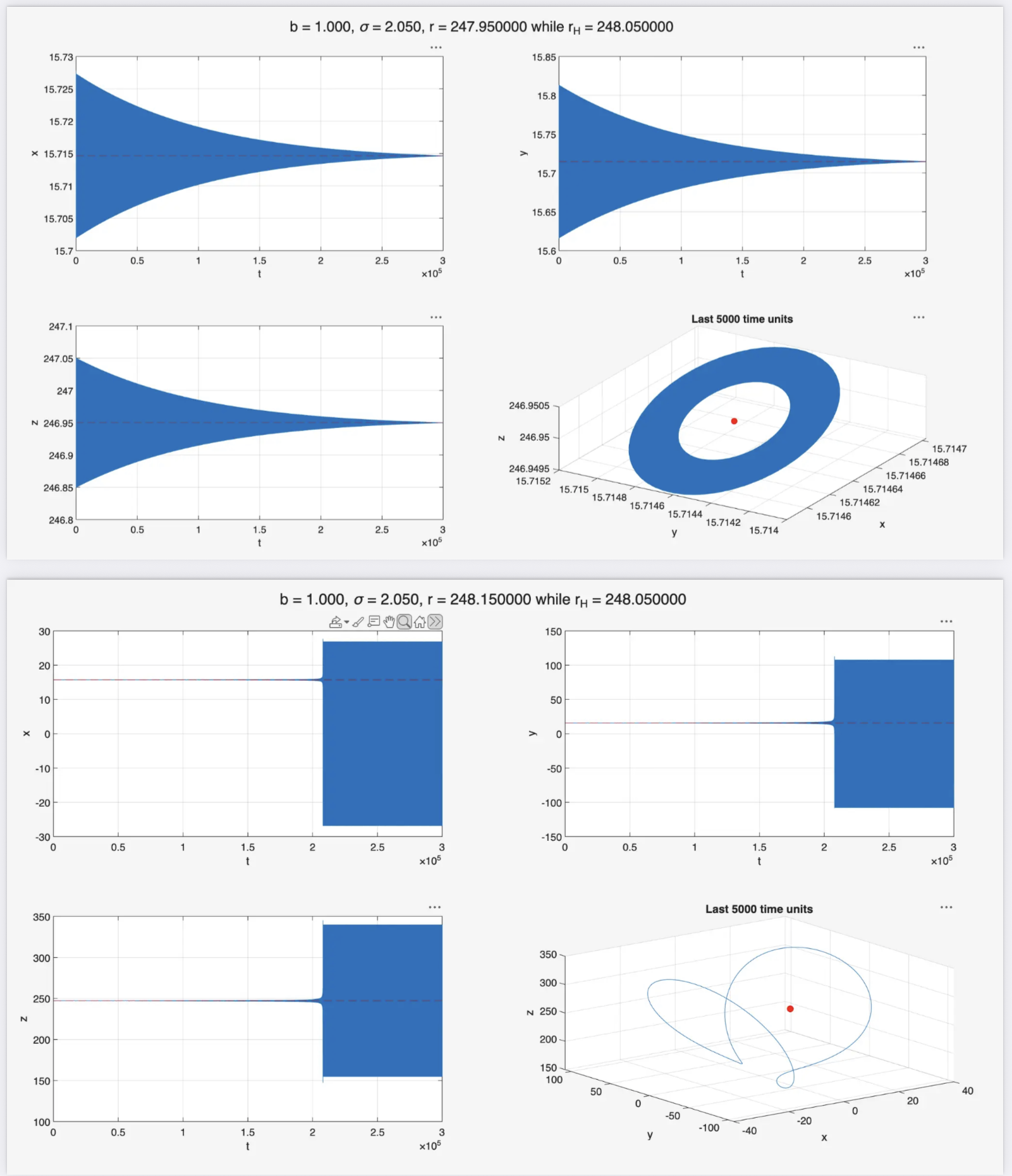}\hfill\includegraphics[width=.488\linewidth]{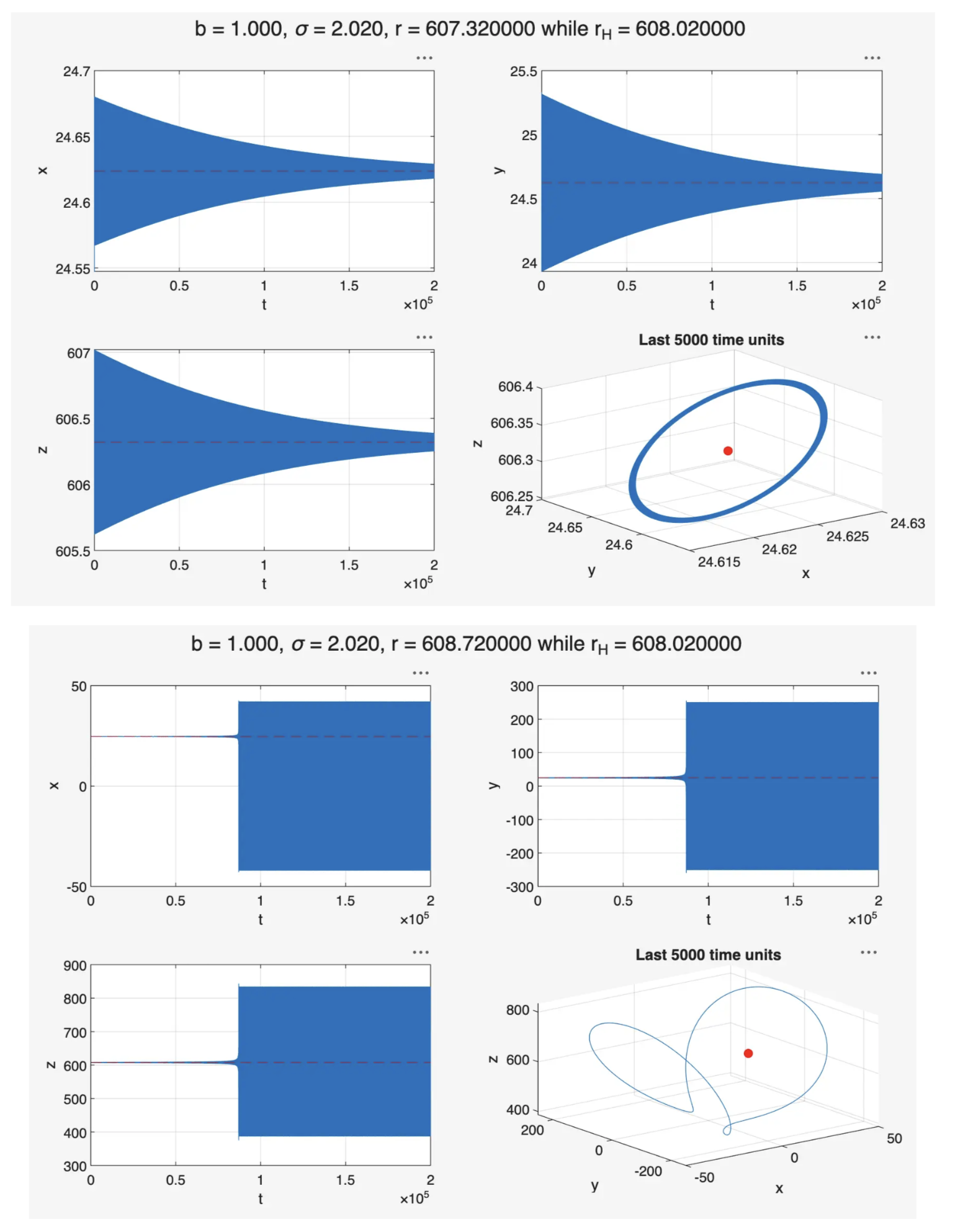}
\caption{Time evolution for $b=1$ with $\sigma=2.05$ (left)
and $\sigma=2.02$ (right).}
\end{figure}

\subsection{The golden ratio and \texorpdfstring{$\pi$}{pi}}
Take
\[
 b=\phi=\frac{1+\sqrt5}{2}\approx1.6180\ldots,\qquad
 \sigma=\pi=\frac{C}{D}\approx3.14159\ldots .
\]
Again, $b>0$ and $\sigma>b+1$. Thus, the condition for subcritical
Hopf bifurcation of $C_1$ is satisfied.

\subsubsection*{Qualitative test}
We take the same form of initial condition as in \eqref{init5}, with
$\varepsilon=0.01$ and $\delta=0.2$, and make the two plots for
$r=r_H-\delta$ and $r=r_H+\delta$.
\clearpage
\begin{figure}[!ht]
\centering\includegraphics[width=.488\linewidth]{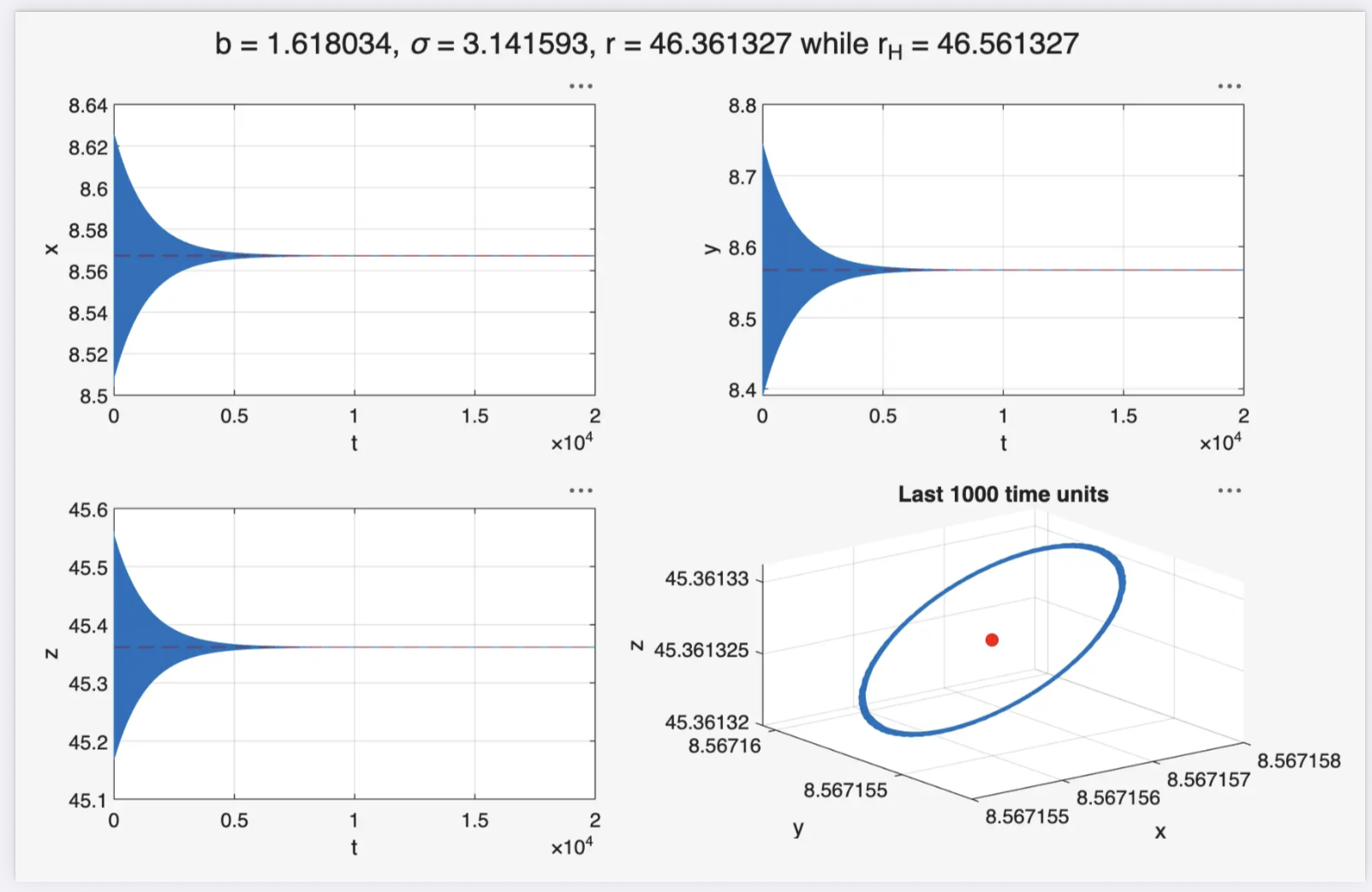}\hfill\includegraphics[width=.488\linewidth]{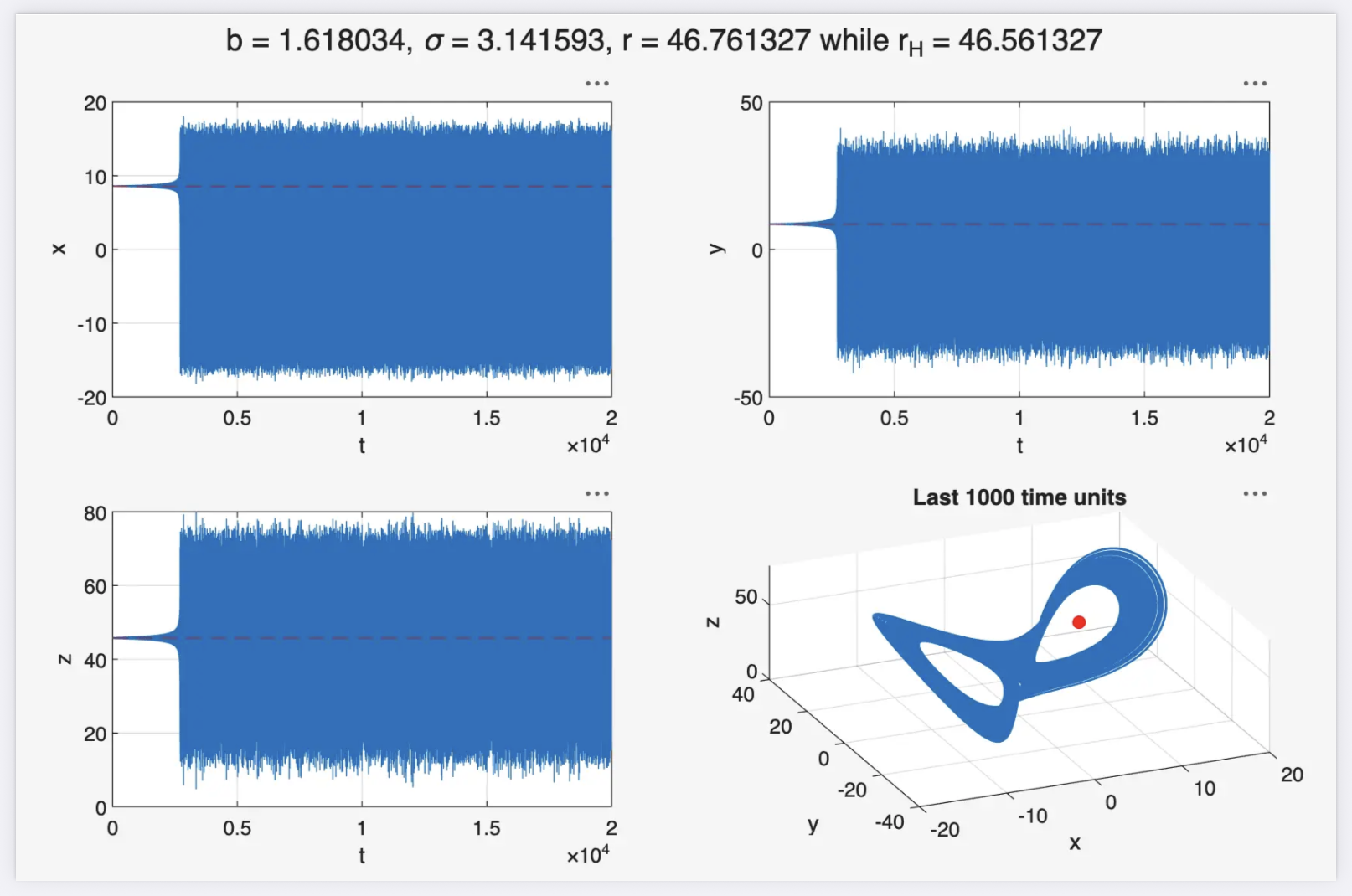}
\caption{Time evolution for $b=\phi$, $\sigma=\pi$ at $r=46.361327$
(left) and $r=46.761327$ (right).}
\end{figure}

The figures are consistent with a subcritical Hopf bifurcation of
$C_1$ at $r=r_H$. Like in the case of the Lorenz parameters, for
$r>r_H$ the trajectory first spirals out of the neighborhood of the
fixed point and then goes to a strange attractor. For $r<r_H$,
the trajectory spirals into the fixed point
$(\sqrt{b(r-1)},\sqrt{b(r-1)},r-1)$ where $r=46.361327$.

\subsubsection*{Quantitative test}
For $r<r_H$, we test the analytical prediction of the unstable limit
cycle and its period with the numerically obtained plot and value.
\begin{figure}[!ht]
\centering\includegraphics[width=.90\linewidth]{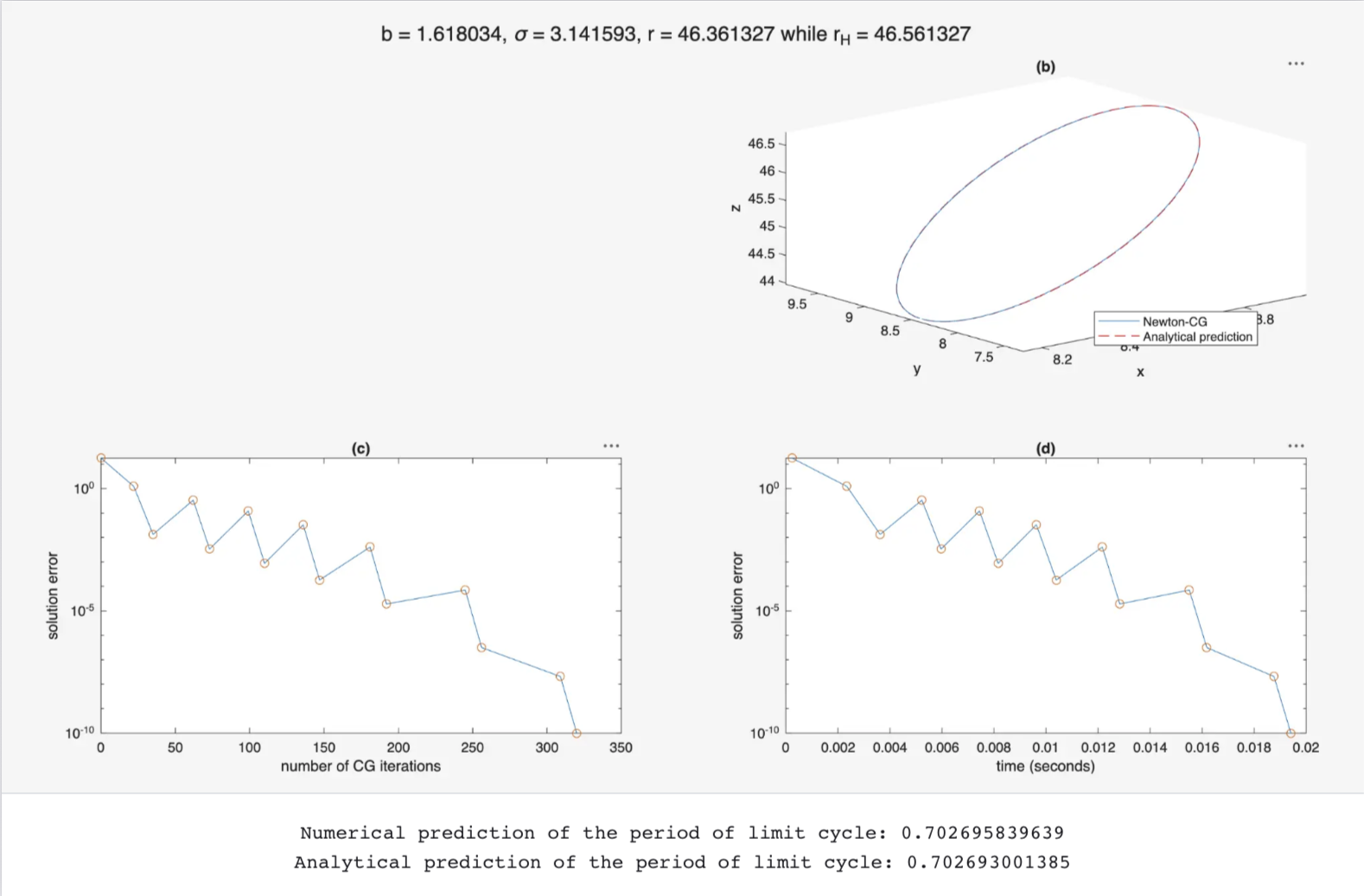}
\caption{Comparison of the unstable limit cycle and its period
for $b=\phi$ and $\sigma=\pi$.}
\end{figure}

These results quantitatively verify the general analytical prediction
of the unstable limit cycle and its period made using perturbation analysis.

\clearpage
\subsection{The case \texorpdfstring{$b=e$ and $\sigma=\pi$}{b=e and sigma=pi}}
Here $b>0$ but $\sigma\not>b+1$. Thus, the condition for subcritical
Hopf bifurcation that we derived is not satisfied. In this case,
\[
 r_H=\frac{\sigma(\sigma+b+3)}{\sigma-b-1}
     =\frac{\pi(\pi+e+3)}{\pi-e-1}<0.
\]
But now, at $b=e$ and $\sigma=\pi$, the fixed point
$C_1=(\sqrt{b(r-1)},\sqrt{b(r-1)},r-1)$ does not even exist at
$r=r_H$ since $b(r_H-1)<0$. Thus, there is no chance of $C_1$
undergoing a Hopf bifurcation.

\subsection{The case \texorpdfstring{$b=\zeta(3)$ and $\sigma=\varpi$}{b=zeta(3) and sigma=varpi}}
Take
\[
 b=\zeta(3)=\sum_{n=1}^{\infty}\frac1{n^3}\approx1.202\ldots,\qquad
 \sigma=\varpi=2\int_0^1\frac{dx}{\sqrt{1-x^4}}.
\]
Here $\varpi=C/D$ for the Bernoulli lemniscate $r^2=a^2\cos(2\theta)$.
Taking $y=x^4$, we get
\[
 \int_0^1(1-x^4)^{-1/2}\,dx
 =\int_0^1(1-y)^{-1/2}\frac14y^{-3/4}\,dy
 =\frac14\beta\left(\frac12,\frac14\right).
\]
Thus,
\[
 \varpi=\frac12\beta\left(\frac12,\frac14\right)
       =\frac{\Gamma(1/4)^2}{2\sqrt{2\pi}}\approx2.622057\ldots .
\]
Again, $b>0$ and $\sigma>b+1$. It is pretty much the same explanation,
reasoning and code as in the case $b=\phi$, $\sigma=\pi$. We only give
the results here.
\begin{figure}[!ht]
\centering
\begin{minipage}[c]{.432\linewidth}\includegraphics[width=1\linewidth]{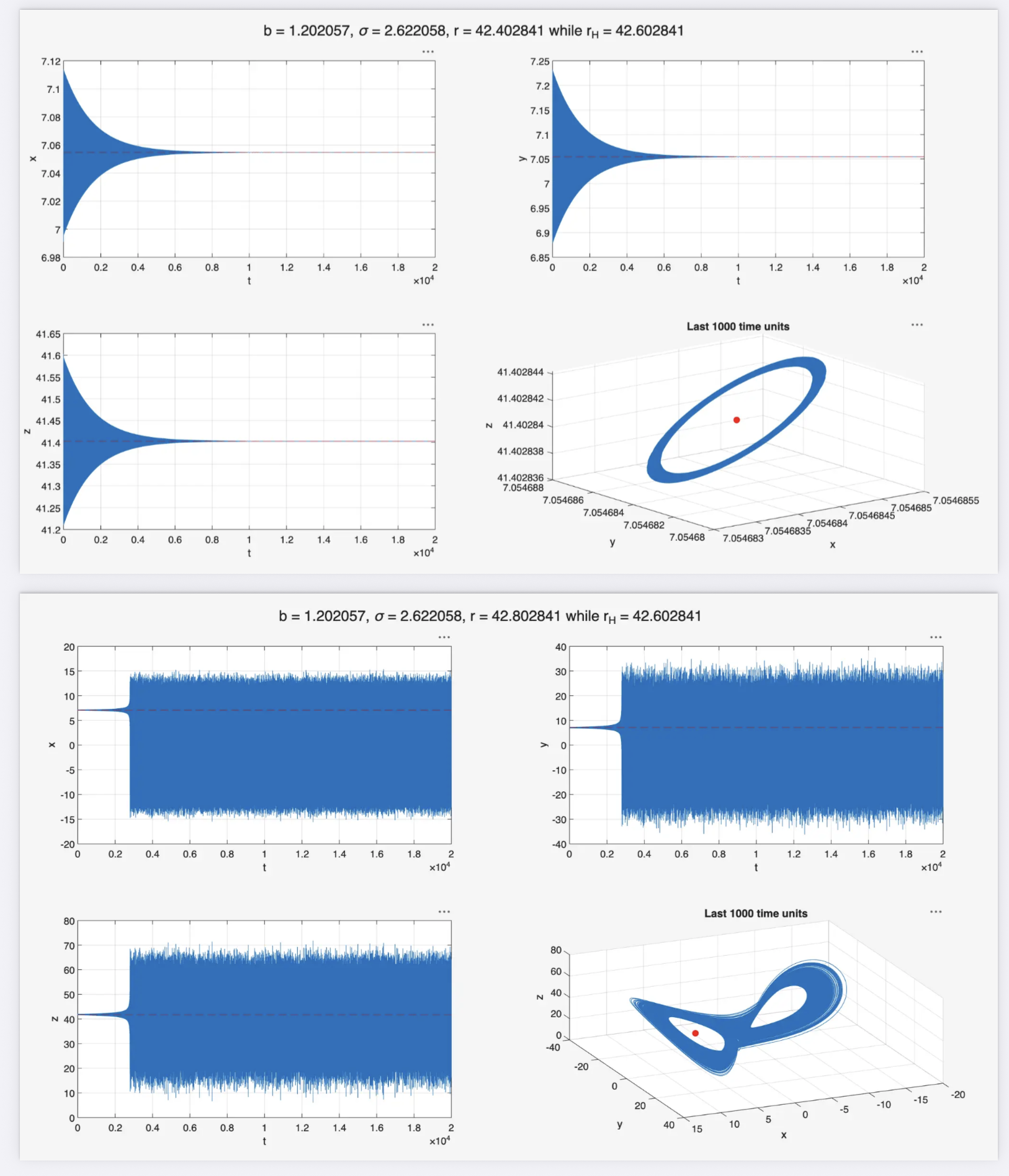}\end{minipage}\hfill
\begin{minipage}[c]{.55\linewidth}\includegraphics[width=1\linewidth]{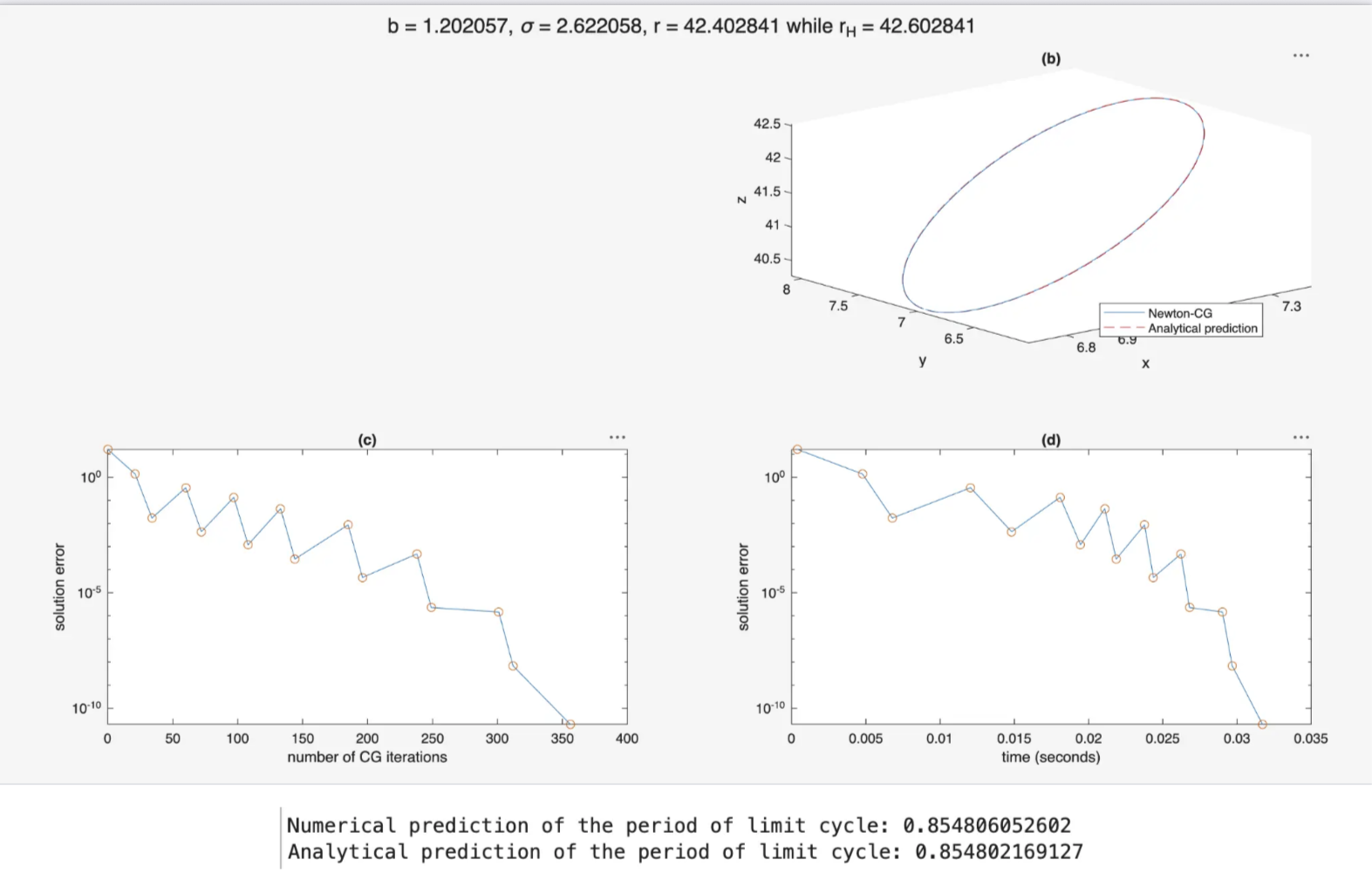}\end{minipage}
\caption{Qualitative and quantitative tests for $b=\zeta(3)$ and $\sigma=\varpi$.}
\end{figure}
\clearpage

\newpage

\section{A supercritical Hopf bifurcation}
Despite how it turned out for $b=e$ and $\sigma=\pi$, there can
actually be a Hopf bifurcation even when the condition $b>0$ and
$\sigma>b+1$ is not satisfied. Going through the analysis in the
beginning, we needed
\begin{enumerate}
 \item $a^2=b(r_H-1)>0$ for the nontrivial fixed point to exist,
 \item $b\ne0$ for cancellation on both sides,
 \item $\sigma\ne b+1$ for the denominator to be nonzero,
 \item $\displaystyle\omega^2=b(r_H+\sigma)
       =\frac{2\sigma b(r_H-1)}{\sigma+b+1}>0$.
\end{enumerate}
So, let us try to get parameters such that there is a Hopf bifurcation
but subcriticality is not guaranteed.

Take $\sigma=0.1$, $b=-0.5$. This fails both the $b>0$ condition
and the $\sigma>b+1$ condition. We have
\begin{align*}
 r_H&=\frac{\sigma(3+b+\sigma)}{\sigma-b-1}=-0.65,\\
 \omega^2&=b(r_H+\sigma)=(-0.5)(-0.65+0.1)=0.275>0 .
\end{align*}
We still have $b(r_H-1)>0$, $b\ne0$, $\sigma\ne b+1$ and
$\omega^2>0$. So we should still have a Hopf bifurcation.
Our perturbation analysis also holds as
$H=\sigma+b+1=0.1-0.5+1=0.6>0$.

In this case, $d=\sigma-b-1=0.1+0.5-1=-0.4$. From \eqref{betag},
\[
 \beta=(-0.5)\left[\frac{\begin{gathered}
 (-0.4)(0.6)(0.6^2-2\times0.1\times0.6+4\times0.1\times1.1)\\
 {}+2\times1.1\big(-0.6^3+14\times0.1\times0.6^2\\
 {}-(13.4)\times0.1\times0.6+24\times0.1^2\times1.1\big)
 \end{gathered}}{4\times(-0.4)\times0.6\times(0.6^2+0.275)(0.6^2+4\times0.275)}\right].
\]
Thus,
\[
 \beta=-\frac{7475}{18542}<0.
\]
We actually expect it to be a supercritical Hopf bifurcation.
Let us find the sign of $\alpha$ as well.
\[
 \alpha=\frac{b(\sigma-b-1)}{2(\omega^2+H^2)}
   =\frac{(-0.5)\times(-0.4)}{2(0.275+0.6^2)}=\frac{20}{127}>0.
\]
Since $\rr_0=\sqrt{-\mu_0\alpha/\beta}$, in this case we will have
$\mu_0=r_0-r_H>0$ and hence we will need $r>r_H$ for this stable
limit cycle to occur.

\clearpage
\subsection{Qualitative test}
Just like before, take the initial condition as
\[
 \left(\sqrt{b(r_H-1)}+\varepsilon,\sqrt{b(r_H-1)}-\varepsilon,r_H-1\right)
\]
and take (i) $r=r_H-\delta$ and (ii) $r=r_H+\delta$. We take
$\delta=0.2$ and make the corresponding two plots by numerically
evolving the initial condition through the Lorenz equations.
\begin{figure}[!ht]
\centering
\includegraphics[width=.78\linewidth]{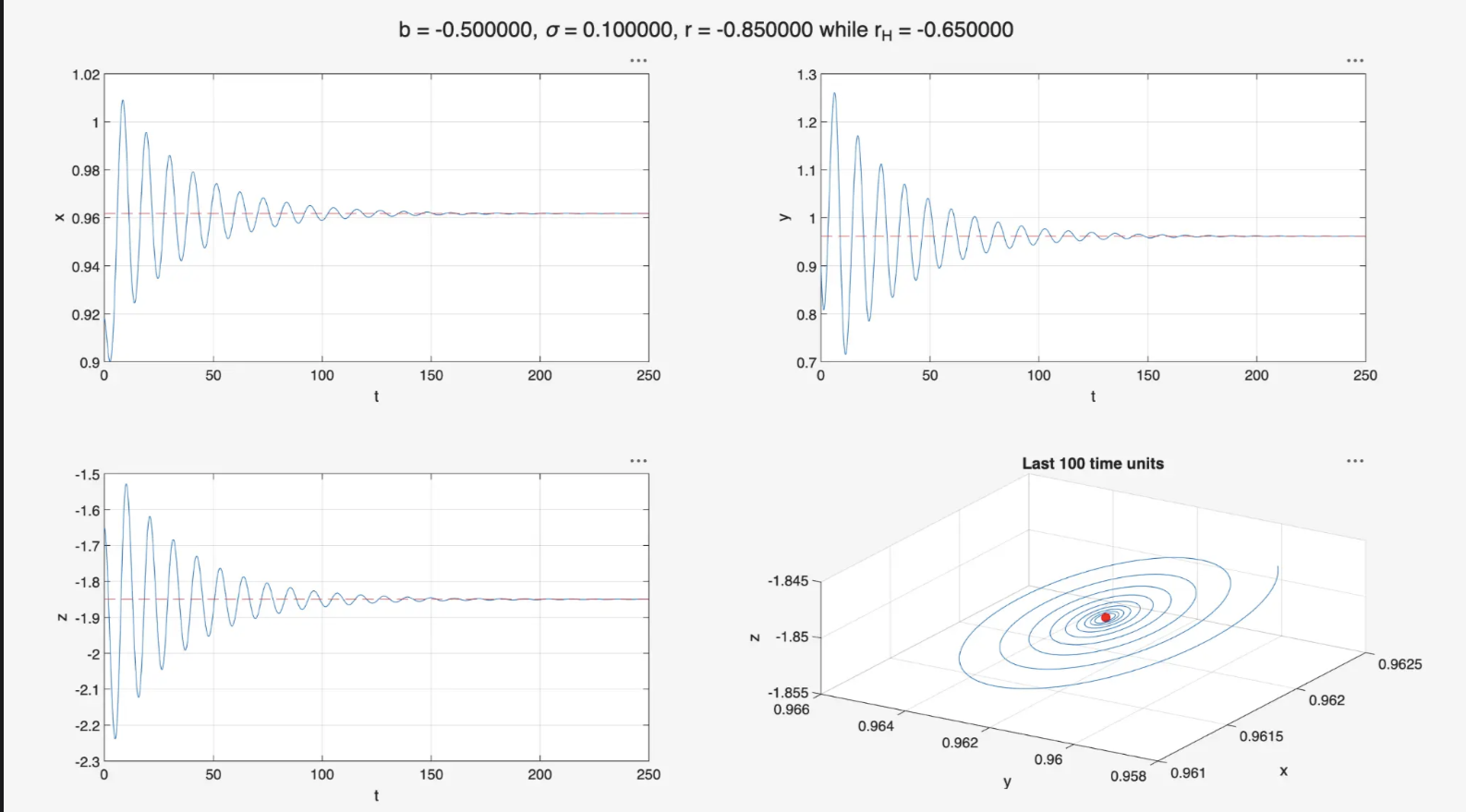}\par\smallskip
\includegraphics[width=.78\linewidth]{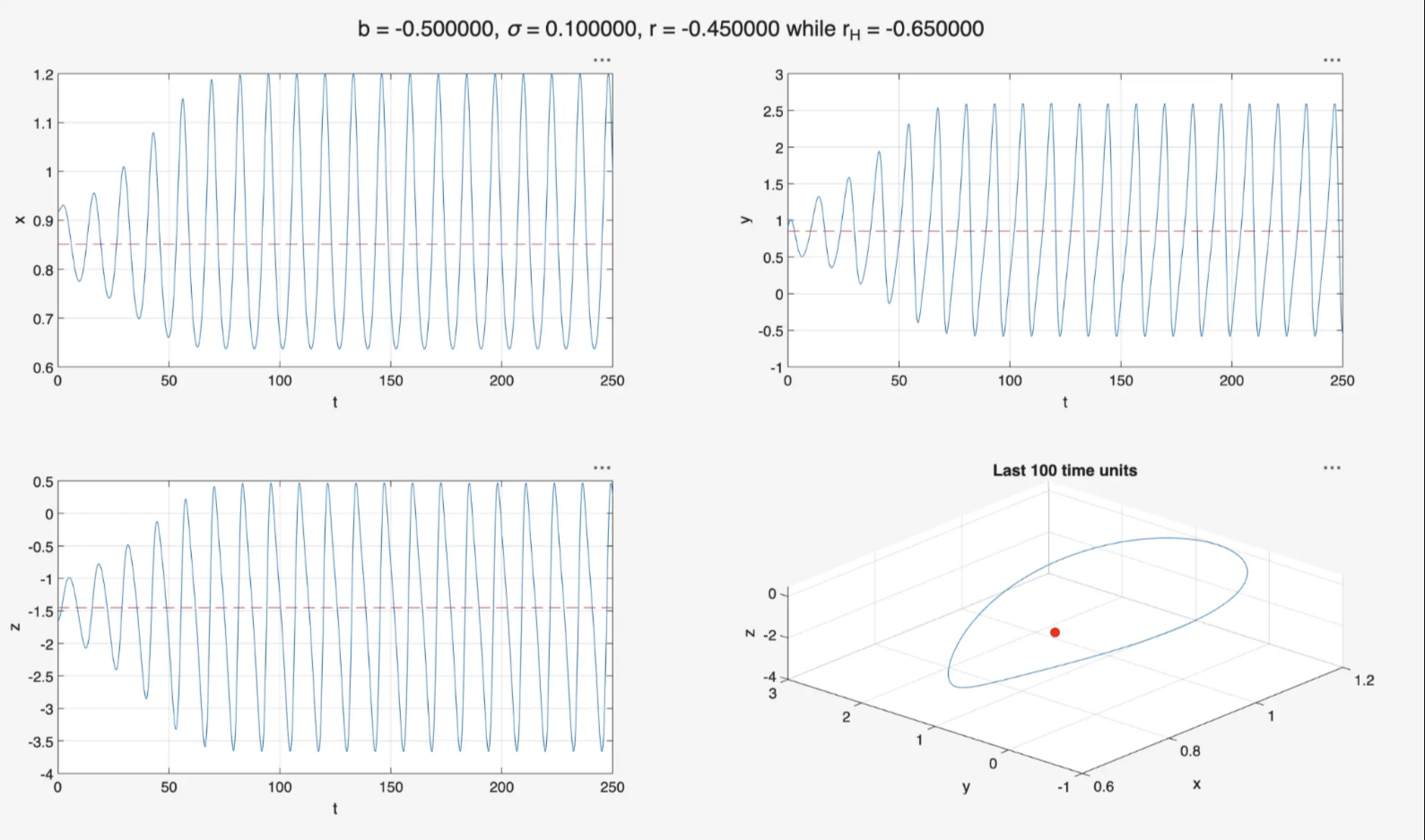}
\caption{Time evolution for $\sigma=0.1$, $b=-0.5$ below Hopf
($r=-0.85$) and above Hopf ($r=-0.45$).}
\end{figure}

The figures are consistent with a supercritical Hopf bifurcation of
$C_1$ at $r=r_H$. For $r<r_H$, the trajectory spirals into the fixed
point $(\sqrt{b(r-1)},\sqrt{b(r-1)},r-1)$ and for $r>r_H$ the
trajectory spirals into the nearby stable limit cycle.

\clearpage
\subsection{Quantitative test}
For $r>r_H$, we test the analytical prediction of the stable limit
cycle and its period with the numerically obtained plot and value.
Here we changed the initial periodic curve for the Newton--CG method.
Professor Yang's initial periodic curve was
\[
 \begin{aligned}
 x&=x_c-2.5\cos(\tau+0.5),\\
 y&=y_c+3\sin(\tau-0.4),\\
 z&=z_c-4\cos(\tau-0.3).
 \end{aligned}
\]
It was not converging to a limit cycle. This is likely because our
limit cycle has a much smaller $\rr_0$ than the order of the initial
guess here. In fact, since we have
\[
 \alpha=\frac{20}{127},\qquad \beta=-\frac{7475}{18542},\qquad
 \mu_0= \delta = 0.01.
\]
Then,
\[
 \rr_0=\sqrt{\frac{-\mu_0\alpha}{\beta}}
      =\sqrt{-0.01\times\frac{20}{127}\times
                   \left(\frac{-18542}{7475}\right)}=0.062\ldots .
\]
This gave us our educated guess as
\[
 \begin{aligned}
 x&=x_c-0.2\cos(\tau+0.5),\\
 y&=y_c+0.2\sin(\tau-0.4),\\
 z&=z_c-0.2\cos(\tau-0.3),
 \end{aligned}
\]
which converged very closely to the analytical limit cycle.

Note that this $\rr_0$ does not correspond to the limit cycle we saw
on the previous page. In that one, $\mu_0= \delta = r-r_H=0.2$. We only
decreased it now because the analytical prediction from perturbation
analysis was not being accurate.
\clearpage
\begin{figure}[!ht]
\centering\includegraphics[width=.98\linewidth]{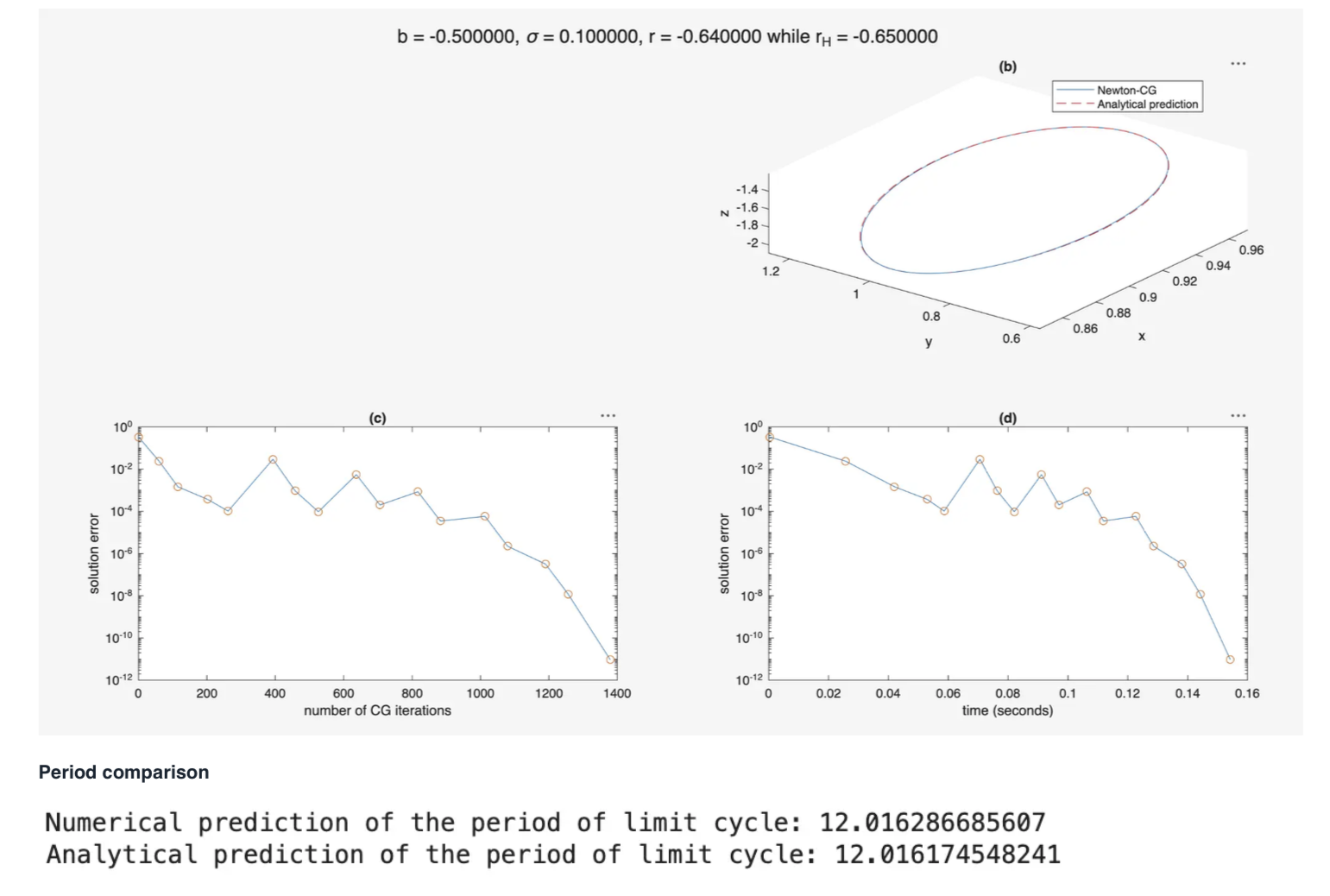}
\caption{The stable limit cycle and its period for $b=-0.5$,
$\sigma=0.1$ and $\mu_0=0.01$.}
\end{figure}

These results quantitatively verify the general analytical prediction
of the stable limit cycle and its period made using perturbation
analysis. Hence, we did both the qualitative test of verifying
supercritical Hopf bifurcation at $C_1$ and the quantitative test
of comparing the analytical prediction of the stable limit cycle.

\clearpage
\section{Conclusion and future work}

We started off with the goal of showing that for $b=1$ and
$\sigma=3$, the fixed point $C_1$ undergoes a subcritical Hopf
bifurcation at $r=21$. In the process, we were able to generalize
this result and show that whenever $b>0$ and $\sigma>b+1$, the
Hopf bifurcation at
\[
 r_H=\frac{\sigma(3+b+\sigma)}{\sigma-b-1}
\]
is always subcritical. We also obtained an analytical approximation
of the unstable limit cycle and its period using perturbation
analysis and verified our predictions numerically.

However, the example we considered in Section 8 actually generates
some more questions. There, we took $b=-0.5$ and $\sigma=0.1$,
violating both the conditions we had initially imposed, and
obtained a supercritical Hopf bifurcation.

Now, one might wonder what was so special about our choice of
$\sigma=0.1$. Had we kept $b=-0.5$ and chosen some other value
of $\sigma$ for which a Hopf bifurcation exists, would we still
have obtained a supercritical Hopf bifurcation?

To see how general this question actually is, let us go back to
the conditions we needed for a Hopf bifurcation to occur. Recall
that
\[
 a^2=b(r_H-1)=\frac{b}{d}(\sigma+1)H>0,
 \qquad
 \omega^2=b(r_H+\sigma)=\frac{2b}{d}\sigma(\sigma+1)>0,
\]
where
\[
 d=\sigma-b-1,\qquad H=\sigma+b+1.
\]

Now, say we restrict ourselves to $\sigma>0$. Then, for
$\omega^2>0$, we need $b$ and $d$ to have the same sign.
This gives us only two possible cases.

\medskip
\noindent
\textbf{Case I.} If $b>0$, we need $d>0$, which implies
$\sigma>b+1$. Also, $H=\sigma+b+1>0$, which automatically
guarantees that $a^2>0$.

\medskip
\noindent
\textbf{Case II.} If $b<0$, we need $d<0$, which implies
$\sigma<b+1$. However, since we have restricted ourselves to
$\sigma>0$, we need $b+1>0$ as well. Thus, $-1<b<0$.
Again, $H=\sigma+(b+1)>0$, which guarantees that $a^2>0$.

\medskip
Thus, for $\sigma>0$, we have only two possible cases for a
Hopf bifurcation of the fixed point $C_1$,
\[
 \boxed{
 \begin{aligned}
 \text{Case I:}\quad  &b>0,\qquad \sigma>b+1,\\
 \text{Case II:}\quad &-1<b<0,\qquad 0<\sigma<b+1.
 \end{aligned}
 }
\]
Also, in both cases, we have
\[
 \alpha=\frac{bd}{2(\omega^2+H^2)}>0,
\]
and hence the crossing condition is satisfied.

We have already taken care of the entirety of Case I in this
paper. As for Case II, we have only looked at one particular
example in Section 8.

It would thus be interesting to see if, just like every choice
of $b$ and $\sigma$ in Case I gives us a subcritical Hopf
bifurcation, every choice of $b$ and $\sigma$ in Case II gives
us a supercritical Hopf bifurcation. If this is not the case,
can we determine exactly for what values of $b$ and $\sigma$
in Case II we get a subcritical Hopf bifurcation and for what
values we get a supercritical Hopf bifurcation?

In fact, we have already done most of the perturbation analysis
needed to answer this question. All that remains is to determine the sign of $\beta$ in
\eqref{betag} under the conditions of Case II. Furthermore,
if there are choices of $b$ and $\sigma$ for which $\beta=0$,
it would be interesting to carry out our perturbation analysis
to higher orders to see what happens in such cases.

Answering these questions would complete our classification
of the Hopf bifurcation of the fixed point $C_1$ in the Lorenz
equations for $\sigma>0$.

We leave these questions for future work.

\medskip
\noindent
\textbf{Remark.} The results in this paper were derived independently.
Upon completion of this work, we came across a paper by Pade, Rauh
and Tsarouhas \cite{pade}, who had already established, using center
manifold theory and the method of averaging, that the Hopf bifurcation
in the Lorenz equations is always subcritical for $b>0$ and
$\sigma>b+1$.

We also subsequently came across the work of Algaba et al.\
\cite{algaba}, who studied the Hopf bifurcations and their
degeneracies in the Lorenz equations for arbitrary real parameters.

\section*{Acknowledgment}
This was a very beautiful journey that I took myself through.
A lot of thanks to Professor Jianke Yang for guiding me in this
journey, including the initial support when I almost thought it would
be too hard for me to get started in deriving the normal form using
perturbation analysis, and for his code to find periodic orbits.

\begin{center}\includegraphics[width=.32\linewidth]{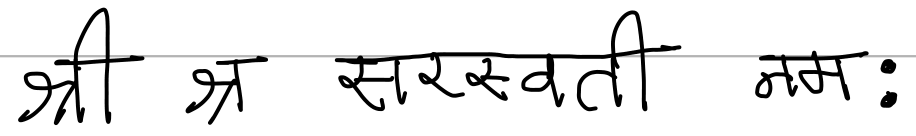}\end{center}

\end{document}


\maketitle
\section{Time evolution for \texorpdfstring{$b=1$, $\sigma=3$}{b=1, sigma=3}}
\begin{center}\includegraphics[width=\linewidth,height=.68\textheight,keepaspectratio]{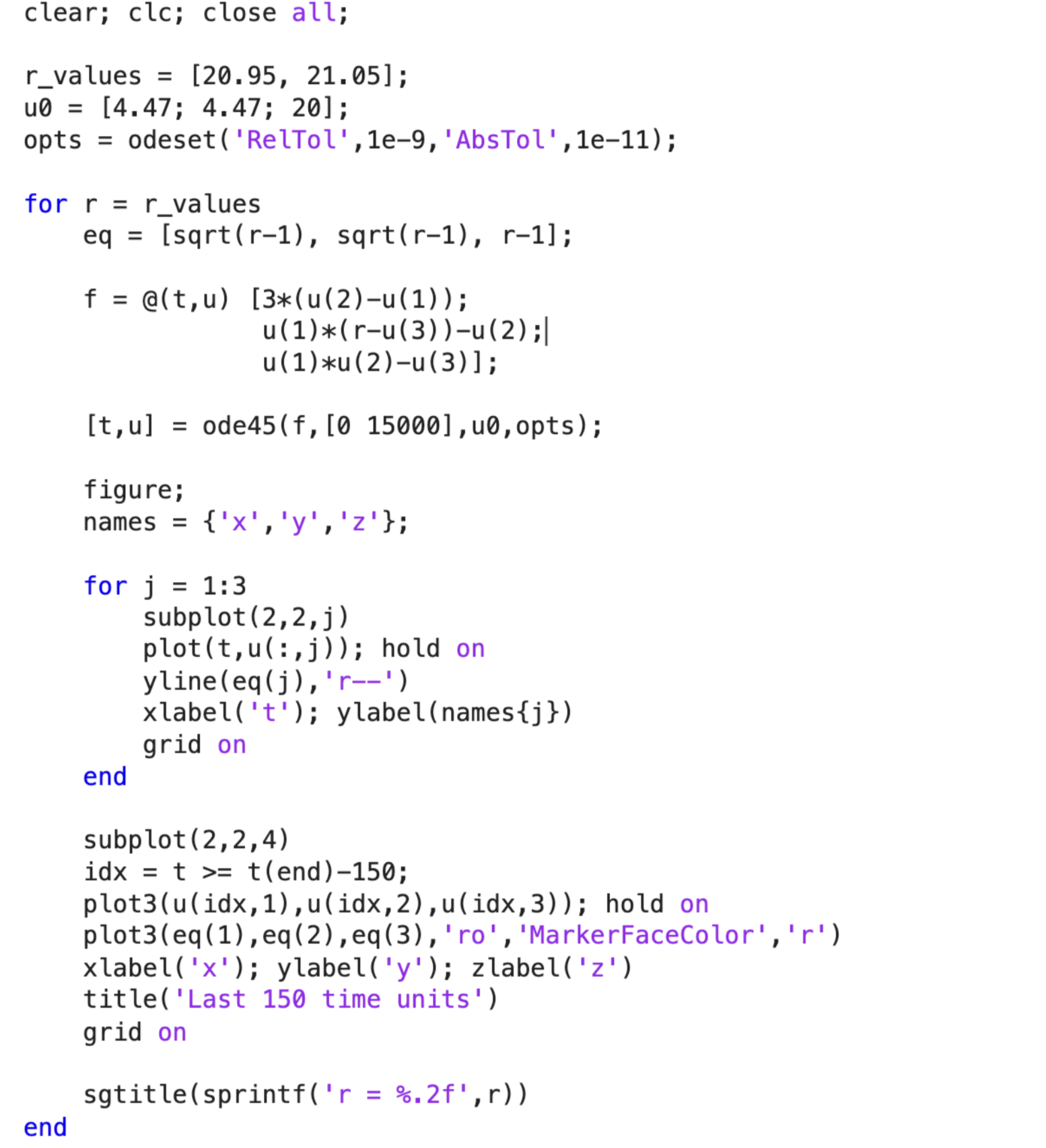}\end{center}
\clearpage
\section{The unstable cycle for \texorpdfstring{$b=1$, $\sigma=3$}{b=1, sigma=3}}
\begin{center}\includegraphics[width=\linewidth,height=.84\textheight,keepaspectratio]{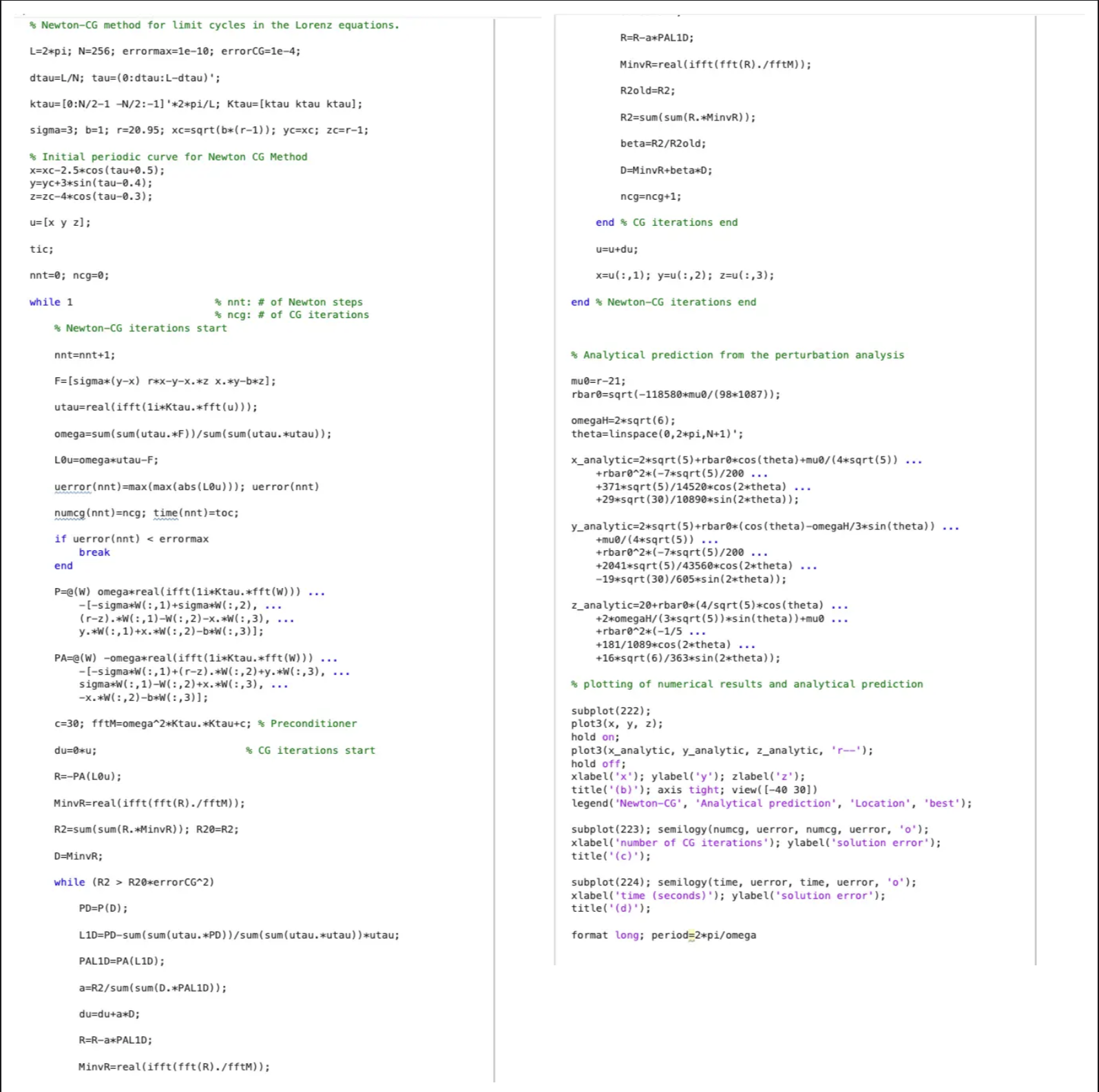}\end{center}
\clearpage
\section{Time evolution for the classical parameters}
\begin{center}\includegraphics[width=\linewidth,height=.84\textheight,keepaspectratio]{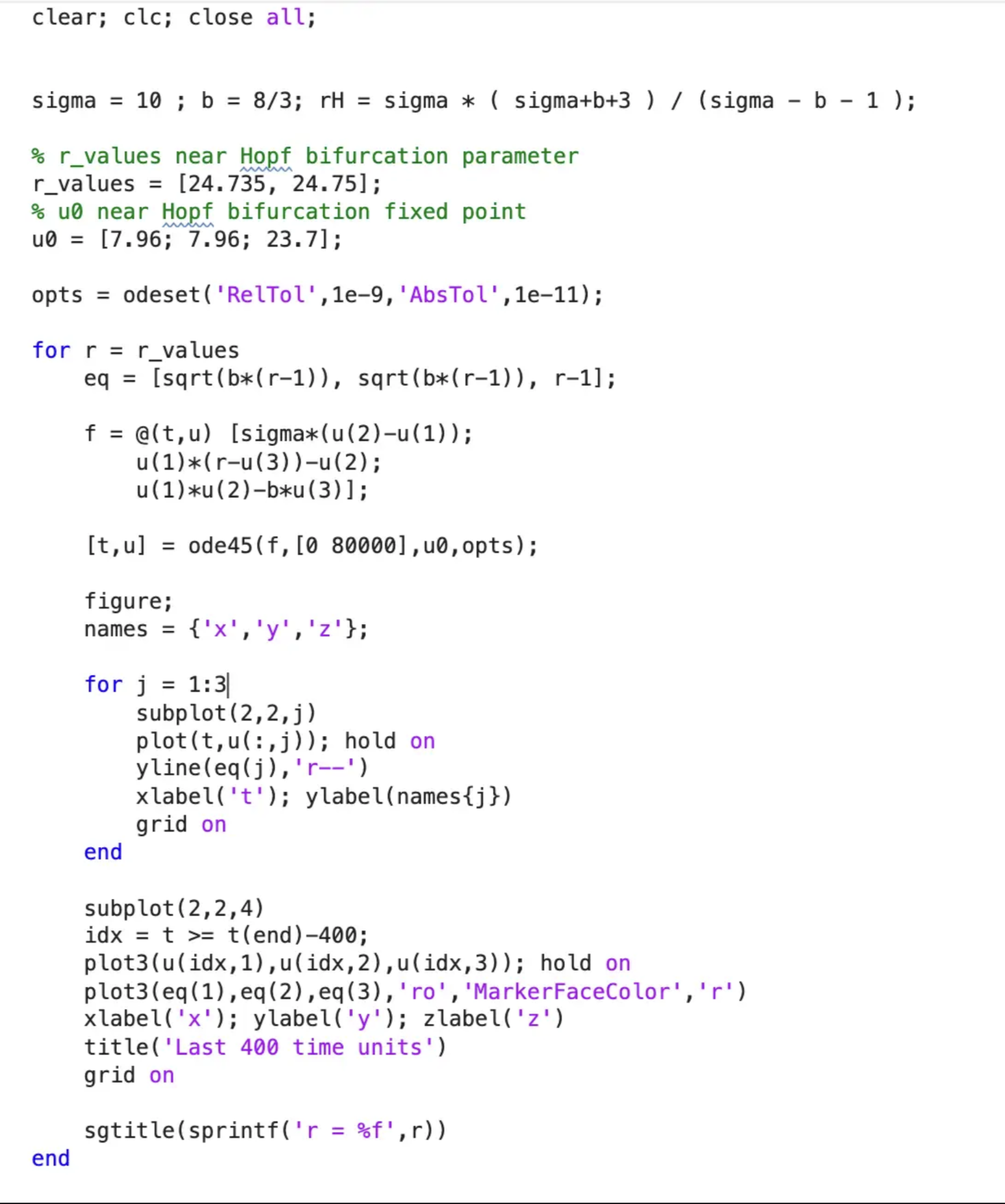}\end{center}
\clearpage
\section{The unstable cycle for the classical parameters}
\begin{center}\includegraphics[width=\linewidth,height=.84\textheight,keepaspectratio]{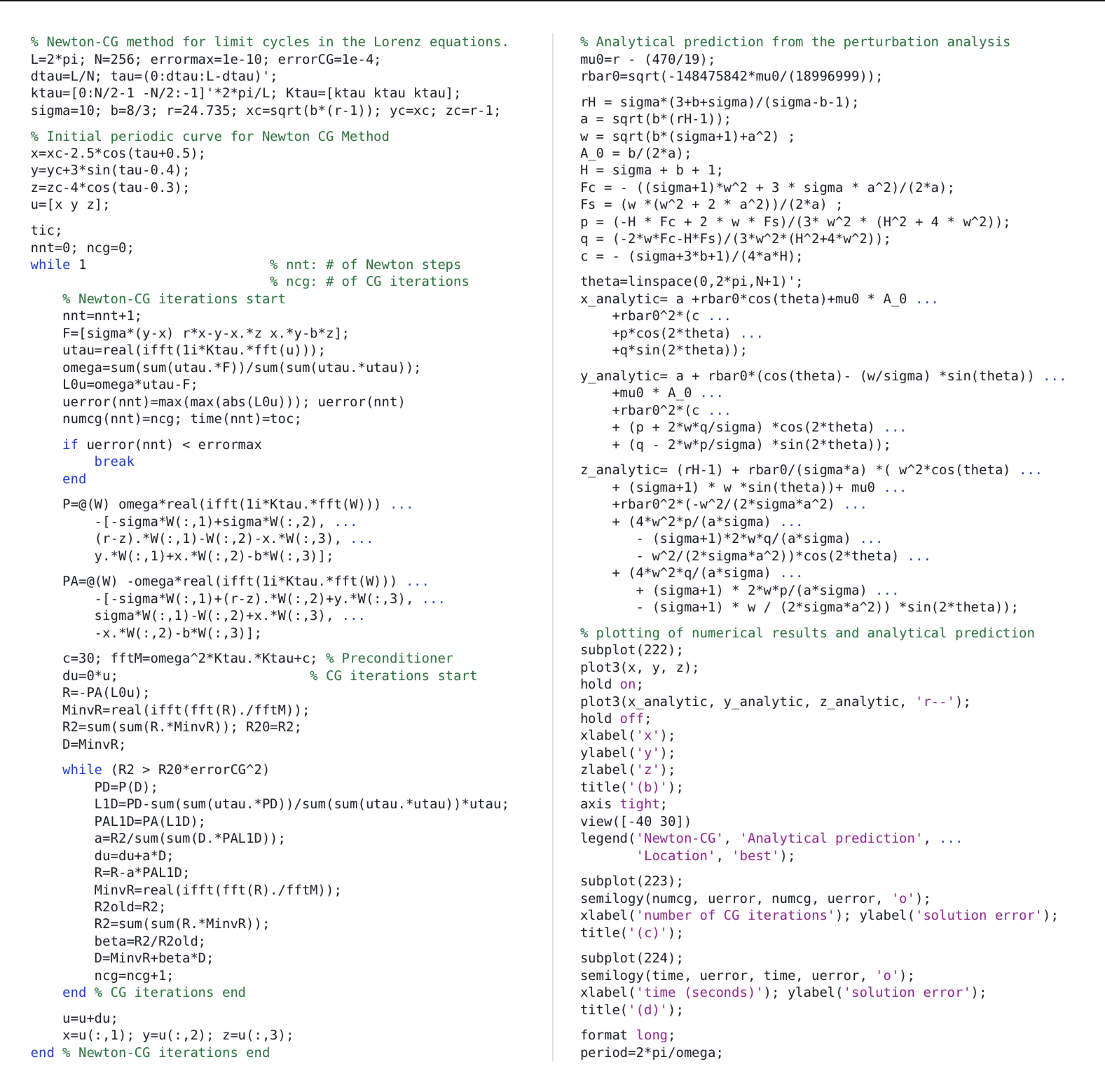}\end{center}
\clearpage
\section{Time evolution for the golden ratio and \texorpdfstring{$e$}{e}}
\begin{center}\includegraphics[width=\linewidth,height=.84\textheight,keepaspectratio]{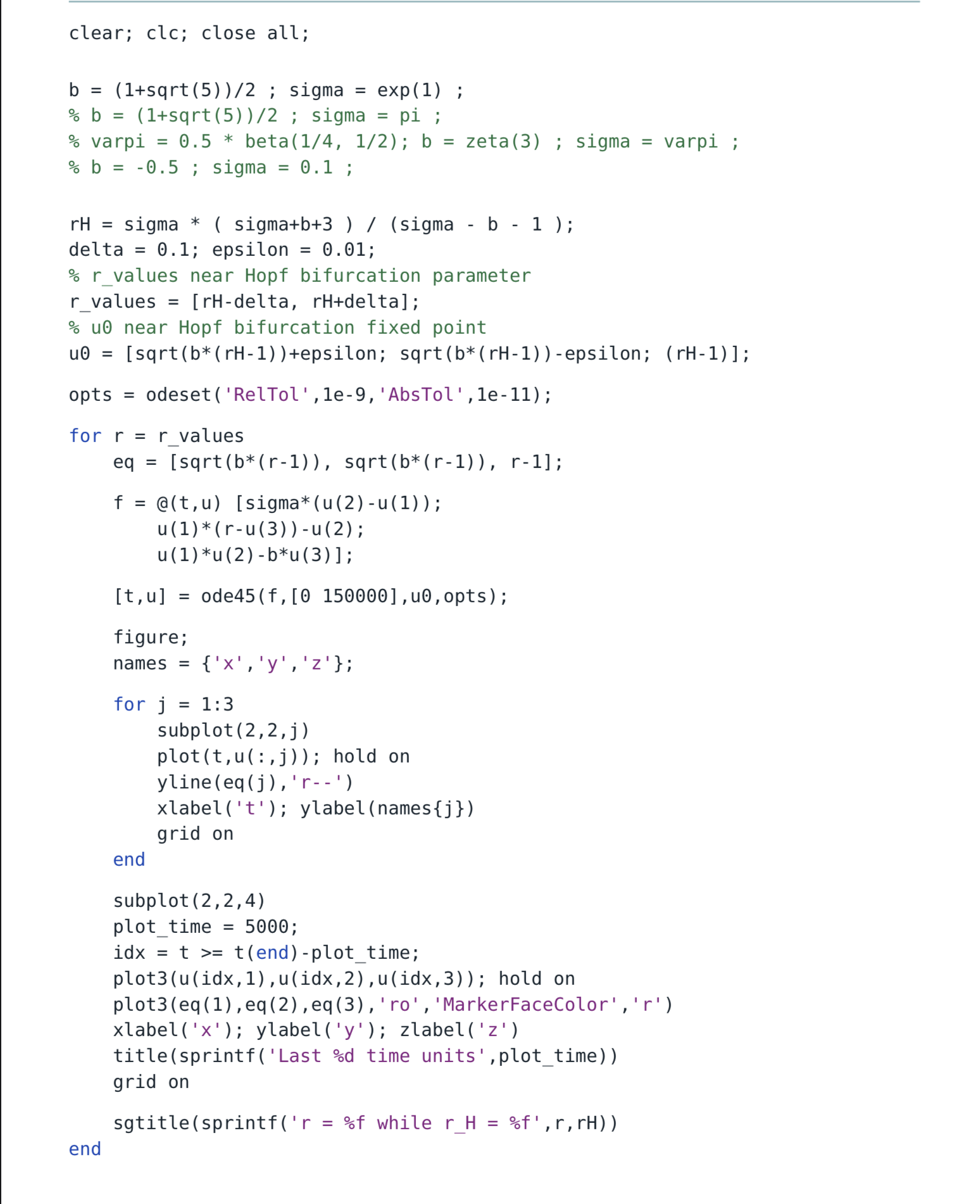}\end{center}
\clearpage
\section{The unstable cycle for the golden ratio and \texorpdfstring{$e$}{e}}
\begin{center}\includegraphics[width=\linewidth,height=.84\textheight,keepaspectratio]{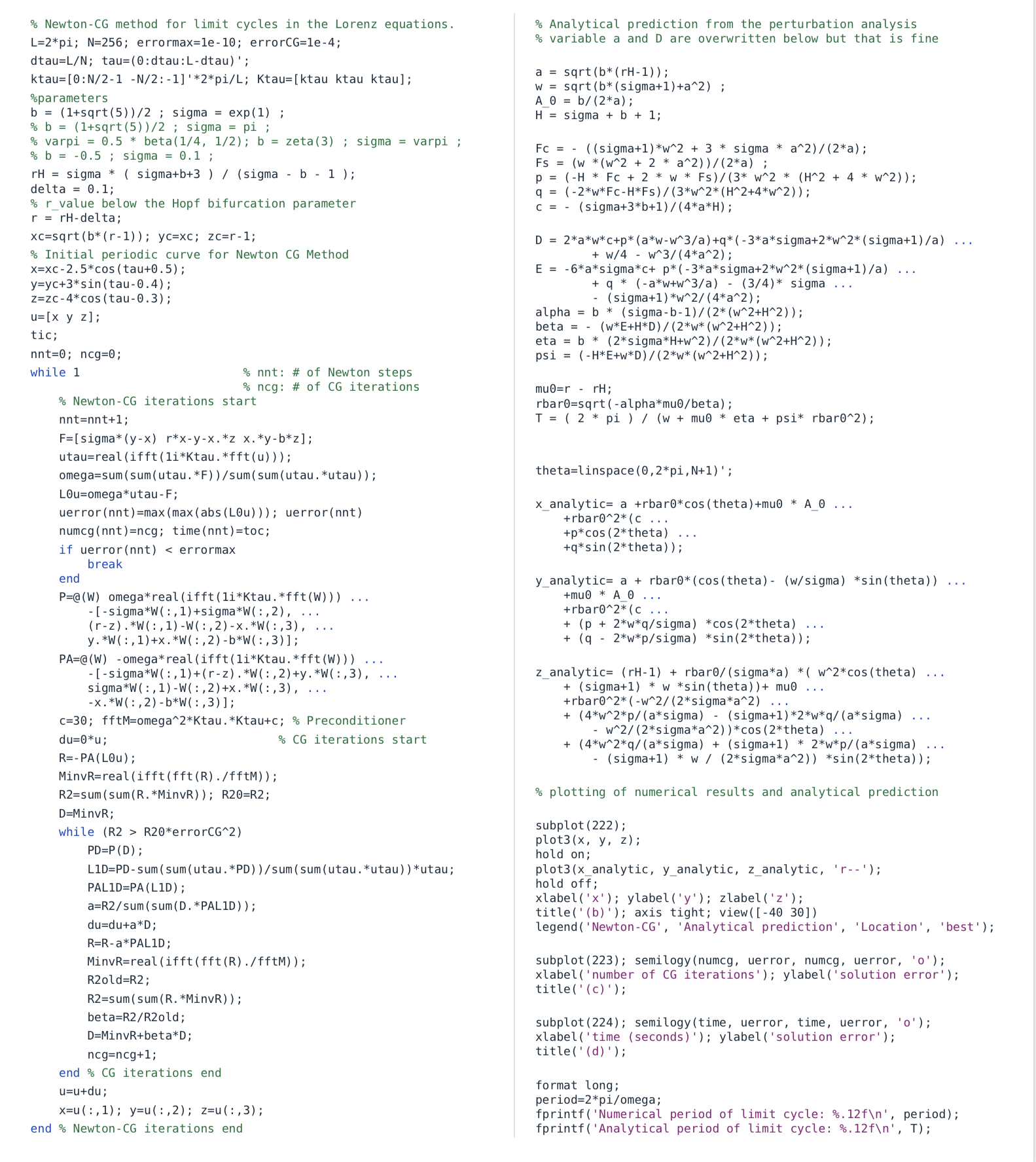}\end{center}
\clearpage
\section{Time evolution for the golden ratio and \texorpdfstring{$\pi$}{pi}}
\begin{center}\includegraphics[width=\linewidth,height=.84\textheight,keepaspectratio]{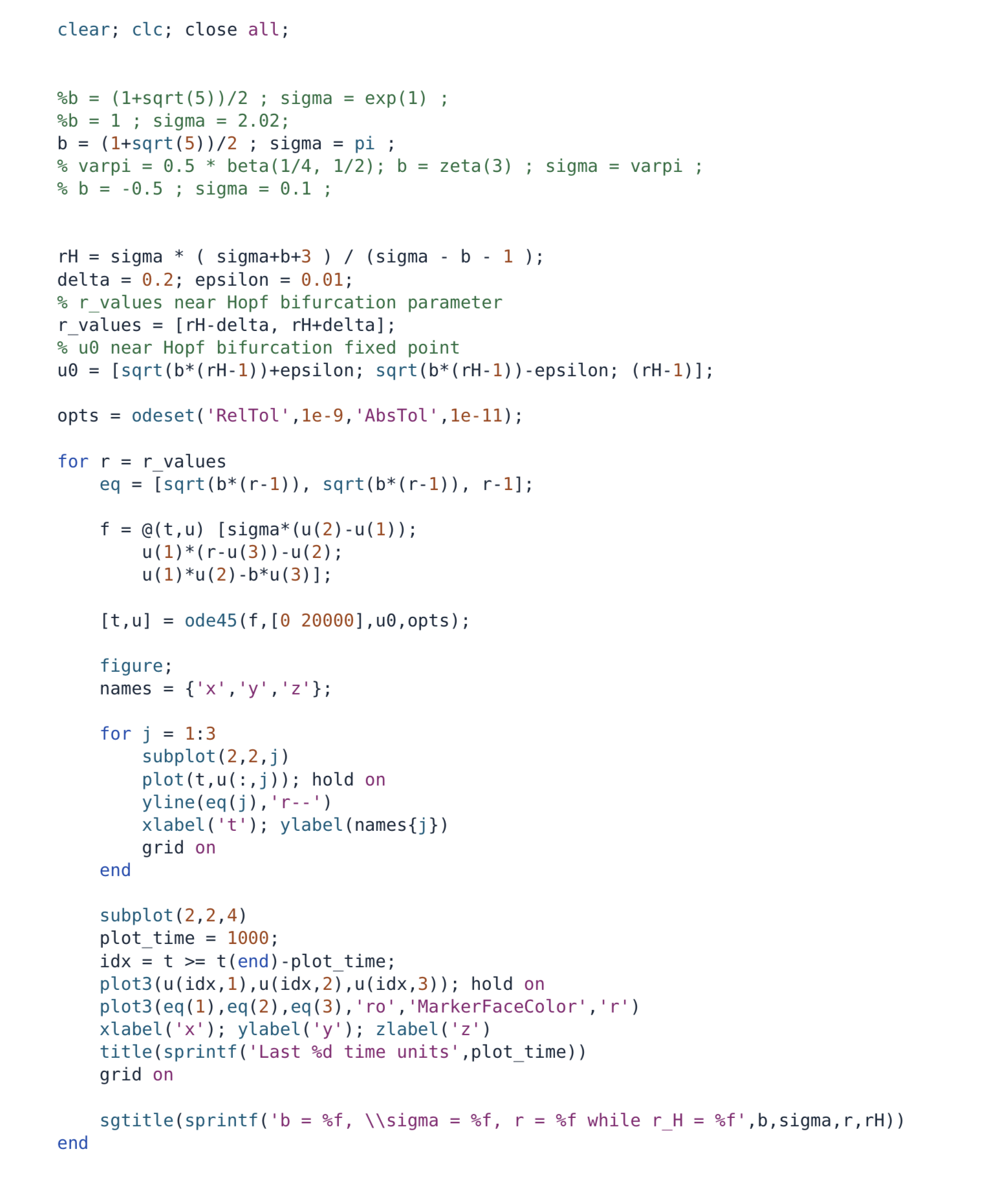}\end{center}
\clearpage
\section{The unstable cycle for the golden ratio and \texorpdfstring{$\pi$}{pi}}
\begin{center}\includegraphics[width=\linewidth,height=.84\textheight,keepaspectratio]{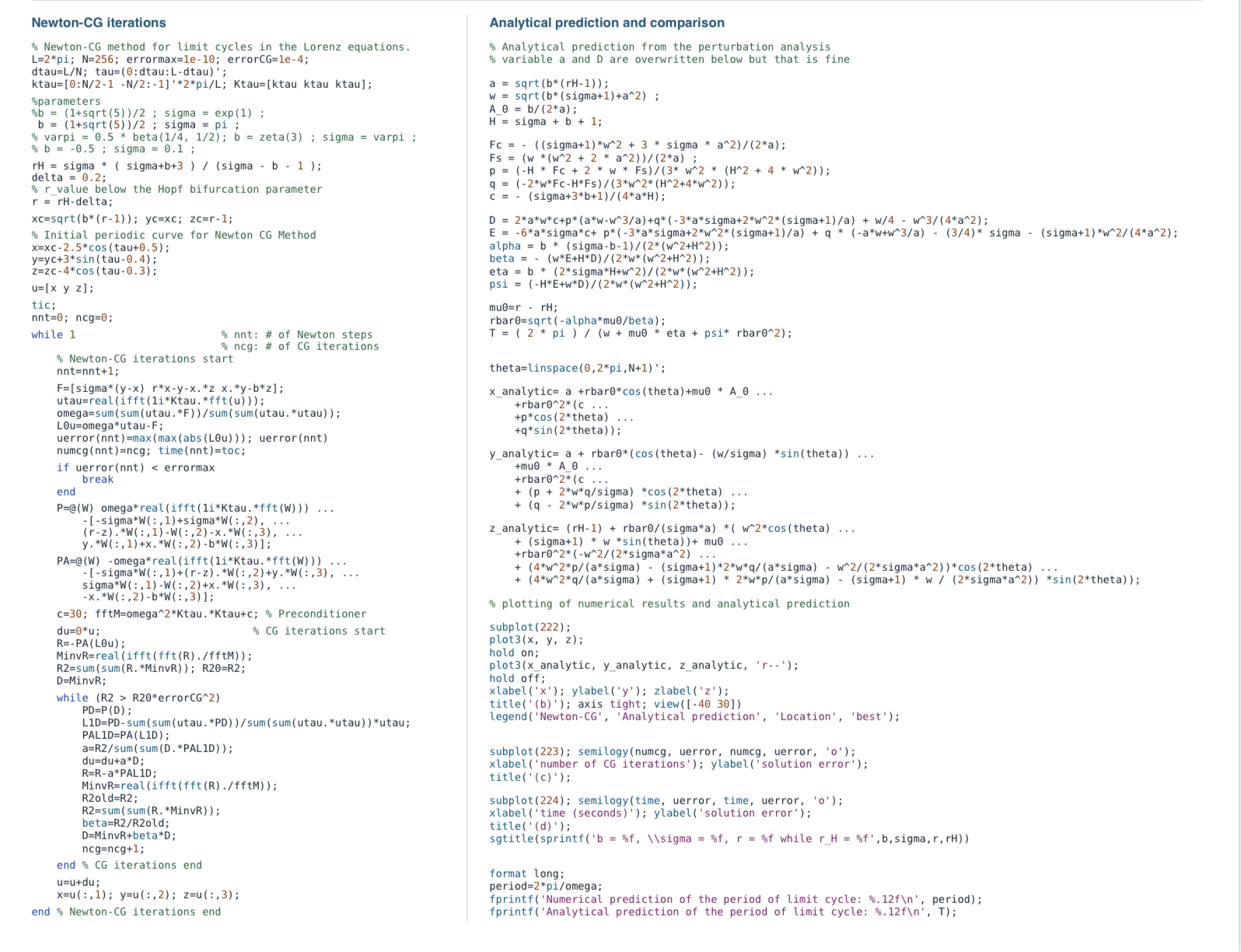}\end{center}
\clearpage
\section{The stable cycle for \texorpdfstring{$b=-1/2$, $\sigma=1/10$}{b=-1/2, sigma=1/10}}
\begin{center}\includegraphics[width=\linewidth,height=.84\textheight,keepaspectratio]{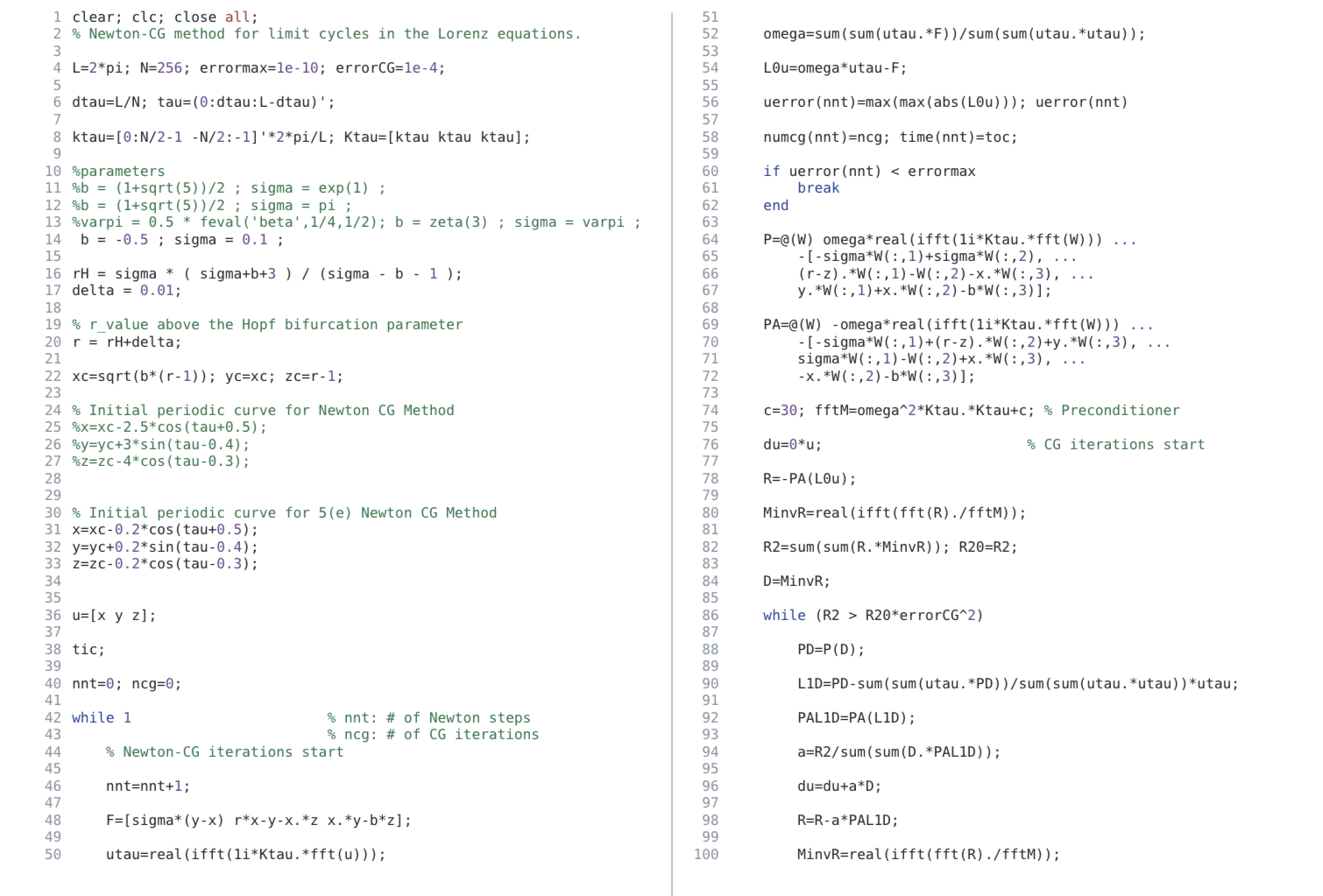}\end{center}
\clearpage
\section{Reconstruction of the stable cycle and period}
\begin{center}\includegraphics[width=\linewidth,height=.84\textheight,keepaspectratio]{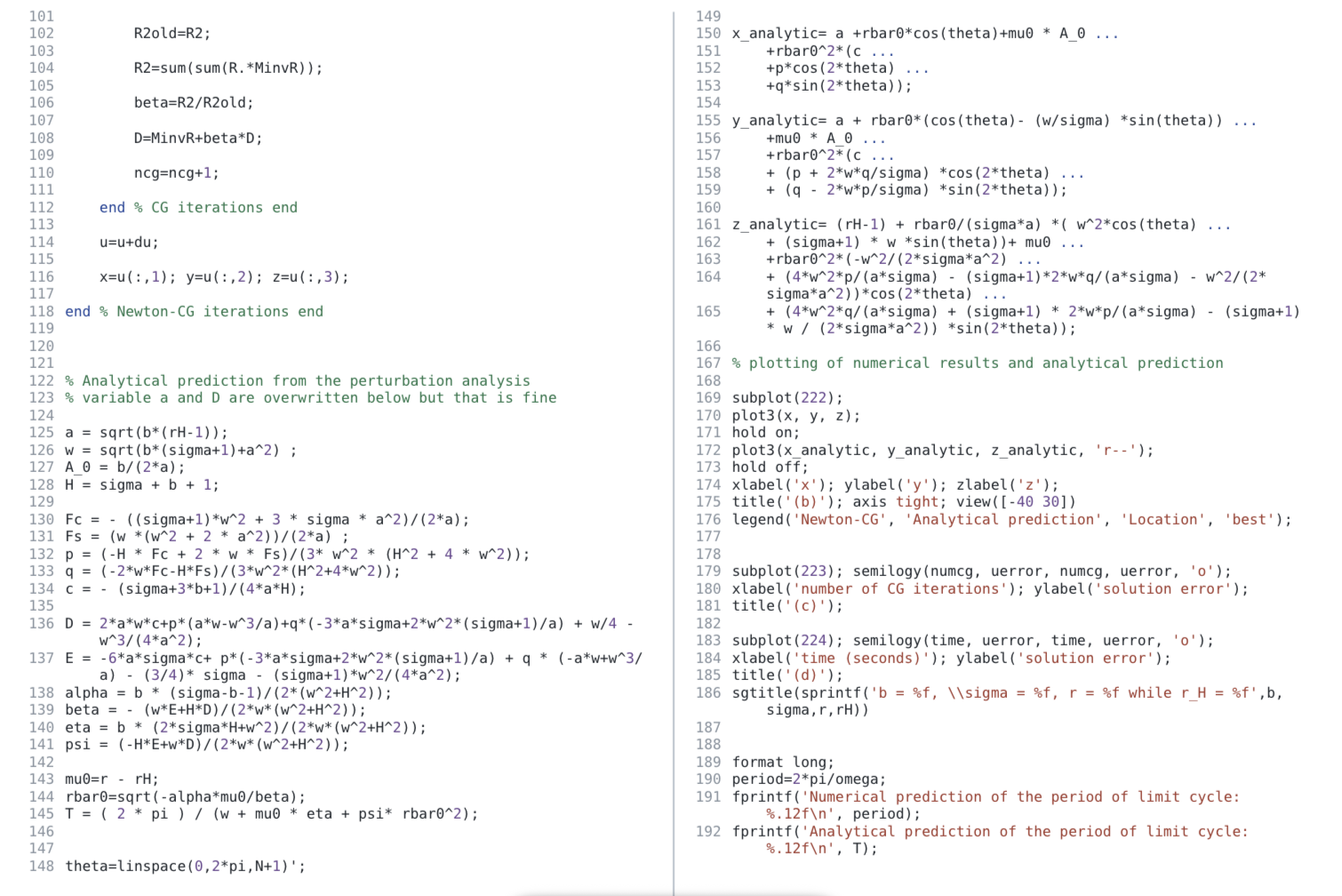}\end{center}